\documentclass[11pt,letterpaper,reqno]{amsart}
\usepackage[dvipsnames]{xcolor}
\usepackage[unicode]{hyperref}
\hypersetup{
	linktoc=all,     
	colorlinks = true,
	citecolor = Brown, 
	anchorcolor = green,
	linkcolor = blue}
\numberwithin{equation}{section}
\usepackage{amsmath,amssymb,bm}

\newtheorem{theorem}{Theorem}[section]
\newtheorem{lemma}[theorem]{Lemma}
\newtheorem{proposition}[theorem]{Proposition}

\theoremstyle{definition}

\usepackage{indentfirst}
\usepackage{fancyhdr}
\usepackage{color}
\usepackage{mathrsfs}
\theoremstyle{remark}
\newtheorem{remark}[theorem]{Remark}

\newcommand{\pa}{\partial}
\allowdisplaybreaks[3]

\begin{document}


\title[\texorpdfstring{$\mathbb{R}^d$: $d=2$}{R\textasciicircum d: d=2}]{ On the almost optimal low regularity bounds for  skew mean curvature flow in \(\mathbb{R}^2\)}

\author{Zexian Zhang}
\address{School of Mathematical Sciences, Fudan University, Shanghai 200433, China}
\email{23110840019@m.fudan.edu.cn}
\author{Yi Zhou}
\address{School of Mathematical Sciences, Fudan University, Shanghai 200433, China}
\email{yizhou@fudan.edu.cn}



\begin{abstract}
The skew mean curvature flow (SMCF) is a quasilinear Schr\"odinger-type geometric evolution equation governing codimension-two submanifolds. In two dimensions, the scaling-critical regularity for the curvature is $L^2$, and the natural goal of a low-regularity theory is to reach Sobolev spaces arbitrarily close to this threshold. In this article we prove an almost optimal \textit{a priori} bound for the two-dimensional SMCF: for any $\delta>0$, the SMCF solution with smooth initial data sufficiently close to a Euclidean plane satisfies uniform estimates in $H^\delta$ on a unit time interval. This is achieved through two innovations. First, by exploiting the Gauss--Codazzi--Ricci identities we uncover a hidden derivative structure in the curvature bilinears, which together with a modified heat gauge redistributes the derivatives and eliminates the most singular interactions, thereby allowing an interaction Morawetz estimate to be applied without derivative loss. Second, we introduce a new div-curl bilinear estimate that combines the mass and momentum balance laws of the equation, providing sharp anisotropic bounds for high-low frequency interactions. To the best of our knowledge, this is the first instance in which a quasilinear dispersive geometric flow is shown to admit an almost critical regularity bound in two space dimensions.
\end{abstract}

\maketitle

\tableofcontents

\section{Introduction}

The skew mean curvature flow (SMCF) is a geometric evolution equation governing the motion of a codimension-two submanifold $\Sigma^d$ immersed in an ambient manifold $M^{d+2}$, whose normal velocity equals the mean curvature vector $\mathbf{H}$ rotated by $\pi/2$ in each fiber of the normal bundle. Explicitly, let
\[
F: [0,T]\times\Sigma^d \longrightarrow M^{d+2}
\]
be a one-parameter family of immersions. Denoting by $J(F)$ the complex structure on the normal bundle $N\Sigma_t$, the SMCF is defined by
\begin{equation}\label{SMCF}
  \begin{cases}
    (\partial_t F)^{\perp} = J(F)\, \mathbf{H}(F), \\[2pt]
    F|_{t=0} = F_0.
  \end{cases}
\end{equation}
Up to a tangential reparametrization, \eqref{SMCF} is equivalent to the simpler form $\partial_t F = J(F)\,\mathbf{H}(F)$, which endows the flow with a rich gauge invariance that is instrumental for PDE analysis.

The SMCF has deep roots in both physics and mathematics. In the one-dimensional setting ($d=1$), it reduces to the classical vortex filament equation --- first derived by Da Rios \cite{Da06} and completely integrable via the Hasimoto transformation \cite{Has72}, which maps it to the cubic focusing nonlinear Schr\"odinger equation. Unlike its higher-dimensional counterparts, the one-dimensional flow is semilinear rather than quasilinear, and its large-time dynamics are by now thoroughly understood \cite{Ban20, Vega15}. In higher dimensions, the SMCF appears naturally in at least three distinct contexts: the motion of vortex membranes in the Euler equations \cite{Khe12, Sha12}, the asymptotic dynamics of quantized vortices in superfluidity and superconductivity \cite{Jer02, Lin98, LinT00}, and the Hamiltonian flow associated to the Marsden--Weinstein symplectic structure on the space of codimension-two immersions \cite{HaVi04}. We refer to \cite{Song19} for a more detailed derivation of these equations.

From a PDE perspective, the SMCF in dimensions $d\ge 2$ is a genuinely quasilinear Schr\"odinger-type geometric flow. The first local existence result was obtained by Song and Sun \cite{Song19} for compact surfaces in $d=2$, and was subsequently extended by Song \cite{Song21} to compact oriented manifolds in all dimensions $d\ge 3$, where both existence and uniqueness were proved. For non-compact settings, Li \cite{Li21, Li22} studied transversal perturbations of Euclidean planes and established global regularity for small data as well as local well-posedness for large data.

The SMCF enjoys the scaling invariance $F(t,x)\to \lambda^{-1}F(\lambda^2 t,\lambda x)$, under which the mean curvature $\mathbf{H}$ has the regularity of $\dot H^{\frac d2-1}$ at the critical level. For $d=2$ the critical regularity is therefore $L^2$, and the natural goal of a low-regularity theory is to reach Sobolev spaces as close as possible to this threshold. A major advance in this direction was made by Huang and Tataru, who developed a gauge formulation that recasts the SMCF as a quasilinear Schr\"odinger system for the complex second fundamental form $\lambda$, coupled to elliptic (or parabolic) equations for the induced metric $g$ and the normal connection coefficients $A$. Using a harmonic/Coulomb gauge, they first proved local well-posedness for small data in dimensions $d\ge 4$ at regularity $s > d/2$, one derivative above scaling \cite{HuT22}. Subsequently, they introduced a more robust heat gauge that extends these results to all dimensions $d\ge 2$ with the same regularity threshold $s > d/2$ \cite{HuT24}, and the small-data restriction was later removed in \cite{HuT25}, which also handles large data via a flexible choice of initial coordinates together with a regularized background manifold.

On the global regularity side, Huang, Li, and Tataru \cite{HLT24} combined Strichartz estimates with energy estimates to establish global existence for the SMCF in dimensions $d\ge 4$, under a smallness condition on the mean curvature at a regularity level $s_d$, with
\begin{equation}\label{sd}
  s_d \ge 3 \quad (d=4), \qquad
  s_d > \frac{d+1}{2} + \frac{1}{2(d-1)} \quad (d\ge 5).
\end{equation}
This threshold was subsequently sharpened to the scaling-critical Besov space $\dot{B}^{s_c}_{2,1}$ with $s_c = d/2 - 1$ in our previous work \cite{lai_global_2025} for $d\ge 5$, and then extended to the remaining dimensions $d=3,4$ in \cite{SZZ26}, thereby reaching the critical regularity in every dimension $d\ge 3$.

The study of general quasilinear Schr\"odinger equations provides a broader context for these developments. Following the terminology of \cite{ifrim_Global_2024}, consider the cubic model
\[
\sqrt{-1} u_t + g^{\alpha \beta}(u)\partial^2_{\alpha \beta} u = N(u,\partial_x u),
\]
where the metric $g$ is at least quadratic at the origin, while $N$ is at least cubic at the origin and at most quadratic in $\pa_x u$ --- a structure shared by the SMCF when expressed in a good gauge. Kenig--Ponce--Vega \cite{KPV2, KPV3, KPV} first established local well-posedness for regular localized data, later extended to the ultrahyperbolic case by Kenig--Ponce--Rolvung--Vega \cite{KPRV1, KPRV2}. The theory in translation-invariant Sobolev spaces was systematically developed by Marzuola--Metcalfe--Tataru, initially for small data \cite{MMT1, MMT2} and then for large data in the elliptic case \cite{MMT3}; the ultrahyperbolic case was recently addressed by Pineau--Taylor \cite{PT23} and Jeong--Oh \cite{JO24}. Shao and Zhou \cite{ShZ26} gave an alternative approach via a generalized energy method combined with viscosity techniques. For cubic nonlinearities, these results yield LWP at regularity $s > \frac{d+3}{2}$.

In a major recent advance, Ifrim and Tataru improved the LWP threshold to $s > \frac{d+1}{2}$ for the cubic quasilinear Schr\"odinger equation in all dimensions \cite{ifrim_Global_2024, ifrim_global_2025a} --- a full derivative below the previous results and only half a derivative above the critical scaling exponent $\frac{d}{2}$, which is conjectured to be sharp. In one dimension \cite{ifrim_global_2025a}, they proved local well-posedness at the sharp threshold $s > 1$ together with small-data global well-posedness under additional phase rotation, conservative, and defocusing assumptions. Moreover, they established small-data global well-posedness and scattering at the same regularity threshold for $d\ge 3$ without any additional structural assumptions. In two dimensions, the global result holds at the same regularity $s > 3/2$ under a conservative condition, and at a slightly higher threshold $s\ge 2$ without it. Very recently, together with Pineau, the same authors extended these results to the ultrahyperbolic setting where the leading coefficients have indefinite signature \cite{ifrim_Global_2025}.

As emphasized by Ifrim and Tataru, the two-dimensional case is by far the most difficult for these general quasilinear Schr\"odinger flows: the Strichartz toolbox is more limited than in one dimension, the bilinear estimates are weaker than in higher dimensions, the interaction Morawetz estimate lacks coercivity, and balanced cubic interactions are no longer perturbative. Nevertheless, the SMCF is not a generic quasilinear Schr\"odinger equation---it is a geometric flow whose Gauss--Codazzi--Ricci structure conceals additional derivative cancellations that are absent in the general setting. It is precisely this hidden geometric structure that allows us to overcome the obstacles that would otherwise be fatal in two dimensions.

The objective of the present paper is to prove an almost optimal \textit{a priori} bound for the two-dimensional SMCF, at regularity $H^\delta$ for arbitrarily small $\delta>0$, i.e., arbitrarily close to the scaling-critical regularity $L^2$. As in \cite{HuT24, lai_global_2025}, we work with the differentiated system obtained after fixing a suitable space-time gauge. In this formulation, the principal dynamic variable is the complex second fundamental form $\lambda$, which satisfies a quasilinear Schr\"odinger equation of the schematic form
\begin{align}\label{eq:intro_lambda}
(\sqrt{-1}\partial_t + g^{\alpha\beta}\partial_{\alpha\beta}^2)\lambda
= \partial_x g \cdot \partial_x \lambda
+ (\lambda\wedge\bar{\lambda})\cdot\lambda + \cdots,
\end{align}
where
\[
\lambda\wedge\bar{\lambda} = \lambda_{\alpha\beta}\bar{\lambda}_{\gamma\delta} - \lambda_{\alpha\delta}\bar{\lambda}_{\gamma\beta}
\]
denotes the antisymmetric combination that appears in the Gauss--Codazzi--Ricci identities (see Section~\ref{sec:curvature}). The metric $g$ and the normal connection coefficients $A$ are determined dynamically through parabolic equations coupled to $\lambda$, and the leading-order geometric nonlinearities are all expressed in terms of $\lambda\wedge\bar{\lambda}$.

This $\lambda$ equation possesses the U(1) phase rotation symmetry $\lambda\to e^{i\theta}\lambda$, inherited from the gauge invariance of the SMCF. This symmetry is essential for the interaction Morawetz estimate, which exploits the phase rotation invariance to derive bilinear $L^2_{t,x}$ bounds for quasilinear Schr\"odinger flows \cite{ifrim_Global_2024}. For the two dimensional SMCF, this estimate controls the space-time norm
\begin{align}\label{eq:intro_morawetz}
\big\||D|^{\frac12}|\lambda|^2\big\|_{L^2_{t,x}}
\end{align}
without any derivative loss. This estimate originates from the work of Lin--Strauss \cite{LiS78} and Colliander--Keel--Staffilani--Takaoka--Tao \cite{Col04, Col08} for semilinear problems, and has been adapted to the quasilinear setting by Ifrim--Tataru \cite{ifrim_Global_2024}. In two dimensions, however, applying \eqref{eq:intro_morawetz} directly to the SMCF is obstructed by two facts: (i) the flow is derivative-dependent, meaning the nonlinearity contains terms of the form $\partial_x g\cdot\partial_x\lambda$ where the coefficient $\partial_x g$ carries one derivative of the metric and therefore loses an extra derivative relative to $\lambda$; and (ii) the leading self-interaction $\lambda\wedge\bar{\lambda}$ enters the mass balance without an outer derivative, so it cannot be written in the form $|D|^{\frac12}|\lambda|^2$ that the interaction Morawetz estimate controls, which also exhibits an extra derivative loss. Overcoming these obstructions requires a careful exploitation of the geometric structure of the SMCF and a specifically designed gauge.

\medskip

\noindent\textbf{Geometric cancellation via the Codazzi equations.}
For interactions at comparable frequencies ($|k-j|\le  O(1)$), we use the interaction Morawetz estimate \eqref{eq:intro_morawetz} to control the high-frequency self-interactions of $\lambda$. The key enabling observation is that the curvature tensor of the SMCF satisfies the Codazzi equations
\[
\nabla_{\alpha}^A\lambda_{\beta\gamma} = \nabla_{\beta}^A\lambda_{\alpha\gamma},
\]
which conceal an additional derivative structure inside the bilinear form $\lambda\wedge\bar{\lambda}$. A similar phenomenon---where the Gauss and Ricci equations express the curvature as a wedge product of the second fundamental form and can be exploited to recover regularity---was previously observed in the context of the timelike minimal surface equation \cite{moschidis_Wellposedness_2025}. As discussed in Section \ref{sec:curvature}, iterating this identity shows that the high-high frequency component of $\lambda_{\operatorname{hi}}\wedge\bar{\lambda}_{\operatorname{hi}}$ can be rewritten schematically as
\[
\lambda_{\operatorname{hi}}\wedge\bar{\lambda}_{\operatorname{hi}} \sim |D|\bigl(\lambda_{\operatorname{hi}}\cdot |D|^{-1}\bar{\lambda}_{\operatorname{hi}}\bigr)
\]
plus lower-order terms involving the auxiliary variables $\mathscr{A}=(\partial_x h,A,W)$. This hidden divergence structure, proved in Lemmas~\ref{hidden_1}--\ref{hidden_2}, effectively moves one derivative out of the product. Consequently, the cubic term $(\lambda\wedge\bar{\lambda})\cdot\lambda$ that appears in the mass balance law can be estimated as
\[
\int \bar{\lambda}_{\operatorname{hi}}\cdot(\lambda_{\operatorname{hi}}\wedge\bar{\lambda}_{\operatorname{hi}}\cdot\lambda_{\operatorname{hi}})
\sim \int |D|^{\frac12}\bigl(\lambda_{\operatorname{hi}}\cdot|D|^{-\frac12}\bar{\lambda}_{\operatorname{hi}}\bigr)
        \cdot |D|^{\frac12}\bigl(\lambda_{\operatorname{hi}}\cdot|D|^{-\frac12}\bar{\lambda}_{\operatorname{hi}}\bigr),
\]
which is precisely of the form controlled by \eqref{eq:intro_morawetz}.

\medskip

\noindent\textbf{Modified heat gauge for derivative-dependent terms.}
The derivative-dependent term $\partial_x g\cdot\partial_x\lambda$ poses a more subtle challenge. In the heat gauge of Huang and Tataru \cite{HuT24}, the gauge conditions are
\begin{align}
   & V^\gamma= g^{\alpha\beta}\Gamma_{\alpha\beta}^\gamma, \qquad\text{(heat coordinates)},\\
 &B =\nabla^\alpha A_\alpha , \qquad\text{(heat gauge for the normal frame)},
\end{align} 
which determine the advection field $V$ and the temporal connection coefficient $B$ in terms of the geometry. Under these conditions, the metric satisfies the parabolic equation
\[
\partial_t g_{\mu\nu} - g^{\alpha\beta}\partial_{\alpha\beta}^2 g_{\mu\nu}
= 2\operatorname{Re}(\lambda_{\mu\nu}\bar\psi - \lambda_{\mu\sigma}\bar\lambda_\nu^\sigma)
+ 2\operatorname{Im}(\psi\bar\lambda_{\mu\nu}) + \text{lower-order terms},
\]
where the leading nonlinearity involves the Ricci curvature and the bilinear form $\operatorname{Im}(\lambda\cdot\bar{\lambda})$. Schematically, solving this parabolic equation gives
\begin{align*}
  \partial_x g &\sim \int_0^t e^{(t-s)\Delta}|D|\bigl(\operatorname{Ric} + \operatorname{Im}(\lambda_{\mathrm{hi}}\cdot\bar{\lambda}_{\mathrm{hi}})\bigr)\,\mathrm{d}s\\
  &\sim \langle D\rangle^{-1}(\lambda_{\mathrm{hi}}\wedge\bar{\lambda}_{\mathrm{hi}})
\sim |D|^{-\frac12}\lambda_{\mathrm{hi}} \cdot |D|^{-\frac12}\bar{\lambda}_{\mathrm{hi}}.
\end{align*}
 
When this expression is substituted into $\partial_x g\cdot\partial_x\lambda$, the product $\partial_x g$ carries one net negative derivative which cancels one derivative of $\partial_x\lambda$; however, because the two factors have the same frequency, this cancellation does not bring the product within the scope of the interaction Morawetz estimate, so almost critical regularity remains unattainable.

To remedy this, we introduce a correction term $W$ in the heat coordinate condition and a correction $\mathcal{F}$ in the heat gauge:
\[
 V^\gamma= g^{\alpha\beta}\Gamma_{\alpha\beta}^\gamma + W^\gamma,\qquad
B  =\nabla^\alpha A_\alpha + \mathcal{F},
\]
with $W$ and $\mathcal{F}$ chosen of the schematic form
\[
W \sim  \bigl(\bar\lambda_{\mathrm{hi}}\cdot|D|^{-1}\lambda_{\mathrm{hi}}\bigr)_{\mathrm{low}},\qquad
\mathcal{F} \sim  \mathscr{R}^2(\lambda\wedge\bar\lambda),
\]
whose precise definitions are given in Section \ref{sec:curvature}.

The correction $W$ in the modified heat coordinate condition is designed so that the metric evolution acquires an additional cancellation:
\[
\operatorname{Ric} + \operatorname{Im}(\lambda\cdot\bar{\lambda}) + \nabla W
\sim |D|^2\bigl(\lambda\cdot |D|^{-2}\bar{\lambda}\bigr),
\]
gaining a full derivative compared with the unmodified gauge. 

The correction $\mathcal{F}$ in the heat gauge for the normal bundle plays an analogous role for the connection coefficients $A$: it eliminates the curl-free part of the nonlinear terms in the parabolic equation for $A$, which is essential for obtaining the $L^2_{t,x}$ estimates of $A$ at almost critical regularity. 

When $W=0$ and $\mathcal{F}=0$, the modified gauge reduces to the original heat gauge of \cite{HuT24}. The construction of $W$ and $\mathcal{F}$ is carried out in Lemma~\ref{hidden_3}.

\medskip

\noindent\textbf{High-low interactions and the div-curl lemma.}
For interactions where the frequencies are widely separated ($|k-j|\ge O(1)$), the interaction Morawetz estimate is no longer sufficient because the high-frequency and low-frequency factors require distinct norms. Here we employ a \textbf{div-curl bilinear estimate} (Lemma~\ref{lemdiv-curl}), originally introduced by Zhou \cite{Zhou23} and subsequently developed in \cite{HuZ26, HTZ25, JRZ26, LaZ24, ShZ26, TuZ24, tu_lowregularity_2026, WaZ23, WaZ24, WaZ26, ZhZ26}. This estimate exploits not only the mass balance law but also the momentum balance law, and converts them into an anisotropic bilinear bound of the form
\begin{align}\label{eq:intro_divcurl}
\sup_{y}\Big\|
   \|\lambda_{\mathrm{low}}\|_{L^2_{\widehat{x}_\gamma}}
   \||D|^{\frac12}\lambda_{\mathrm{hi}}^y\|_{L^2_{\widehat{x}_\gamma}}
\Big\|_{L^2_{t,x_\gamma}}.
\end{align}
The key advantage of \eqref{eq:intro_divcurl} is that the half-derivative on the high-frequency factor provides the flexibility needed to estimate derivative-dependent products. For instance, a typical term such as $\langle D\rangle^{-1}(\lambda_{\mathrm{low}}\cdot\bar{\lambda}_{\mathrm{low}})\cdot \lambda_{\mathrm{hi}}\cdot |D|\bar{\lambda}_{\mathrm{hi}}$ arising from the gauge-dependent part of the nonlinearity can be bounded by
\[
\begin{aligned}
& \|\langle D\rangle^{-1}(\lambda_{\mathrm{low}}\cdot\bar{\lambda}_{\mathrm{low}})
        \cdot \lambda_{\mathrm{hi}}\cdot |D|\bar{\lambda}_{\mathrm{hi}} \|_{L^1_{t,x}}\\
        \lesssim&~ \Big\|
   \|\langle D\rangle^{-1}(\lambda_{\mathrm{low}}\cdot\bar{\lambda}_{\mathrm{low}})\|_{L^\infty_{\widehat{x}_\gamma}}
   \|\lambda_{\mathrm{hi}}\cdot |D|\bar{\lambda}_{\mathrm{hi}} \|_{L^1_{\widehat{x}_\gamma}}
\Big\|_{L^1_{t,x_\gamma}} \\
\lesssim& ~ \Big\|
   \|\lambda_{\mathrm{low}}\|_{L^2_{\widehat{x}_\gamma}}
   \||D|^{\frac12}\lambda_{\mathrm{hi}}\|_{L^2_{\widehat{x}_\gamma}}
\Big\|_{L^2_{t,x_\gamma}}^2.
\end{aligned}
\]
The div-curl and interaction Morawetz estimates thus play complementary roles: the former handles the high-low frequency interactions, while the latter controls the high-frequency self-interactions of $\lambda$ that the bilinear framework cannot capture.

We are now ready to state the main theorem. For the reader's convenience, we postpone the complete definition of the differentiated system and the precise gauge conditions to Sections~2 and~6; what follows is a condensed formulation.

\begin{theorem}[Almost optimal \textit{a priori} bound]\label{main}
Let $\delta>0$ be an arbitrarily small positive number. There exists $\varepsilon = \varepsilon(\delta) > 0$ such that, for any smooth initial immersion $F_0: \mathbb{R}^2 \to \mathbb{R}^4$ whose induced metric $g_0$ and mean curvature $\mathbf{H}_0$ satisfy the smallness condition
\begin{equation}
  \|g_0 - I_2\|_{\dot{H}_x^{1-\delta}\,\cap\, \dot{H}^{1+\delta}_x} \;+\; \|\mathbf{H}_0\|_{H^\delta_x} \;\le\; \varepsilon \;\ll\; 1,
\end{equation}
the skew mean curvature flow \eqref{SMCF} admits a unique solution $F$ on the time interval $[0,1]$ in the class of smooth solutions, expressed in the modified heat coordinates and the modified heat gauge for the normal bundle, with the regularity
\begin{equation}
  \|(\partial_t F,\;\partial_x^2 F)\|_{C_t([0,1];\, H^{\delta+\sigma}_x)} \lesssim \|(\partial_x h_0,\;\mathbf{H}_0)\|_{H_x^{\delta+\sigma}},\qquad \forall\,\sigma\ge 0.
\end{equation}
\end{theorem}

The result we obtain is an \textit{a priori} bound at regularity $H^{\delta+\sigma}$ for arbitrarily small $\delta>0$ and any $\sigma \ge 0$, which is almost optimal in the sense that it can be made arbitrarily close to the scaling-critical regularity $L^2$. For comparison, the recent local well-posedness theory for general cubic quasilinear Schr\"odinger equations \cite{ifrim_Global_2024, ifrim_global_2025a} reaches a threshold $1/2$ derivative above scaling in all dimensions, which is conjectured to be sharp for that class of problems. In the present geometric setting, we are able to go beyond this barrier and reach almost critical regularity, thanks to the hidden cancellation provided by the Gauss--Codazzi--Ricci structure. However, this gain comes at the cost of relying on the specific geometric structure of the SMCF: the argument does not yield a full Hadamard well-posedness theory (uniqueness and continuous dependence) at this almost critical level, as those would require controlling the linearized equation at the same regularity, which appears to lose the $1/2$ derivative. Nevertheless, the almost optimal \textit{a priori} bound represents a significant step forward for the two-dimensional SMCF and, to the best of our knowledge, provides the first example of a two-dimensional quasilinear dispersive geometric flow for which the regularity gap to scaling can be made arbitrarily small.

A parallel situation arises in the well-posedness theory of the KdV equation, where a priori bounds in $H^s(\mathbb{R})$ for $s\ge -4/5$, proved by Liu~\cite{Liu2015} via a modified energy method, provided the essential stepping stone towards the sharp $H^{-1}$ global well-posedness subsequently obtained by Killip and Visan~\cite{KillipVisan2019}. The KdV equation, however, is semilinear in nature, whereas the SMCF is a fully quasilinear geometric flow, making the problem substantially more difficult. That an almost critical a priori bound can be obtained in the present quasilinear setting is therefore a notable advance, and we expect it to play a similarly foundational role in the further development of the low-regularity theory for geometric dispersive equations.

The paper is organized as follows. Section~2 derives the full differentiated SMCF system under the modified heat gauge and modified heat coordinates: the quasilinear Schr\"odinger equation for $\lambda$ coupled to parabolic equations for the metric $g$ and the connection coefficients $A$. Section~3 collects the necessary preliminaries: Littlewood--Paley theory, the $L$-notation for multilinear operators, and the $\mathscr{N}$-notation for nonlinearities. In Section~4 we construct the initial data set satisfying the required gauge conditions at $t=0$. Section~5 formulates the bootstrap argument in the language of frequency envelopes. Section~6 contains the geometric core of the paper: we uncover the hidden divergence structure of the curvature bilinears via the Codazzi equations (Lemmas~\ref{hidden_1}--\ref{hidden_2}) and construct the gauge correction terms $W$ and $\mathcal{F}$ (Lemma~\ref{hidden_3}) that make the cancellation exact. Section~7 establishes the nonlinear estimates for the auxiliary variables $W$, $\mathscr{A}$ and for the pair $(\lambda,\bar{\lambda})$ that are needed to control the right-hand sides of the main equations. Section~8 rewrites the parabolic equations for $(h,A)$ in schematic form and proves the bootstrap bounds for these variables. Section~9 derives the mass and momentum balance laws for the frequency-localized Schr\"odinger flow, applies the div-curl lemma to obtain the required bilinear estimates, and closes the bootstrap argument.

\section{The differentiated equations and modified heat gauge}
This section is devoted to the derivation of the differentiated equations in modified heat coordinates and heat gauge. The main variables are the complexified gauge-independent second fundamental form $\lambda$, together with the auxiliary variables $(g,A)$, where $g$ is the induced metric on the immersed surface and $A$ denotes the connection coefficients of the normal bundle. 

\subsection{Compatibility conditions and evolution equations}
 We derive the differentiated equations for the skew mean curvature flow in \( \mathbb{R}^{2+2} \). We begin by introducing some necessary notation. 
 
 Let \( F \) denote a one-parameter family of immersions
\[
F : \mathbb{R}_+ \times \mathbb{R}^2 \rightarrow (\mathbb{R}^{2+2}, g_{\mathbb{R}^{2+2}}).
\]
For each \( t \in \mathbb{R}^+ \), we denote the submanifold by \( \Sigma_t = F(t,\mathbb{R}^2) \), its tangent bundle by \( T\Sigma_t \), and the normal bundle by \( N\Sigma_t \). The induced metric on $\Sigma_t$ and the corresponding Christoffel symbols are given by
\begin{equation}\label{def_g}
	g_{\alpha\beta} = \partial_{\alpha}F \cdot \partial_{\beta}F,\ \Gamma^{\gamma}_{\alpha \beta} = g^{\gamma \sigma}\pa^2_{\alpha \beta}F \cdot \pa_{\sigma}F.
\end{equation}
We use $\nabla_\alpha$ to denote the associated Levi-Civita connection on $\Sigma_t$.

The mean curvature \( \mathbf{H}(F) \) can be naturally identified with a section of the normal bundle. Using the Gauss relation, we obtain
\begin{equation}
  \mathbf{H}(F)   = \Delta_g F,
\end{equation}
where $\Delta_g$ is  the Laplace-Beltrami operator associated with $g$.
Since the normal bundle is a rank-two vector bundle, it is naturally equipped with the complex structure $J(F)$, which rotates a vector in the normal space counterclockwise by $\pi/2$.  We choose $\{\nu_1,\nu_2\}$ to be an orthonormal frame of $N\Sigma_t$ such that 
\begin{equation}
  \nu_2 = J(F) \nu_1,\ \nu_1 = -J(F) \nu_2.
\end{equation}
 The vectors $\{\nu_1,\nu_2,\pa_1 F, \pa_2 F\}$ form a frame at each point of the submanifold $\Sigma_t$, where $F_\alpha = \pa_\alpha F$ for $\alpha = 1,2$.


Define the tensors $\kappa,\tau$, the connection coefficients $A$, and the temporal component $B$ of the connection in the normal bundle by
\begin{align}
\kappa_{\alpha \beta} := \partial_{\alpha}F_{\beta} \cdot \nu_1, ~~\tau_{\alpha \beta} := \partial_{\alpha}F_{\beta} \cdot \nu_2, ~~ A_{\alpha} := \partial_{\alpha}\nu_1 \cdot \nu_2,~~ B := \partial_{t}\nu_1 \cdot \nu_2.  
\end{align}

We then complexify the normal frame $\{\nu_1,\nu_2\}$ and the second fundamental form as 
\begin{equation}
  m := \nu_1 + \sqrt{-1} \nu_2, ~~\lambda_{\alpha \beta} := \kappa_{\alpha \beta} +\sqrt{-1} \tau_{\alpha \beta}.
\end{equation}
In particular, we define the complex mean curvature $\psi$ by 
\begin{equation}
  \psi := \operatorname{Tr} \lambda.
\end{equation} 

We note that the choice of the orthonormal frame $\{\nu_1,\nu_2\}$ is not unique and will be specified in the subsequent discussion. The action of the $\mathrm{U}(1)$ gauge group on the normal frame is given by 
\begin{equation}
  \psi \to  e^{i\theta}\psi,\ \lambda\to e^{i\theta }\lambda,\ m \to  e^{i\theta}m,\ A_\alpha \to  A_\alpha - \pa_\alpha \theta
\end{equation}
for a real-valued function $\theta$.

We now express the compatibility conditions in the complexified form of the classical Gauss--Codazzi--Ricci equations. They take the following form.

The Gauss equations are given by
\begin{equation}
	R_{\sigma \gamma \alpha \beta} = \operatorname{Re}(\lambda_{\beta \gamma} \overline{\lambda}_{\alpha \sigma} - \lambda_{\alpha \gamma
} \overline{\lambda}_{\beta \sigma})  
\end{equation}

The Codazzi equations take the form
\begin{equation}\label{codazzi}
	\nabla_{\alpha}^A \lambda_{\beta\gamma } = \nabla_{\beta}^A \lambda_{\alpha\gamma },  \qquad (\nabla_{\alpha}^A := \nabla_{\alpha} + 
\sqrt{-1} A_{\alpha}).  
\end{equation}

The Ricci equations are expressed as
\begin{align}\label{Ricci_eq}
	\nabla_{\alpha}A_{\beta} - \nabla_{\beta}A_{\alpha} = \operatorname{Im}(\lambda_{\alpha}^\gamma \overline{\lambda}_{\beta \gamma}).
\end{align}

We next derive the evolution equation for $(\lambda, g, A)$. Differentiating the frame yields the following structure equations:
\begin{equation}\label{struc}
\begin{cases}
	\nabla_{\alpha}F_{\beta} = \operatorname{Re}(\overline{m} \lambda_{\alpha \beta}), \\
	\partial_{\alpha}^A m = -\lambda_{\alpha}^\gamma F_\gamma, \quad (\partial_{\alpha}^A := \partial_{\alpha} + \sqrt{-1} A_{\alpha}).
\end{cases}
\end{equation}

Denoting $V_\gamma :=\partial_t F\cdot F_\gamma$, we may rewrite the SMCF equations as 
\begin{equation}\label{SMCF_dF}
  \pa_t F = -\operatorname{Im}(\psi \bar{m}) + V^\gamma F_\gamma.
\end{equation}
Together with the structure equations~\eqref{struc} and the orthogonality relation $m\perp F_\alpha$, we obtain the equations of motion for the frame:
\begin{equation}\label{eq_frame}
	\left\{
\begin{aligned}
	&\partial_{t}F_{\alpha} = -\operatorname{Im}( \partial_{\alpha}^{A} \psi \cdot \overline{m} - \sqrt{-1} \lambda_{\alpha \gamma} V^ \gamma  \cdot \overline{m} ) + \operatorname{Im}( \psi \bar{\lambda}_{\alpha}^{\gamma} + \nabla_{\alpha} V^\gamma ) F_{\gamma}, \\
	&\partial_{t}^{B} m = -\sqrt{-1} ( \partial^{A,\alpha} \psi - \sqrt{-1} \lambda_{\gamma}^{\alpha} V^\gamma ) F_{\alpha}, 
	\\
	&\pa_t^B \lambda^\sigma_\alpha + \lambda_\alpha^\gamma(\operatorname{Im}(\psi \bar{\lambda}_\gamma^\sigma)+\nabla_\gamma V^\sigma) = \sqrt{-1}\nabla^A_\alpha(\pa^{A,\sigma}\psi-\sqrt{-1} \lambda^\sigma_\gamma V^\gamma),
\end{aligned}
\right.
\end{equation}
where \(\partial_{t}^{B} = \partial_{t} + \sqrt{-1}B \).

By definition \eqref{def_g} of $g$ and the first equation in \eqref{eq_frame}, we have the evolution equation for $g$:
\begin{equation}\label{dt_g}
  \partial_{t} g_{\alpha \beta} = 2 \operatorname{Im} ( \bar{\lambda}_{\alpha \beta}\psi  )+ \nabla_{\alpha }  V_\beta + \nabla_{
\beta}  V_\alpha.
\end{equation}

Using the relation $[\pa_t^B , \pa_\alpha^A] m = i(\pa_t A_\alpha - \pa_\alpha B)m$, we have the compatibility condition for $A$:
\begin{equation}\label{dt_A}
  	\partial_{t}A_{\alpha} - \partial_{\alpha}B = \operatorname{Re}(\lambda_{\alpha}^\gamma \partial_\gamma^A \overline{\psi}) - \operatorname{Im}(\lambda_{\alpha}^\gamma \overline{\lambda}_{\gamma \sigma}) V^\sigma.
\end{equation}

Using the last equation in \eqref{eq_frame}, we obtain the gauge-invariant Schr\"odinger equation for $\lambda$:
\begin{equation}
  \begin{aligned}
(\sqrt{-1} \partial_t+\nabla^\sigma\nabla_\sigma ) \lambda_{\alpha \beta}= & \sqrt{-1}(V-2 A)^\sigma \nabla_\sigma \lambda_{\alpha \beta}-\sqrt{-1} \nabla^\sigma A_\sigma \lambda_{\alpha \beta}\\
		&+\sqrt{-1} \lambda_\alpha^\gamma \nabla_\beta V_\gamma+\sqrt{-1} \lambda_\beta^\gamma \nabla_\alpha V_\gamma \\
		& +(B+ A^\sigma A_\sigma-V^\sigma A_\sigma) \lambda_{\alpha \beta}+\psi \operatorname{Re}(\lambda_{\alpha \delta} \bar{\lambda}_\beta^\delta) \\
		& -\operatorname{Re}(\lambda_{\sigma \delta} \bar{\lambda}_{\alpha \beta}-\lambda_{\sigma \beta} \bar{\lambda}_{\alpha \delta}) \lambda^{\sigma \delta}-\lambda_{\alpha \mu} \bar{\lambda}_\sigma^\mu \lambda_\beta^\sigma.
\end{aligned}
\end{equation}

\subsection{Gauge choices} 
The gauge choices consist of two components:
\begin{enumerate}
	\item The choice of coordinates on $\Sigma_t$, for which we impose the modified harmonic coordinate condition with suitable boundary conditions at infinity;
	\item The choice of an orthonormal frame on $N\Sigma_t$, for which we adopt the modified heat gauge, again under the assumption of flatness at infinity.
\end{enumerate}
The original heat gauge, proposed in \cite{HuT24}, leads to parabolic systems for $(g,A)$. Building on this, we introduce a modified gauge --- both for the coordinates and the orthonormal frame --- which incorporates additional correction terms beyond those present in the original formulation. These modifications are specifically designed to cancel unfavorable terms and to attain almost optimal low-regularity bounds; see the discussion below. We emphasize that while the idea of the heat gauge follows \cite{HuT24}, the present modified version contains essential refinements that enable the improved regularity estimates.

\subsubsection{The modified heat coordinates}

We fix the gauge conditions for the coordinates by choosing harmonic coordinates at $t=0$ and the modified heat coordinates for $t>0$.

At $t=0$, we require the coordinate functions $\{x_1,x_2\}$ to be globally Lipschitz solutions to the elliptic equations
\begin{equation}
  \Delta_g x_\alpha = 0,\qquad \alpha = 1,2,
\end{equation}
which can be expressed in terms of the Christoffel symbols as
\begin{equation}\label{Gam}
  g^{\alpha\beta} \Gamma_{\alpha\beta}^{\gamma} = 0.
\end{equation}
Using \eqref{Gam} and the definition of the Ricci curvature, equation \eqref{Gam} can be interpreted as an elliptic system for the metric components $g_{\alpha\beta}$:
\begin{equation}\label{eq_g}
  \begin{aligned}
    g^{\alpha\beta} \partial_{\alpha\beta}^2 g_{\gamma\sigma} 
    = &-\partial_{\gamma} g^{\alpha\beta} \partial_{\beta} g_{\alpha\sigma} 
      - \partial_{\sigma} g^{\alpha\beta} \partial_{\beta} g_{\alpha\gamma} 
      + \partial_{\gamma} g_{\alpha\beta} \partial_{\sigma} g^{\alpha\beta} \\
    &+ 2 g^{\alpha\beta} \Gamma_{\sigma\alpha,\nu} \Gamma_{\beta\gamma}^{\nu}
      - 2\operatorname{Re}\bigl( \lambda_{\gamma\sigma} \overline{\psi} - \lambda_{\alpha\gamma} \overline{\lambda}_{\sigma}^{\alpha} \bigr).
  \end{aligned}
\end{equation}

For $t>0$, we introduce the modified heat coordinates, where we require the coordinate functions $\{x_1,x_2\}$ to be globally Lipschitz solutions of the heat equations
\begin{equation}
  (\partial_t - \Delta_g - (V-W)^\gamma \partial_\gamma)x^\alpha = 0,\qquad \alpha = 1,2
\end{equation}
which can also be expressed in terms of the Christoffel symbols as
\begin{equation}\label{heat_coordinate}
  V^\gamma =g^{\alpha\beta} \Gamma_{\alpha\beta}^{\gamma}  + W^\gamma.
\end{equation}

Here $W$ denotes a correction term of the schematic form
\[
W \sim  \bigl( \bar{\lambda}_{\text{hi}} \cdot | D|^{-1} \lambda_{\text{hi}} \bigr)_{\text{low}},
\]
with the exact expression to be specified in Section~6 below. When $W = 0$, the above condition reduces exactly to the original heat coordinates introduced in \cite{HuT24}.

To derive the parabolic equations for $g$, we recall DeTurck's trick for the Ricci tensor. Let $\Gamma_\mu = g_{\mu \nu}\Gamma^\nu$ and $\Gamma^\nu = g^{\alpha\beta}\Gamma^\nu_{\alpha \beta}$. Then we have
\begin{equation}
  \begin{aligned}
    \nabla_\mu \Gamma_\nu + \nabla_\nu \Gamma_\mu &= g^{\alpha\beta} \partial_{\alpha\beta}^2 g_{\mu\nu} + 2 \operatorname{Ric}_{\mu\nu}\\
    &\quad + \partial_\mu g^{\alpha\beta} \Gamma_{\alpha\beta, \nu} + \partial_\nu g^{\alpha\beta} \Gamma_{\alpha\beta, \mu} - 2g^{\alpha\beta} \Gamma_{\nu\beta, \sigma} \Gamma^\sigma_{\alpha\mu}.
  \end{aligned}
\end{equation}

Together with the modified heat coordinate condition and the evolution equation \eqref{dt_g} for $g$, we obtain the parabolic equation for $g$:
\begin{equation}\label{eq_parabolic_g}
  \begin{aligned}
    \partial_t g_{\mu\nu} - g^{\alpha\beta} \partial_{\alpha\beta}^2 g_{\mu\nu}
    &= \nabla_\mu W_\nu + \nabla_\nu W_\mu + 2 \operatorname{Ric}_{\mu\nu} + 2\operatorname{Im}(\psi \bar{\lambda}_{\mu\nu})\\
    &\quad + \partial_\mu g^{\alpha\beta} \Gamma_{\alpha\beta, \nu} + \partial_\nu g^{\alpha\beta} \Gamma_{\alpha\beta, \mu} - 2g^{\alpha\beta} \Gamma_{\nu\beta, \sigma} \Gamma^\sigma_{\alpha\mu}.
  \end{aligned}
\end{equation}

The role of $W$ is precisely to cancel certain unfavorable terms in the high-high interactions of $2\operatorname{Im}(\psi \bar{\lambda}_{\mu\nu})$ appearing on the right-hand side of \eqref{eq_parabolic_g}. This cancellation is crucial for achieving nearly optimal low-regularity bounds; see the discussion below. 

\subsubsection{The modified heat gauge}
For the choice of orthonormal frame in the normal bundle \(N\Sigma_t\), we impose the Coulomb condition at \(t=0\) and the modified heat gauge for \(t>0\).

At \(t=0\), the Coulomb condition on the connection coefficients \(A|_{t=0} = A_0\) is
\begin{equation}\label{Cou}
  \nabla^\alpha (A_0)_\alpha = 0,
\end{equation}
which, together with \eqref{Ricci_eq}, forms an elliptic system for \(A_0\).

For \(t>0\), we impose the modified heat gauge for \(A\) and \(B\):
\begin{equation}\label{heat_gauge}
  \begin{aligned}
    &B = \nabla^{\alpha} A_{\alpha} + \mathcal{F},\\
    &\mathcal{F} := \delta^{\alpha \alpha'}\mathscr{R}_{\alpha'}\bigl(\mathscr{R}_{\gamma}\operatorname{Re}(\lambda^\gamma_\alpha \bar{\psi}) + \mathscr{R}_{\sigma}\operatorname{Im}(\lambda_\alpha^\gamma \bar{\lambda}^\sigma_\gamma) \bigr) + \frac{1}{2}|\psi|^2,
  \end{aligned}
\end{equation}
where \(\mathscr{R}_\alpha = (-\Delta)^{-\frac{1}{2}}\partial_\alpha\) are Riesz operators. The role of \(\mathcal{F}\) is to cancel certain unfavorable terms in the evolution equation for \(A\). More precisely, the term \(\partial_\alpha \mathcal{F}\) is designed to cancel the curl-free part of certain terms appearing in the parabolic equation for \(A\) below. This cancellation is essential for achieving nearly optimal low-regularity bounds. In the special case \(\mathcal{F} = 0\), the gauge condition reduces exactly to the original heat gauge condition introduced in \cite{HuT24}.

We now derive the parabolic equation for \(A\). First, using the Ricci equations \eqref{Ricci_eq}, we obtain
\begin{align}
  &~\partial_\alpha (\nabla^\sigma A_\sigma) \notag\\
  =& ~ \partial_\alpha (g^{\sigma \sigma'}\partial_{\sigma'} A_\sigma) - \partial_\alpha(\Gamma^\sigma A_\sigma) \notag \\
 = & ~ \partial_\alpha g^{\sigma \sigma'}\partial_{\sigma'} A_\sigma + g^{\sigma \sigma'}\partial_{\sigma'} (\partial_\alpha A_\sigma - \partial_\sigma A_\alpha) \notag\\
  & + g^{\sigma \sigma'}\partial^2_{\sigma \sigma'}A_\alpha - \partial_\alpha(\Gamma^\sigma A_\sigma) \notag \\
 = & ~ g^{\sigma \sigma'}\partial^2_{\sigma \sigma'}A_\alpha + \partial_\alpha g^{\sigma \sigma'}\partial_{\sigma'} A_\sigma - \partial_{\sigma'}g^{\sigma \sigma'} \operatorname{Im}(\lambda_{\alpha}^\gamma \overline{\lambda}_{\sigma \gamma}) \notag \\
  &  + \partial_{\sigma'}\operatorname{Im}(\lambda_\alpha^\gamma \bar{\lambda}^{\sigma'}_\gamma) - \partial_\alpha(\Gamma^\sigma A_\sigma) \label{paraA_derive_1}.
\end{align}

Next, we use the Codazzi equations to compute
\begin{align}
  \operatorname{Re}(\lambda_\alpha^\gamma \partial_\gamma^A \bar{\psi}) &= \operatorname{Re}(\lambda_\alpha^\gamma \nabla_\gamma^A \bar{\psi}) \notag \\
  &= \nabla_\gamma \operatorname{Re}(\lambda_\alpha^\gamma \bar{\psi}) - \operatorname{Re}(\nabla_\gamma^A \lambda_\alpha^\gamma \bar{\psi}) \notag \\
  &= \nabla_\gamma \operatorname{Re}(\lambda_\alpha^\gamma \bar{\psi}) - \operatorname{Re}(\nabla_\alpha^A \psi \bar{\psi}) \notag\\
  &= \nabla_\gamma \operatorname{Re}(\lambda_\alpha^\gamma \bar{\psi}) - \frac{1}{2}\partial_\alpha |\psi|^2 \label{paraA_derive_2}.
\end{align}

Substituting \eqref{paraA_derive_1} and \eqref{paraA_derive_2} into the evolution equation \eqref{dt_A} for \(A\) yields the parabolic equation for \(A\):
\begin{equation}\label{eq_A}
  \begin{aligned}
    &~\partial_t A_\alpha - g^{\sigma \sigma'}\partial^2_{\sigma \sigma'}A_\alpha \\
    =& ~\partial_\alpha g^{\sigma \sigma'}\partial_{\sigma'} A_\sigma - \partial_{\sigma'}g^{\sigma \sigma'} \operatorname{Im}(\lambda_{\alpha}^\gamma \overline{\lambda}_{\sigma \gamma}) - \partial_\alpha(\Gamma^\sigma A_\sigma) - \operatorname{Im}(\lambda_{\alpha}^\gamma \overline{\lambda}_{\gamma \sigma}) V^\sigma \\
    &  + \partial_\alpha \mathcal{F} + \partial_{\sigma'}\operatorname{Im}(\lambda_\alpha^\gamma \bar{\lambda}^{\sigma'}_\gamma) + \nabla_\gamma \operatorname{Re}(\lambda_\alpha^\gamma \bar{\psi}) - \frac{1}{2}\partial_\alpha |\psi|^2.
  \end{aligned}
\end{equation}
As the preceding computation shows, the term \(\partial_\alpha \mathcal{F}\) is precisely chosen to cancel the curl-free part of the combination \(\partial_{\sigma'}\operatorname{Im}(\lambda_\alpha^\gamma \bar{\lambda}^{\sigma'}_\gamma) + \partial_\gamma \operatorname{Re}(\lambda_\alpha^\gamma \bar{\psi}) - \frac{1}{2}\partial_\alpha |\psi|^2\), thereby enabling nearly optimal low-regularity bounds.

\subsection{Modified Schr\"odinger system}
We now summarize the full system of equations governing the variables \((g, \lambda, A)\).

First, the gauge-invariant Schr\"odinger equation for the complex second fundamental form \(\lambda\) reads
\begin{align} \label{eq_lam}
		\begin{cases}
		(\sqrt{-1} \partial_t+\nabla^\sigma\nabla_\sigma ) \lambda_{\alpha \beta}= & \sqrt{-1}(V-2 A)^\sigma \nabla_\sigma \lambda_{\alpha \beta}-\sqrt{-1} \nabla^\sigma A_\sigma \lambda_{\alpha \beta}\\
		&+\sqrt{-1} \lambda_\alpha^\gamma \nabla_\beta V_\gamma+\sqrt{-1} \lambda_\beta^\gamma \nabla_\alpha V_\gamma \\
		& +(B+ A^\sigma A_\sigma-V^\sigma A_\sigma) \lambda_{\alpha \beta}+\psi \operatorname{Re}(\lambda_{\alpha \delta} \bar{\lambda}_\beta^\delta) \\
		& -\operatorname{Re}(\lambda_{\sigma \delta} \bar{\lambda}_{\alpha \beta}-\lambda_{\sigma \beta} \bar{\lambda}_{\alpha \delta}) \lambda^{\sigma \delta}-\lambda_{\alpha \mu} \bar{\lambda}_\sigma^\mu \lambda_\beta^\sigma, \\
		\lambda(0, x)=\,\lambda_0(x). 
	\end{cases} 
\end{align}

Under our gauge choices, the advection field \(V\) and the connection coefficients \(A\) are determined by \((g, \lambda, A)\) via the modified heat coordinate condition \eqref{heat_coordinate} and the modified heat gauge condition \eqref{heat_gauge}, respectively. Moreover, the metric \(g\) and the connection coefficients \(A\) satisfy the following parabolic equations:
 \begin{align} 
		\begin{cases}
		\partial_t g_{\mu\nu} - g^{\alpha\beta} \partial_{\alpha\beta}^2 g_{\mu\nu}
     = \nabla_\mu W_\nu + \nabla_\nu W_\mu + 2 \operatorname{Re}(\lambda_{\mu \nu} \overline{\psi}  - \lambda_{\mu \sigma
} \overline{\lambda}^\sigma_{\nu}) \\
\qquad\qquad\qquad\qquad\quad\  + 2\operatorname{Im}(\psi \bar{\lambda}_{\mu\nu})  + \partial_\mu g^{\alpha\beta} \Gamma_{\alpha\beta, \nu}\\
\qquad\qquad\qquad\qquad\quad\  + \partial_\nu g^{\alpha\beta} \Gamma_{\alpha\beta, \mu} - 2g^{\alpha\beta} \Gamma_{\nu\beta, \sigma} \Gamma^\sigma_{\alpha\mu},\\
\partial_t A_\alpha - g^{\sigma \sigma'}\partial^2_{\sigma \sigma'}A_\alpha      = \partial_\alpha g^{\sigma \sigma'}\partial_{\sigma'} A_\sigma 
 - \partial_{\sigma'}g^{\sigma \sigma'} \operatorname{Im}(\lambda_{\alpha}^\gamma \overline{\lambda}_{\sigma \gamma})\\
\qquad\qquad\qquad\qquad\quad\   - \partial_\alpha(\Gamma^\sigma A_\sigma) 
  - \operatorname{Im}(\lambda_{\alpha}^\gamma \overline{\lambda}_{\gamma \sigma}) V^\sigma  + \partial_\alpha \mathcal{F}\\
 \qquad\qquad\qquad\qquad\quad\   + \partial_{\sigma'}\operatorname{Im}(\lambda_\alpha^\gamma \bar{\lambda}^{\sigma'}_\gamma) + \nabla_\gamma \operatorname{Re}(\lambda_\alpha^\gamma \bar{\psi}) - \frac{1}{2}\partial_\alpha |\psi|^2,\\
		V^\gamma=\Gamma^\gamma+W^\gamma, \ B = \nabla^\alpha A_\alpha +\mathcal{F}. 
	\end{cases} 
\end{align}

The initial data are prescribed as
\begin{equation}
  g(0,x) = g_0(x),\ A(0,x) = A_0(x),
\end{equation} 
where \(g_0\) satisfies the harmonic coordinate condition and \(A_0\) satisfies the Coulomb gauge condition. To ensure the solvability of the parabolic system, we impose the following asymptotic conditions at infinity:
 \begin{equation}
  g(\infty) = I_2,\  A(\infty)=0.
 \end{equation}
It is convenient to introduce the notation
\begin{equation}
  g = h + I_2,
\end{equation}
 so that $h$ vanishes at infinity.

 We now formulate the corresponding almost optimal low-regularity result for the differentiated system described above.
\begin{theorem} \label{thm:boot}
Fix $\delta>0$ be a sufficiently small positive number and let $\varepsilon>0$ be sufficiently small. Assume that the smooth initial data $(g_0,\lambda_0, A_0)$ satisfy the constraints \eqref{Gam}, \eqref{Cou} and
\begin{equation}
    \|h_0\|_{\dot{H}_x^{1-\delta}\cap\dot{H}^{1+\delta}} + \|(\lambda_0, A_0)\|_{H_x^{\delta}} \le \varepsilon \ll 1.
\end{equation}
Under the modified heat coordinates \eqref{heat_coordinate} and the modified heat gauge \eqref{heat_gauge}, the skew mean curvature flow is expressed as the modified Schr\"odinger equation \eqref{eq_lam} for $\lambda$ coupled with the parabolic system \eqref{eq_parabolic_g}--\eqref{eq_A} for $(g,A)$. This coupled system admits a unique solution $(h,\lambda,A)$ on the interval $[0,1]$, satisfying the bounds
\begin{align}
    &\|h\|_{C_t([0,1],\,\dot{H}_x^{1-\delta}\cap\dot{H}_x^{1+\delta})} \lesssim \varepsilon,\\
    &\|(\pa_x h, \lambda, A)\|_{C_t([0,1],\,H_x^{\delta+\sigma})} \lesssim \|(\pa_x h_0, \lambda_0, A_0)\|_{H_x^{\delta+\sigma}},\ \text{for}\ \sigma\ \ge 0.
\end{align}
\end{theorem}

\section{Notations and Preliminaries}

\subsection{Notations}
\begin{enumerate}
  \item Greek indices such as $\alpha, \beta, \gamma, \ldots$ range over $\{1,2\}$.
  \item We write $a \lesssim b$ to denote $a \leq C b$ for some universal constant $C > 0$.
  \item We introduce another constant $\delta'$ satisfying $0 < \delta' \ll \delta$.
  \item We adopt the convention that expressions involving $h$, $A$, or $\lambda$ are understood to be contracted with the metric $g$ whenever the context demands it. For example, $g^{\alpha\beta}\lambda_{\alpha \beta}$ denotes such a contracted form.
  \item For a function $u(t,x)$, we denote its spatial translation by $y \in \mathbb{R}^2$ as $u^y(t,x) := u(t, x - y)$.
  \item We define the Japanese bracket $\langle a \rangle := \sqrt{1 + |a|^2}$.
  \item Throughout this paper, all $L^p_t$-type norms in the time variable are understood to be taken over the unit interval $[0,1]$ unless explicitly stated otherwise. For example, we write
    \[
    L^2_{t,x} = L^2_t([0,1]; L^2_x).
    \]
\item Let $\mathscr{R}_\alpha := (-\Delta)^{-1/2} \partial_\alpha$ denote the Riesz operator for $\alpha = 1,2$, and write $\mathscr{R} = (\mathscr{R}_1, \mathscr{R}_2)$. Then for any vector field $v$ on $\mathbb{R}^2$, the Helmholtz decomposition is given by
\[
  v = \mathbb{P}_{\text{df}} v + \mathbb{P}_{\text{cf}} v,\qquad
  \mathbb{P}_{\text{cf}} v := -\mathscr{R}(\mathscr{R} \cdot v),\qquad
  \mathbb{P}_{\text{df}} v := v + \mathscr{R}(\mathscr{R} \cdot v),
\]
  where $\mathbb{P}_{\text{cf}}$ and $\mathbb{P}_{\text{df}}$ denote the curl-free and divergence-free projections, respectively.
  \item For a fixed $\alpha$, we write $\hat{x}_\alpha := (x_\beta)_{\beta \neq \alpha}$, i.e., the set of all spatial coordinates except $x_\alpha$. 
  \item We denote the spatial gradient by $\partial_x = (\partial_{x_1}, \partial_{x_2})$. The operators $|D|$ and $\langle D \rangle$ are defined as Fourier multipliers via
    \[
    \widehat{|D|f}(\xi) := |\xi| \hat{f}(\xi), \qquad 
    \widehat{\langle D \rangle f}(\xi) := \langle \xi \rangle \hat{f}(\xi) = \sqrt{1 + |\xi|^2}\hat{f}(\xi).
    \]
  \item Throughout the paper, we use the compact notation
    \[
    \mathscr{A} := (\partial_x h,\, A,\, W)
    \]
    to denote the collection of auxiliary variables that appear in the estimates.
\end{enumerate}
\subsection{Frequency decomposition and $\mathcal{T}^{(i)}_{k}$ operators}

\subsubsection{Littlewood-Paley decomposition}
We employ the standard inhomogeneous Littlewood-Paley frequency decomposition.

Let $\varphi$ be a smooth cutoff function supported in $\{|\xi| \leq 1\}$ and equal to $1$ on $\{|\xi| \leq 1/2\}$. For $k \in \mathbb{N}$, we define the inhomogeneous Littlewood-Paley operators $P_k$ by
\[
\widehat{P_k f}(\xi) = \chi_k(\xi) \hat{f}(\xi),
\]
where
\[
\chi_k(\xi) := 
\begin{cases}
  \varphi(2^{-k}|\xi|) - \varphi(2^{-k+1}|\xi|), & k \geq 1, \\
  \varphi(|\xi|), & k = 0.
\end{cases}
\]

For $j \in \mathbb{Z}$, the homogeneous Littlewood-Paley operators $\dot{P}_j$ are defined analogously by
\[
\widehat{\dot{P}_j f}(\xi) = \dot{\chi}_j(\xi) \hat{f}(\xi),
\quad
\dot{\chi}_j(\xi) := \varphi(2^{-j}|\xi|) - \varphi(2^{-j+1}|\xi|).
\]

For notational convenience, we introduce the following shorthand for any tensor $f$:
\begin{equation*}
  f_k := P_k f, \quad
  f_{|\cdot - k| \le j} := \sum_{k' = k-j}^{k+j} P_{k'} f.
\end{equation*}
The notations $f_{\le k}$, $f_{j \le \cdot \le j'}$, and their obvious variants are defined analogously.

In view of the bilinear estimates to be discussed below, for $k\ge 1$ we further decompose the operator $P_k$ as
\begin{equation}
 P_k = \sum_{\gamma = 1,2} P_{k,\gamma},\  P_{k,\gamma} :=  \Xi_\gamma(D) P_k,\ k\ge 1,
\end{equation}
where $\Xi_\gamma(D)$ are Fourier multipliers with symbols $\Xi_\gamma(\xi)$ satisfying $$\sum_{\gamma=1}^{2} \Xi_\gamma(\xi) = 1$$ for all $\xi$, and each $\Xi_\gamma(\xi)$ is supported in the region $\{ |\xi| \lesssim |\xi_\gamma| \}$. For convenience, we also use the shorthand
\[
f_{k,\gamma} := P_{k,\gamma} f.
\]
\subsubsection{Bony decomposition of products}

For Schwartz functions $f$ and $g$, the Bony paraproduct decomposition reads
\begin{equation}
  \begin{aligned}
    P_k(fg) = P_k(P_{\le k} f \cdot P_{|\cdot - k| \le 2} g) 
            + P_k(P_{\le k} g \cdot P_{|\cdot - k| \le 2} f) 
            + \sum_{\substack{|k_1 - k_2| \le 2, \\ k_1, k_2 \ge k-2}} P_k( f_{k_1} g_{k_2} ),
  \end{aligned}\label{Bony_decomp}
\end{equation}
where $f_{k} := P_{k} f$, $g_{k} := P_{k} g$. The same decomposition holds for the homogeneous operators $\dot{P}_k$ with the obvious modifications.

We schematically denote the low-high and high-low interaction terms by
\begin{equation}
  f_{\le k} \, g_{k}, \qquad g_{\le k} \, f_{k},
\end{equation}
and the high-high interaction by
\begin{equation}
  \Pi_k(f, g) := \sum_{\substack{|k_1 - k_2| \le 2, \\ k_1, k_2 \ge k-2}} P_k( f_{k_1} g_{k_2} ),
\end{equation}
which may be rewritten schematically as
\begin{equation}
  \Pi_k(f, g) = \sum_{k' \ge k} P_k( f_{k'} g_{k'} ) = \sum_{k' \ge k} P_k L^{(k')}( f_{k'}, g_{k'} ),
\end{equation}
where the latter expression employs a slight abuse of notation. In the same spirit, for $j \in \mathbb{Z}$ we write
\begin{equation}
  \Pi(f, g) := \sum_{|k_1 - k_2| \le 2} L( f_{k_1} g_{k_2} ), \qquad
  \Pi_{\ge j}(f, g) := \sum_{k \ge j} \Pi_k(f, g),
\end{equation}
so that $\Pi_{\ge j}(f, g)$ denotes the high-high interaction part whose frequencies are at least $2^j$.
\subsubsection{The $\mathcal{T}^{(i)}_{k}$ operators}

For $i = 1,2$ and $k \ge 0$, we define the operators $\mathcal{T}^{(i)}$ and $\mathcal{T}^{(i)}_{k}$ by
\begin{equation}
  \mathcal{T}^{(i)} = \Delta^{-1} \partial_i, \qquad 
  \mathcal{T}^{(i)}_{k} = \mathcal{T}^{(i)} \circ P_k.
\end{equation}
It is clear that
\begin{equation}
  \mathcal{T}^{(i)} = \sum_{k \ge 0} \mathcal{T}^{(i)}_{k}, \qquad 
  \mathcal{T}^{(i)} \partial_i = \operatorname{Id},
\end{equation}
where the summation over $i$ in the second identity is taken directly (not Einstein summation).
\subsection{Multilinear expressions} \label{Lnotation}

Following \cite{ifrim_Global_2024, Tao01}, we introduce a convenient notation for describing multilinear expressions of product type.

Throughout the paper, we denote by $L$ any multilinear operator of the form
\begin{equation}
  L(u_1, \dots, u_m)(x) = \int_{\mathbb{R}^{2m}} K(y_1, \dots, y_m) \, u_1^{y_1}(x) \cdots u_m^{y_m}(x) \, \mathrm{d}y_1 \cdots \mathrm{d}y_m,
\end{equation}
where $K$ is either an integrable kernel or, more generally, a bounded measure (thus encompassing, for example, product-type expressions). The specific kernel may vary from line to line, but we always assume that its total mass is uniformly bounded.

For applications involving frequency localization, we also introduce a scaled version $L^{(k)}$ of the multilinear form adapted to the frequency scale $2^{-k}$. It is defined by
\begin{equation}
  \begin{aligned}
    &~L^{(k)}(u_1, \dots, u_m)(x) \\
    =& ~\int_{\mathbb{R}^{2m}} 2^{2mk} K(2^{k}y_1, \dots, 2^{k}y_m) \, u_1^{y_1}(x) \cdots u_m^{y_m}(x) \, \mathrm{d}y_1 \cdots \mathrm{d}y_m,
  \end{aligned}
\end{equation}
where the kernel $K$ is taken to be a Schwartz function. As before, the kernel may change from line to line, but its total mass is required to be uniformly bounded. This scaled notation will be particularly useful when we study compositions with homogeneous Fourier multipliers and Littlewood-Paley operators $P_k$.

The introduction of this $L$-notation serves two main purposes. 

First, it provides a unified framework for expressing all nonlinear terms appearing in the sequel, thereby simplifying the presentation of the equations and the corresponding estimates. 

Second, and more importantly, the notation naturally accommodates spatial translations of individual factors via the shifts $u^{y_j}(x)=u(x-y_j)$. This is particularly useful because, unlike linear estimates, which are translation-invariant, bilinear and multilinear estimates are not invariant under independent translations of the factors. By keeping the translation parameters explicit in the kernel representation, the $L$-notation allows us to reduce the analysis to a setting where each factor is suitably translated. In this way, the $L$-notation streamlines the treatment of estimates that would otherwise be complicated by the lack of independent translation invariance.

This $L$-notation also proves useful for expressing compositions with Littlewood-Paley multipliers when the fine structure of the multipliers is not needed. For example, we can write
\begin{equation}
  \begin{aligned}
    L(P_k u_1, \dots, u_m) &= L(u_1, \dots, u_m),\\
    L(\partial_x P_{\le k} u_1, \dots, u_m) &= 2^k L(P_{\le k} u_1, \dots, u_m).
  \end{aligned}
\end{equation}
The same identities hold for $P_{>k}$, $P_{<k}$, etc. In particular, for derivatives of the homogeneous Littlewood-Paley operators $P_k$ and $P_{k,\gamma}$ (with $k \ge 1$), we have
\begin{equation}
  \begin{aligned}
    L(P_k u_1, \dots, u_m) &= 2^{-k} L(\partial_x P_k u_1, \dots, u_m),\\
    L(P_{k,\gamma} u_1, \dots, u_m) &= 2^{-k} L(\partial_\gamma P_{k,\gamma} u_1, \dots, u_m).
  \end{aligned}
\end{equation}

As noted above, multilinear estimates are not invariant under independent translations of the factors. To obtain bounds for $L$ in terms of such estimates, we consider translation-adjusted hypotheses. Specifically, suppose we have an estimate of the form
\[
\sup_{y_2,\dots,y_m} \| u_1 \, u_2^{y_2} \cdots u_m^{y_m} \|_X \le \mathcal{C},
\]
where $\|\cdot\|_X$ is a translation-invariant norm. Then for any multilinear form $L$ with an integrable kernel, we obtain
\begin{align*}
  \|L(u_1,\dots,u_m)\|_X 
  &\le \int |K(y_1,\dots,y_m)| \, \| u_1^{y_1} u_2^{y_2} \cdots u_m^{y_m} \|_X \, \mathrm{d}y_1\cdots\mathrm{d}y_m \\
  &= \int |K(y_1,\dots,y_m)| \, \| u_1 u_2^{y_2} \cdots u_m^{y_m} \|_X \, \mathrm{d}y_1\cdots\mathrm{d}y_m \\
  &\lesssim \mathcal{C} \cdot \|K\|_{L^1}.
\end{align*}
Thus, as long as the kernel $K$ has uniformly bounded total mass, the estimate for $L$ follows from the translation-invariant bound with suprema over translations.

We now turn to the localized multilinear forms $L^{(k)}$. Suppose we only have a weaker bound of the form
\[
\sup_{y_2,\dots,y_m} \| u_1 \, u_2^{y_2} \cdots u_m^{y_m} \|_X \le \mathcal{C} \, \bigl\langle 2^{k}(|y_2| + \cdots + |y_m|) \bigr\rangle,
\]
where the right-hand side exhibits extra loss. Then, due to the rapid decay of the kernel $K$ at scale $2^{-k}$ (recall that $K$ is a Schwartz function in the definition of $L^{(k)}$), we can still conclude that
\[
\| L^{(k)}(u_1, \dots, u_m) \|_X \lesssim \mathcal{C}.
\]

Another typical situation where the $L$-notation proves useful is in the treatment of commutator expressions.

\begin{lemma}\label{lem:commutator}
  Let $F, G$ be Schwartz functions and $P^{y_0}_k F := (P_k F)^{y_0}$.  Then, for $Q_k \in \{P_k, P_{k,\gamma}\}$, we have
  \begin{equation}\label{commu}
    [Q_k, F]G = 2^{-k} L^{(k)}(\partial_x F, G).
  \end{equation}
  Moreover, for the translated operator $P_k^{y_0}$,
  \begin{equation}\label{commu1}
    [P_k^{y_0}, F]G = 2^{-k} L^{(k)}(\partial_x F, G)^{y_0}- y_0 \cdot \int_0^1 \partial_x F^{s y_0} \, G_{k}^{y_0} \, \mathrm{d}s.
  \end{equation}
  Hence
  \begin{equation}
    H\cdot [P_k^{y_0}, F]G = \langle 2^k y_0\rangle 2^{-k} L\big(F, L^{(k)}(G,H)\big).
  \end{equation}
\end{lemma}

\begin{proof}
  For \eqref{commu}, recall that the convolution kernel of $Q_k$ is $2^{2k} \zeta(2^k z)$ for some Schwartz function $\zeta$.  A direct computation gives
  \begin{align}
    [Q_k, F]G(x) = -2^{-k} \int_0^1 \int_{\mathbb{R}^2} (2^k z) \, 2^{2k} \zeta(2^k z) \cdot \partial_x F(x - s z) \, G(x - z) \, \mathrm{d}z \, \mathrm{d}s,
  \end{align}
  which is precisely of the form $2^{-k} L^{(k)}(\partial_x F, G)$ thanks to the rapid decay of $\zeta$.

  To prove \eqref{commu1}, we  expand the commutator as
  \begin{align}
    [P_k^{y_0}, F]G = ([P_k, F]G)^{y_0} +  (F^{y_0} - F) G^{y_0}_k.
  \end{align}
  Applying \eqref{commu} to the first term and the elementary identity
  \begin{align}
    F(x-y_0) - F(x) = -y_0 \cdot \int_0^1 \partial_x F(x - s y_0) \, \mathrm{d}s
  \end{align}
  to the second, we obtain \eqref{commu1}.
\end{proof}

\subsection{The $\mathscr{N}$-notation}
To efficiently estimate the nonlinear terms arising in the equations, we introduce the following $\mathscr{N}$-notation. This notation is designed to capture the precise cancellations and weight exchanges that occur when integrating against functions of bounded variation in the div-curl lemma or against kernels with limited regularity in the interaction Morawetz estimates. 

\begin{equation}\label{def_N}
  \begin{aligned}
      |F|_{\mathscr{N}} := &\Big|\int F\ \mathrm{d}t \mathrm{d}x\Big| + \max_{\alpha = 1,2}\sup_{\|u(x_\alpha)\|_{L^1_{x_\alpha}}\le 1} \Big|\int \Big(\int^{x_\alpha}_{-\infty} u\ \mathrm{d}x^{\prime}_{\alpha}\Big) F\ \mathrm{d}t \mathrm{d}x\Big| \\
      & + \max_{\alpha = 1,2}\sup_{\|v\|_{L^1_x}\le 1} \Big|\int a_\alpha(x-y) v(y) F(x)\ \mathrm{d}t \mathrm{d}x\mathrm{d}y\Big|,
  \end{aligned}
\end{equation}
where $a(x) = |x|, a_\alpha(x):= (\pa_\alpha a)(x)$.

The advantage of the $\mathscr{N}$-notation, as opposed to using the space $L^1_{t,x}$, is that it permits a redistribution of derivatives via Plancherel's theorem. This is encapsulated in the following technical lemma.
\begin{lemma}\label{lem:trade}
  For any Schwartz functions $F,G$, we have
  \begin{equation}
    \big||D|^{\frac{1}{2}}F\cdot G\big|_{\mathscr{N}}\lesssim   \|\langle D\rangle^{\delta'} F\|_{L^2_{t,x}}\| \langle D\rangle^{\frac{1}{2}+\delta'} G\|_{L^2_{t,x}},
  \end{equation}
   where $\delta'>0$ is a small constant defined as before.
\end{lemma}
\begin{proof}
  We begin by introducing two auxiliary functions that will absorb the test functions appearing in the definition of $\mathscr{N}$. Define
  \begin{equation}
    \mathscr{V}_1 = \int^{x_\alpha}_{-\infty} u\ \mathrm{d}x'_\alpha, \quad
    \mathscr{V}_2 = \int \partial_\alpha a(x-y) v(y) \, \mathrm{d}y, \quad
    \mathscr{V} = (\mathscr{V}_1, \mathscr{V}_2),
  \end{equation}
  where $a(x) = |x|$.

  It is clear that these functions are uniformly bounded in $L^\infty_x$:
  \begin{equation}
    \| \mathscr{V} \|_{L^\infty_x} \lesssim 1.
  \end{equation}

In view of the definition \eqref{def_N} of the $\mathscr{N}$-norm, it suffices to estimate expressions of the form
  \begin{equation}
    \int |D|^{\frac{1}{2}} F \cdot (\mathscr{V} G) \, \mathrm{d}t \mathrm{d}x. \label{tech_N_0}
  \end{equation}

  We apply the homogeneous Bony decomposition to the product $\mathscr{V} G$. This yields
  \begin{align}
   &~\int |D|^{\frac{1}{2}} F \cdot (\mathscr{V} G) = \sum_{j} \int |D|^{\frac{1}{2}} \dot{P}_{|\cdot-j|\le 2}F \cdot \dot{P}_j (\mathscr{V} G)\nonumber\\
   = &  ~ \sum_{j} \int 2^{{\frac{j}{2}}} L\big(\dot{P}_{|\cdot-j|\le 2}F ,\dot{P}_j (\mathscr{V}\cdot  \dot{P}_{\ge j-2}G)\big)\label{tech_N_1}\\
   &  +   \sum_{j} \int 2^{{\frac{ j}{2}} } L\big(\dot{P}_{|\cdot-j|\le 2}F, \dot{P}_j (\dot{P}_{ |\cdot-j|\le 2}\mathscr{V} \cdot \dot{P}_{\le j-2}G)\big)\label{tech_N_2},
  \end{align}
where we have used the fact that $|D|^{1/2}$ acts as a multiplier of order $2^{j/2}$ on frequencies $\sim 2^j$, and we have separated the low- and high-frequency parts of $G$ in the two terms \eqref{tech_N_1} and \eqref{tech_N_2} respectively.

We first treat \eqref{tech_N_1}. In this term, $G$ is localized at frequencies $\ge 2^{j-2}$. Using the boundedness of $\mathscr{V}$ in $L^\infty_x$ and the translation invariance of the $L$-notation, we obtain
  \begin{align}
    \eqref{tech_N_1}&\lesssim \sum_{j}\|\mathscr{V}\|_{L^\infty_x}    \|{P}_{|\cdot-j|\le 2}F\|_{L^2_{t,x}}2^{{\frac{1}{2}} j}\|\dot{P}_{\ge j-2}G\|_{L^2_{t,x}} \nonumber\\
&\lesssim \|F\|_{L^2_{t,x}}\|2^{{\frac{j}{2}} } \dot{P}_{\ge j-2}G\|_{\ell^2_j L^2_{t,x}}\notag\\
&\lesssim  \|F\|_{L^2_{t,x}}\||D|^{\frac{1}{2}}G\|_{L^2_{t,x}}.\label{tech_N_3}
  \end{align}

We now turn to \eqref{tech_N_2} and consider the two auxiliary functions $\mathscr{V}_1$ and $\mathscr{V}_2$ separately.

  For the contribution involving $\mathscr{V}_1$, we first note that $\partial_x \mathscr{V}_1 = u$, and hence
  \begin{equation}
    \| \partial_x \mathscr{V}_1 \|_{L^1_{x_\alpha}} = \| u \|_{L^1_{x_\alpha}} \le 1.
  \end{equation}
  We distinguish between $j \ge 0$ and $j \le 0$  and estimate
\begin{align}
 &~  \big|\sum_{j}\int 2^{{\frac{j}{2}}} L\big(\dot{P}_{|\cdot-j|\le 2}F, \dot{P}_{ |\cdot-j|\le 2}\mathscr{V}_1 \cdot \dot{P}_{\le j-2}G  \big)\mathrm{d}t \mathrm{d}x \big|\notag\\
  \lesssim&~   \big|\sum_{j\ge 0}\int    2^{-\frac{j}{2}} L\big(\dot{P}_{|\cdot-j|\le 2}F, \dot{P}_{ |\cdot-j|\le 2}\pa_x\mathscr{V}_1,\dot{P}_{\le j-2}  G \big)\mathrm{d}t \mathrm{d}x \big|\notag \\
  &  +  \big|\sum_{j\le 0}\int    2^{ \frac{j}{2}} L\big(\dot{P}_{|\cdot-j|\le 2}F, \dot{P}_{ |\cdot-j|\le 2} \mathscr{V}_1,\dot{P}_{\le j-2}  G \big)\mathrm{d}t \mathrm{d}x \big|\notag \\
 \lesssim &~ \sum_{j\ge 0}2^{-\frac{j}{2} }\|\dot{P}_{|\cdot-j|\le 2}F\|_{L^2_{t,\hat{x}_\alpha}L^\infty_{x_\alpha}}\|\dot{P}_{\le j-2}G\|_{L^2_{t,\hat{x}_\alpha}L^\infty_{x_\alpha}} \|\pa_x \mathscr{V}_1\|_{L^1_{x_\alpha}}\notag\\
  &  + \sum_{j\le 0}2^{ \frac{j}{2} }\|\dot{P}_{|\cdot-j|\le 2}F\|_{L^2_{t,x} }\|\dot{P}_{\le j-2}G\|_{L^2_{t,x}} \|  \mathscr{V}_1\|_{L^\infty_{x }}\notag\\
  \lesssim&~ \sum_{j\ge 0} \|\dot{P}_{|\cdot-j|\le 2}F\|_{L^2_{t,x}}\|  \dot{P}_{\le j-2}G\|_{ L^2_{t,\hat{x}_\alpha}L^\infty_{x_\alpha}} + \|F\|_{L^2_{t,x}}\|G\|_{L^2_{t,x}}\notag\\
 \lesssim & ~\|\langle D\rangle^{  \delta' }F\|_{L^2_{t,x}}\|   \langle D\rangle^{ \frac{1}{2}+\delta' } G\|_{L^2_{t,x} }.\label{tech_N_4}
\end{align}

For the contribution involving $\mathscr{V}_2$, we interpret the convolution with kernel $\partial_\alpha a$ as a homogeneous multiplier of order $-2$ whose Fourier symbol is $ \xi_\alpha|\xi|^{-3}$. Consequently, $\mathscr{V}_2$ contributes a factor $2^{-2j}$ at frequency $2^j$. Using this, we estimate
\begin{align}
   &~\big|\sum_{j}\int 2^{\frac{j}{2} } L\big(\dot{P}_{|\cdot-j|\le 2}F, \dot{P}_{ |\cdot-j|\le 2}\mathscr{V}_2 \cdot \dot{P}_{\le j-2}G  \big)\mathrm{d}t \mathrm{d}x \big|\notag\\
   \lesssim& ~\big|\sum_{j}\int 2^{-\frac{3j}{2} } L\big(\dot{P}_{|\cdot-j|\le 2}F, \dot{P}_{ |\cdot-j|\le 2}v \cdot \dot{P}_{\le j-2}G  \big)\mathrm{d}t \mathrm{d}x \big|\notag\\
    \lesssim& ~ \sum_{j} 2^{-\frac{3j}{2} } \|\dot{P}_{|\cdot-j|\le 2}F\|_{L^2_{t,x}} \|\dot{P}_{|\cdot-j|\le 2}v\|_{L^2_x}\|\dot{P}_{\le j-2}G \|_{L^2_{t}L^\infty_{x}}\notag\\
    \lesssim& ~ \sum_{j} 2^{-\frac{ j}{2} } \|\dot{P}_{|\cdot-j|\le 2}F\|_{L^2_{t,x}} \|\dot{P}_{|\cdot-j|\le 2}v\|_{L^1_x}\|\dot{P}_{\le j-2}G \|_{L^2_{t}L^\infty_{x}}\notag\\
    \lesssim& ~ \|F\|_{L^2_{t,x}}\|2^{-\frac{ j}{2} }\dot{P}_{\le j-2}G \|_{\ell^2_j L^2_{t}L^\infty_{x}}\notag\\
   \lesssim& ~ \|F\|_{L^2_{t,x}}\||D|^{\frac{1}{2}}G\|_{L^2_{t,x}}.\label{tech_N_5}
\end{align}

Finally, combining the estimates \eqref{tech_N_3}, \eqref{tech_N_4} and \eqref{tech_N_5}, we obtain
  \begin{equation}
    \bigl| |D|^{\frac{1}{2}} F \cdot G \bigr|_{\mathscr{N}} \lesssim \| \langle D \rangle^{\delta'} F \|_{L^2_{t,x}} \| \langle D \rangle^{\frac{1}{2} + \delta'} G \|_{L^2_{t,x}},
  \end{equation}
  which is exactly the claimed estimate. This completes the proof.
 \end{proof}
 
\section{Initial data set}

In this section, we study the gauge conditions at $t=0$. More precisely, we construct harmonic coordinates $y = x + \phi(x)$ for the initial metric $g_0$. Using this parametrization of $\Sigma_0$, we obtain an orthonormal frame via the Coulomb gauge, which determines $A_0$ and $\lambda_0$ through the compatibility conditions. The arguments follow those in \cite[Sect.~4]{HuT24}, adapted to the present setting.

For brevity, we introduce some notation and preliminaries. Let $F: \mathbb{R}^2_x \to \mathbb{R}^4$ be an immersion with induced metric $g$ given by \eqref{def_g}. Given the change of coordinates $y = x + \phi(x)$, we denote
\[
\tilde{F}(y) := F(x(y)),
\]
and its induced metric by
\[
\tilde{g}_{\alpha\beta} = \partial_{y_\alpha} \tilde{F} \cdot \partial_{y_\beta} \tilde{F}.
\]
We also write
\[
\tilde{h} = \tilde{g} - I_2, \qquad \frac{\partial x}{\partial y} = I_2 + \mathcal{P}(\partial_x \phi),
\]
where $\mathcal{P}$ is an algebraic function of $\partial_x \phi$.

We also introduce the following Sobolev embeddings involving the almost scale-invariant space $X = \dot{H}^{1-\delta} \cap \dot{H}^{1+\delta}$. Using the embedding $X \hookrightarrow L^\infty$, the algebraic property follows directly:
\begin{equation}
  \|f_1 f_2\|_{X} \lesssim \|f_1\|_{X} \|f_2\|_{X}, \label{eq:algebra_X}
\end{equation}
and the Moser-type inequality
\begin{equation}
  \|F(u)\|_{X} \le C(F, \|u\|_{L^\infty}) \|u\|_{X}, \label{eq:moser_X}
\end{equation}
where $F$ is a smooth function with uniformly bounded derivatives satisfying $F(0) = 0$.

We also use the following Sobolev embeddings, which are a direct consequence of the paraproduct decomposition.
\begin{equation}\label{eq:Sobolev}
    \|f_1 f_2\|_{H^\sigma}\lesssim \|f_1\|_{H^\sigma} \|f_2\|_{L^\infty\cap \dot{H}^{1}},\ \text{for}\ \sigma \in [\delta,1-\delta].
\end{equation}

To transfer Sobolev norms from the $x$ coordinates to the $y$ coordinates, we apply the following lemma; its original proof can be found in \cite{HuT24}.

\begin{lemma}[Lemma 4.3 of \cite{HuT24}]\label{lem_change_coor}
  Let the change of coordinates $y = x + \phi(x)$ satisfy the smallness condition $\|\partial_x \phi\|_{\dot{H}_x^{1-\delta} \cap \dot{H}_x^{1+\delta}} \ll 1$. Define the linear operator $T$ by $T(f)(y) = f(x(y))$ for any function $f \in L^2(\mathrm{d}x)$. Then we have
  \begin{align}
    &\|T(f)(y)\|_{H_y^\sigma} \lesssim \|f(x)\|_{H_x^\sigma}, \quad \sigma \in [0, 1+\delta], \\
    &\|T(f)(y)\|_{\dot{H}_y^\alpha } \lesssim \|f(x)\|_{\dot{H}_x^\alpha }, \quad \alpha \in [0, 1+\delta].
  \end{align}
\end{lemma}

\begin{proof}
  For completeness, we sketch the proof. By the smallness condition on $\partial_x \phi$, together with the algebraic estimate \eqref{eq:algebra_X} and the Moser-type inequality \eqref{eq:moser_X} for $X$, we have
  \begin{equation}
    \|\mathcal{P}(\partial_x \phi)\|_{L^\infty_x} \lesssim \varepsilon.
  \end{equation}
  Therefore,
  \begin{align}
    \|T(f)(y)\|_{L_y^2} &\lesssim \|f(x) \sqrt{1 + \mathcal{P}(\partial_x \phi)}\|_{L_x^2} \lesssim \|f(x)\|_{L_x^2},\\
    \|\partial_y T(f)(y)\|_{L_y^2} &\lesssim \|(I + \mathcal{P}) \partial_x f(x) \sqrt{1 + \mathcal{P}}\|_{L_x^2} \lesssim \|\partial_x f(x)\|_{L_x^2},
  \end{align}
  which gives the desired estimates for Sobolev indices $\sigma,\alpha \in [0,1]$ by interpolation. For higher regularity, we proceed by induction on the regularity index, differentiating the estimates obtained at the previous step. For $\alpha >1$, we have
  \begin{align}
    \|T(f)(y)\|_{\dot{H}_y^\alpha } &\lesssim \|\partial_y T(f)(y)\|_{\dot{H}_y^{\alpha-1}} \\
    &\lesssim \|T((I+\mathcal{P})\partial_x f)(y)\|_{\dot{H}_y^{\alpha-1}} \\
    &\lesssim \|(I+\mathcal{P})\partial_x f(x)\|_{\dot{H}_x^{\alpha-1}} \\
    &\lesssim \|f(x)\|_{\dot{H}_x^{\alpha}},
  \end{align}
  where we used the fact that $\|\mathcal{P}\|_{X_x} \lesssim \varepsilon$ in the last line, which follows from \eqref{eq:algebra_X} and \eqref{eq:moser_X}.
\end{proof}

We are now ready to prove the following proposition.

\begin{proposition}\label{init_data}
  Given an immersion $F: \mathbb{R}^2 \to (\mathbb{R}^4, g_{\mathbb{R}^4})$ with induced metric $g = I_2 + h$ such that $(h, F)$ satisfy the smallness condition
  \begin{equation}
    \|h\|_{X_x} + \|\mathbf{H}(F)\|_{H^{\delta}_x} \le \varepsilon,
  \end{equation}
  there exists a change of coordinates $y = x + \phi(x)$ with $\phi$ uniformly small and $\partial_x \phi(\infty) = 0$, unique modulo constants, such that the new coordinates $y$ are global harmonic coordinates. Moreover, we have the bound
  \begin{equation}
    \|\partial_x \phi\|_{X_x} \lesssim \|h\|_{X_x}, \label{init_bound_1}
  \end{equation}
  and in the new coordinates $y$, the metric and the mean curvature satisfy
  \begin{equation}
    \|\tilde{h}\|_{\dot{H}_y^{1-\delta} \cap \dot{H}_y^{1+\delta}} + \|\pa_y^2 \tilde{F}\|_{H^{\delta}_y} \lesssim \varepsilon. \label{init_bound_2}
  \end{equation}
  Furthermore, under the harmonic coordinate condition \eqref{Gam} for $g$ and the Coulomb gauge condition \eqref{Cou} for $A$, we have the following bounds for the complex second fundamental form $\lambda$ and the connection coefficients $A$:
  \begin{equation}
    \|(\lambda, A)\|_{H_y^{\delta}} \lesssim \varepsilon. \label{init_bound_3}
  \end{equation}
\end{proposition}

\begin{proof}
  \textbf{Step 1. Solving for $\phi$ and proving the bound \eqref{init_bound_1}.} We begin by solving for the function $\phi$ such that $y = x + \phi(x)$ are harmonic coordinates for $\tilde{g}$, where $h = g - I_2$ satisfies
  \begin{equation}
    \|h\|_{X_x} \le \varepsilon.
  \end{equation}

  By the harmonic coordinate condition \eqref{Gam}, the equation for $\phi$ reads
  \begin{equation}
    \Delta_g (x + \phi(x)) = 0,
  \end{equation}
  which in turn yields
  \begin{equation}
    \Delta_g \phi^\gamma = \Gamma^\gamma.
  \end{equation}
  We write the equation schematically as
  \begin{equation}\label{eq_phi}
    \Delta \phi = \partial_x( h \cdot \partial_x \phi) + g \cdot \partial_x h \cdot \partial_x \phi + g \cdot \partial_x h.
  \end{equation}
  By the assumption on $h$, we work in the space
  \begin{equation}
    \{\phi : \|\partial_x \phi\|_{X} < \infty\}.
  \end{equation}
  We now derive an \textit{a priori} bound for $\partial_x \phi$. We use \eqref{eq_phi} to estimate
  \begin{align}
    \|\partial_x \phi\|_{X} \lesssim \|\mathscr{R} h\|_{X} +  \|\mathscr{R}(h \cdot \partial_x \phi)\|_{X} + \bigl\| |\nabla|^{-1} \mathscr{R}[\partial_x h \cdot (\partial_x \phi,h)] \bigr\|_{X}.
  \end{align}
  For the second term, we apply the algebraic property \eqref{eq:algebra_X} to obtain
  \begin{equation}
    \|\mathscr{R}(h \cdot \partial_x \phi)\|_{X} \lesssim \|h\|_{X} \|\partial_x \phi\|_{X}.
  \end{equation}
  For the third term, we use Sobolev embeddings and the fractional Leibniz rule together with \eqref{eq:algebra_X} and \eqref{eq:moser_X} to obtain
  \begin{align}
    &\bigl\| |\nabla|^{-1} \mathscr{R}[\partial_x h \cdot (\partial_x \phi, h)] \bigr\|_{X}\notag\\
    &\lesssim \bigl\| |\nabla|^{-\delta}\mathscr{R}[\partial_x h \cdot (\partial_x \phi, h)] \bigr\|_{L^2_x}
      + \bigl\| |\nabla|^{\delta} \mathscr{R}[\partial_x h \cdot (\partial_x \phi, h)] \bigr\|_{L^2_x} \notag \\
    &\lesssim \|h\|_{X} \|(\partial_x \phi, h)\|_{X}.
  \end{align}
  Combining the above estimates yields the \textit{a priori} bound
  \begin{equation}
    \|\partial_x \phi\|_{X} \lesssim \|h\|_{X} \|\partial_x \phi\|_{X} + \|h\|_{X} (1+\|h\|_X).
  \end{equation}
  Together with the smallness condition and the contraction mapping principle, we obtain a solution $\phi$ satisfying
  \begin{equation}
    \|\partial_x \phi\|_{X} \lesssim \varepsilon.
  \end{equation}
\textbf{Step 2. Proof of the bound \eqref{init_bound_2} for $(\tilde{h}, \tilde{F})$.} 
In view of Lemma \ref{lem_change_coor}, we immediately obtain the estimate for $\tilde{h}$ 
\begin{equation}
  \|\tilde{h}\|_{\dot{H}^{1-\delta}_y \cap \dot{H}^{1+\delta}_y} \lesssim \varepsilon.
\end{equation}

To establish the bound for $\partial_y^2 \tilde{F}$, we first note that the mean curvature $\mathbf{H}(F)$ is independent of the choice of coordinates. Consequently,
\begin{equation}
  \|\mathbf{H}(\tilde{F})\|_{H^{\delta}_y} \lesssim \|\mathbf{H}(F)\|_{H^{\delta}_x} \le \varepsilon.
\end{equation}

Let $\widetilde{\Gamma}$ denote the Christoffel symbols of the metric $\tilde{g}$. Using Sobolev embedding \eqref{eq:Sobolev}, we estimate the following nonlinear terms 
\begin{align}
  \|\widetilde{\Gamma} \cdot \partial_y \tilde{F}\|_{H^{\delta}_y} 
  &\lesssim \|\partial_y \tilde{h}\|_{H^{\delta}_y} \bigl( \|\partial_y \tilde{F}\|_{L^\infty_y} + \|\partial_y \tilde{F}\|_{\dot{H}^{1 }_y} \bigr) \nonumber\\
  &\lesssim \varepsilon \bigl( \|\tilde{g}\|_{L^\infty_y}^{1/2} + \|\partial_y^2 \tilde{F}\|_{H^{\delta}_y} \bigr) \nonumber\\
  &\lesssim \varepsilon \bigl( 1 + \|\partial_y^2 \tilde{F}\|_{H^{\delta}_y} \bigr), \\[4pt]
  \|\tilde{h} \cdot \partial_y^2 \tilde{F}\|_{H^{\delta}_y}
  &\lesssim \|  \tilde{h}\|_{L^{\infty}_y\cap \dot{H}^{1}_y} \|\partial_y^2 \tilde{F}\|_{H^{\delta}_y}  \nonumber\\
  &\lesssim \varepsilon \|\partial_y^2 \tilde{F}\|_{H^{\delta}_y},
\end{align}

Now recall that $\Delta_y \tilde{F} = \Delta_{\tilde{g}} \tilde{F} + \tilde{h} \cdot \partial_y^2 \tilde{F} + \tilde{g} \cdot \widetilde{\Gamma} \cdot \partial_y \tilde{F}$. Using the estimates above, we obtain
\begin{align}
  \|\partial_y^2 \tilde{F}\|_{H^{\delta}_y}
  &\lesssim \|\mathscr{R}^2 (\Delta_y \tilde{F})\|_{H^{\delta}_y} \nonumber\\
  &\lesssim \bigl\| \mathscr{R}^2 \bigl( \Delta_{\tilde{g}} \tilde{F} + \tilde{h} \cdot \partial_y^2 \tilde{F} + \tilde{g} \cdot \widetilde{\Gamma} \cdot \partial_y \tilde{F} \bigr) \bigr\|_{H^{\delta}_y} \nonumber\\
  &\lesssim \|\mathbf{H}(\tilde{F})\|_{H^{\delta}_y} + \varepsilon (1  + \|\partial_y^2 \tilde{F}\|_{H^{\delta}_y}) \nonumber\\
  &\lesssim \varepsilon \bigl( 1 + \|\partial_y^2 \tilde{F}\|_{H^{\delta}_y} \bigr).
\end{align}
Absorbing the small term $\varepsilon \|\partial_y^2 \tilde{F}\|_{H^{\delta}_y}$ into the left-hand side yields the desired bound
\begin{equation}
  \|\partial_y^2 \tilde{F}\|_{H^{\delta}_y} \lesssim \varepsilon.
\end{equation}
Combined with the previous estimate for $\tilde{h}$, this completes the proof of \eqref{init_bound_2} for $(\tilde{h}, \tilde{F})$.
 
\textbf{Step 3. Proof of the bound \eqref{init_bound_3} for $(\lambda, A)$.} 
We begin by constructing an orthonormal frame $(\nu_1, \nu_2)$ satisfying the Coulomb gauge condition under the $y$-parametrization of $\Sigma_0$. Since $\partial_y \tilde{F}$ has small variation in $L^\infty_y$, we can choose a preliminary frame $(\nu'_1,\nu'_2)$ via
\begin{equation}\label{bundle_frame}
  \nu'_1 = \frac{\pa_1 \tilde{F} \times \pa_{2} \tilde{F}}{ |\pa_{1} \tilde{F} \times \pa_{2} \tilde{F}|},\quad
  \nu'_2 = J(\tilde{F})\nu'_1,
\end{equation}
which is uniformly transversal to $T\Sigma_0$ and has the same regularity as $\partial_y \tilde{F}$. Consequently,
\begin{equation}
  \|\partial_y \nu'_{1,2}\|_{H^\delta_y} \lesssim \varepsilon,
\end{equation}
which in turn implies the following bound for the associated connection coefficients $A'$:
\begin{equation}
  \|A'_\alpha\|_{H^\delta_y} \lesssim \varepsilon.
\end{equation}

To obtain a Coulomb frame $(\nu_1, \nu_2)$, we rotate $(\nu'_1, \nu'_2)$ so that the Coulomb gauge condition $\nabla^\alpha A_\alpha = 0$ is satisfied. Explicitly, we set
\begin{equation}\label{Coulomb_b}
  \nu_1 + i \nu_2 = e^{ib} (\nu'_1 + i \nu'_2), \quad 
  A_\alpha = A'_\alpha - \partial_\alpha b, \quad 
  \Delta_{\tilde{g}} b = \nabla^\alpha A'_\alpha.
\end{equation}
Under the harmonic coordinate condition for $y$, the elliptic equation for $b$ reduces to $\Delta_y b = \partial_y A'$. Consequently, we obtain
\begin{align}
  \|\partial_y b\|_{H^\delta_y} \lesssim \varepsilon.
\end{align}
It then follows directly that $(\nu_1, \nu_2)$ and $A$ satisfy
\begin{equation}
  \|\partial_y \nu_{1,2}\|_{H^\delta_y} + \|A\|_{H^\delta_y} \lesssim \varepsilon.
\end{equation}
Finally, combining this with the bound \eqref{init_bound_2} for $\partial_y^2 \tilde{F}$ and the definition of $\lambda$, we obtain the desired estimate
\begin{equation}
  \|\lambda\|_{H^\delta_y} \lesssim \varepsilon.
\end{equation}
This completes the proof of Proposition~\ref{init_data}.
\end{proof}

\section{Frequency envelope formulation of bootstrap arguments}
The proof of Theorem \ref{main} is based on establishing \textit{a priori} bounds for the complex fields. To unify the treatment of linear and bilinear estimates in the bootstrap argument, we employ the language of frequency envelopes. This approach packages all the required bounds into a single set of bootstrap assumptions, enabling us to handle the nonlinear terms in a coherent way without switching between different types of estimates. In this section, we define the frequency envelope and restate our results in frequency envelope form.

\subsection{Frequency envelope}
Frequency envelopes were introduced by Tao~\cite{Tao01} and serve as a convenient tool for tracking the evolution of the energy of solutions across dyadic frequency shells; we refer to~\cite{IfT23} for a more detailed explanation.

We say that $\{c_k\}_{k \in \mathbb{Z}_+}$ is an $\ell^2$-frequency envelope for $u\in L^2$ if it satisfies the following properties:
\begin{enumerate}
    \item Slow variation: for a sufficiently small fixed $\delta' > 0$,
    \[
    c_k \lesssim 2^{\delta'|k-j|} c_j, \quad \forall k,j \in \mathbb{Z}_+.
    \]
    \item $\ell^2$ bounded:
    \[
   \| c_k\|_{\ell_k^2} \le  \|u\|_{L^2}.
    \]
\end{enumerate}
 
\subsection{The frequency envelope form of the results}

Now given  the transformed initial data set $(\lambda_0,h_0,A_0)$ as in Proposition \ref{init_data}, we define the sequence $c_k(\sigma)$  by 
\begin{equation}
  c_k(\sigma) = \sup_{j}2^{-\delta'|k-j|}2^{(\delta+\sigma)j}\|P_j (\pa_x h_0, \lambda_0,  A_0)\|_{L^2_x},\ \text{for}\ \sigma\ge 0.
\end{equation}
We also let $c_k := c_k(0)$ to denote the almost critical regularity. By Proposition~\ref{init_data}, under the harmonic coordinate condition~\eqref{Gam} and the Coulomb gauge condition~\eqref{Cou} imposed on the initial data, we have
\begin{equation}
  \|c_k\|_{\ell^2_k}\lesssim\varepsilon.
\end{equation}
Moreover, the initial immersion $F_0$ and the associated geometric data $(\Sigma_0,g_0,\mathbf{H}(F_0))$ are smooth, so the coordinate transformation in Proposition~\ref{init_data} is also smooth. Hence the transformed initial data $(h_0,\lambda_0,A_0)$ belong to $H^\sigma_x$ for any $\sigma\ge 0$, and the frequency envelope $c_k(\sigma)$ above is well defined and satisfies the $\ell^2$ frequency envelope properties.

To prove Theorem \ref{main}, we make the following bootstrap assumptions, with $C$ sufficiently large:
\begin{enumerate}
	\item $L^\infty_t L^2_x$ bounds :
	\begin{align}
    &\|h\|_{L^\infty_t (\dot{H}_x^{1-\delta}\cap \dot{H}_x^{1+\delta})}\le C \varepsilon,\label{BA1}\tag{BA1}\\
	  &\| P_k(\partial_x h, A,\lambda) \|_{L^\infty_tL^2_x}
  \leq C 2^{-(\delta+\sigma) k}c_k(\sigma),  \label{BA2}\tag{BA2} 
	\end{align}
	\item $L^2_{t,x}$ bounds for parabolic variables $(\pa_x h, A)$:
	\begin{equation}
	   	2^k\| P_k(\partial_x h, A) \|_{L^2_{t,x}}
	 \leq C 2^{-(\delta+\sigma) k}c_k(\sigma). \label{BA3}\tag{BA3}
	\end{equation}
	\item The bilinear estimates for the pair $\big((\pa_x h,A),\lambda\big)$:
	\begin{equation}\begin{aligned}	 & \sup_{y} \big\|  \boldsymbol{1}_{\{s \le t\le 1\}} \|  (\pa_x h_j,A_j)(t-s) \|_{L^2_{\widehat{x}_\gamma}}  \| \lambda_{k,\gamma}^y(t)\|_{L^2_{\widehat{x}_\gamma}}  \big\|_{L^2_{t,x_\gamma} } \\
    &\quad \quad+ 	   \big\|  \boldsymbol{1}_{\{s \le t\le 1\}} \|(\pa_x h_j,A_j)(t) \|_{L^2_{\widehat{x}_\gamma}}  \|\lambda_{k,\gamma}^y(t-s)\|_{L^2_{\widehat{x}_\gamma}}  \big\|_{L^2_{t,x_\gamma}} \\
&\leq C^2 2^{-\delta j} 2^{-(\frac{1}{2}  +\delta + \sigma)k} c_j  c_k(\sigma),\ \text{for}\  k\geq j.
\end{aligned}
  \label{BA4}\tag{BA4}
	\end{equation}
	\item The bilinear estimates for  Schr\"odinger variables:
    \begin{equation}
\begin{aligned}	 & \sup_{y} \big\| \boldsymbol{1}_{\{s \le t\le 1\}}  \| \lambda_j(t-s) \|_{L^2_{\widehat{x}_\gamma}}  \| \lambda_{k,\gamma}^y(t)\|_{L^2_{\widehat{x}_\gamma}}  \big\|_{L^2_{t,x_\gamma}} \\
    &\quad \quad+ 	   \big\| \boldsymbol{1}_{\{s \le t\le 1\}}  \|\lambda_j(t) \|_{L^2_{\widehat{x}_\gamma}}  \|  \lambda_{k,\gamma}^y(t-s)\|_{L^2_{\widehat{x}_\gamma}}  \big\|_{L^2_{t,x_\gamma}} \\
&\leq C^2 2^{-\delta j} 2^{-(\frac{1}{2}  +\delta + \sigma)k} c_j c_k(\sigma),\ \text{for}\  k\geq j+50.
\end{aligned}
        \label{BA5}\tag{BA5}
    \end{equation}
    
	\item $L^2_{t,x}$ bounds for Schr\"odinger variables:
	\begin{equation}
	  \||D|^{\frac{1}{2}}(\lambda_k \cdot\bar{\lambda}^{y_0}_{k'})\|_{L^2_{t,x}}  \le C^2 2^{(\frac{1}{2}-2\delta- \sigma)k} \langle 2^k |y_0|\rangle c_{k'}c_k(\sigma),\ \text{for}\  |k-k'|\le 50. \label{BA6}\tag{BA6}
	\end{equation}
\end{enumerate}

The remainder of this paper is devoted to proving that, under the bootstrap assumptions \eqref{BA1}--\eqref{BA6}, the constant $C$ can be improved to $C/2$.  Once this improvement is established, a standard continuity argument closes the bootstrap and yields the desired \textit{a priori} bound. In conjunction with a suitable local well-posedness theory, this completes the proof of Theorem~\ref{main}.

\begin{remark}\label{remark_translation}
The translation parameter $y$ in the bilinear bounds \eqref{BA4}--\eqref{BA6} reflects the fact that the product structure is not invariant under independent spatial shifts of the two factors. In particular, a direct estimate of the high-high interactions for the pair $(\lambda, \bar{\lambda})$ can produce an apparent loss of the form $\langle 2^k |y|\rangle$ when one factor is translated relative to the other.

In our setting this loss is harmless because we work with the localized multilinear form $L^{(k)}$ introduced in Section~\ref{Lnotation}. The kernel of $L^{(k)}$ is Schwartz at scale $2^{-k}$, so any mild translation growth is absorbed by the rapid decay of the kernel and does not generate an additional regularity deficit. Thus the supremum over $y$ is a natural bookkeeping device for translation-adjusted estimates, while the extra loss factor is essentially immaterial in the $L^{(k)}$ framework.
\end{remark}

\section{Curvature structure and gauge cancellation}\label{sec:curvature}

In this section, we uncover a hidden derivative structure in the high-high interactions of curvature tensors via integration by parts. We then exploit this structure to choose the function $W$ so as to cancel the unfavorable high-high contributions in $\operatorname{Im}(\bar{\lambda}_{\alpha \beta} \psi)$, thereby achieving the almost optimal regularity bounds.

\subsection{Derivative structure in curvature tensors}
We introduce the shorthand notation
\begin{equation}
    \lambda \wedge \bar{\lambda} = \lambda_{\alpha \beta}\bar{\lambda}_{\gamma \delta} - \lambda_{\alpha \delta} \bar{\lambda}_{\gamma \beta},
\end{equation}
and we observe that the key geometric quantities can be expressed compactly in terms of this operation:
\begin{align}
    & R_{\alpha \beta \gamma \delta} = \operatorname{Re}(\lambda \wedge \bar{\lambda}),\\
    &\operatorname{Im}(\lambda^\gamma_\alpha \bar{\lambda}_{\gamma \beta})  =\frac 12 \operatorname{Im}(\lambda^\gamma_\alpha \bar{\lambda}_{\gamma \beta}-\lambda^\gamma_\beta \bar{\lambda}_{\gamma \alpha}) = \operatorname{Im}(\lambda \wedge \bar{\lambda}),\\
    & \operatorname{Im}(\bar{\lambda}_{\alpha\beta}\psi ) = \operatorname{Im}(\bar{\lambda}_{\alpha\beta}\psi  - \bar{\lambda}_{\alpha}^\gamma \lambda_{\gamma \beta}) + \operatorname{Im}(\bar{\lambda}_{\alpha}^\gamma \lambda_{\gamma \beta}) = \operatorname{Im}(\lambda \wedge \bar{\lambda}).
\end{align}
These identities show that the curvature tensor $R_{\alpha \beta \gamma \delta}$, the quantities $\operatorname{Im}(\bar{\lambda}_{\alpha\beta}\psi)$ appearing in the metric evolution, and the term $\operatorname{Im}(\lambda^\gamma_\alpha\bar{\lambda}_{\gamma\beta})$ appearing in the compatibility condition can all be expressed in terms of the single bilinear form $\lambda \wedge \bar{\lambda}$. The lemmas below extract an additional derivative from this form at the high-frequency level.

\begin{lemma}\label{hidden_1}
  Let $\mathcal{S}$ be any symmetric subset of $\{(j,j')\mid j,j'\ge 1\ \text{and}\ |j-j'|\le 50\}$. Then
  \begin{equation}
    \begin{aligned}
     &~\sum_{(j,j')\in\mathcal{S}} \lambda_{j} \wedge \bar{\lambda}_{j'}
     \\
     =  &~\sum_{(j,j')\in\mathcal{S}} \Bigl[
            \pa_x  L^{(j)}(|D|^{-1}\lambda_{j}\cdot \bar{\lambda}_{j'})
           + L^{(j)}\big(|D|^{-1}\lambda_{j}, P_{j'} (\bar{\lambda}\cdot\mathscr{A} ) \big)\\
      &\qquad\qquad + L^{(j)}\big(|D|^{-1}\bar{\lambda}_{j}, P_{j'} (\lambda\cdot\mathscr{A} )\big)
         \Bigr].
    \end{aligned}
  \end{equation}
\end{lemma}
\begin{proof}
It suffices to analyze the dyadic interaction
\begin{equation}
    P_j\lambda_{\alpha \beta}\ P_{j'}\bar{\lambda}_{\gamma \delta} - P_{j}\lambda_{\alpha \delta}\ P_{j'}\bar{\lambda}_{\gamma \beta}
\end{equation}
for frequencies $j, j'\ge 1$. The main tool is the Codazzi equation, which we write schematically as
    \begin{equation}
        \pa_\alpha \lambda_{\beta \gamma } - \pa_{\beta}\lambda_{\alpha \gamma } = \lambda \cdot \mathscr{A}.
    \end{equation}
Applying this to swap the indices on the derivative, we compute
\begin{align*}
    &~P_j\lambda_{\alpha \beta}\ P_{j'}\bar{\lambda}_{\gamma \delta} - P_{j}\lambda_{\alpha \delta}\ P_{j'}\bar{\lambda}_{\gamma \beta}\\
    = & ~\mathcal{T}_j^{(\mu)}\pa_\mu \lambda_{\alpha \beta  }\ P_{j'} \bar{\lambda}_{\gamma \delta} -\mathcal{T}_j^{(\mu)}\pa_\mu \lambda_{\alpha \delta}\ P_{j'} \bar{\lambda}_{\gamma \beta}\\
    = & ~\mathcal{T}_j^{(\mu)}\pa_\beta \lambda_{ \mu\alpha}\ P_{j'} \bar{\lambda}_{\gamma \delta} -\mathcal{T}_j^{(\mu)} \pa_\delta\lambda_{\mu\alpha}\ P_{j'} \bar{\lambda}_{\gamma \beta} +\mathcal{T}_j[\mathscr{A}\cdot \lambda]\cdot \bar{\lambda}_{j'} \\
    = & ~ \pa_\beta (\mathcal{T}^{(\mu)}_j \lambda_{\mu \alpha} P_{j'}\bar{\lambda}_{\gamma \delta}) - \pa_\delta(\mathcal{T}_j^{(\mu)}  \lambda_{\mu\alpha}\ P_{j'} \bar{\lambda}_{\gamma \beta})+\mathcal{T}_j[\mathscr{A}\cdot \lambda]\cdot \bar{\lambda}_{j'}\\
    &  - \mathcal{T}^{(\mu)}_j \lambda_{\mu \alpha} P_{j'}(\pa_\beta \bar{\lambda}_{\gamma \delta} - \pa_\delta \bar{\lambda}_{\gamma \beta})\\
   = & ~\pa_\beta (\mathcal{T}^{(\mu)}_j \lambda_{\mu \alpha} P_{j'}\bar{\lambda}_{\gamma \delta}) - \pa_\delta(\mathcal{T}_j^{(\mu)}  \lambda_{\mu\alpha}\ P_{j'} \bar{\lambda}_{\gamma \beta})+\mathcal{T}_j[\mathscr{A}\cdot \lambda]\cdot \bar{\lambda}_{j'}\\
    &   + \mathcal{T}_j \lambda \ P_{j'}[\mathscr{A}\cdot \bar{\lambda}].
\end{align*}
The first two terms are in divergence form, while the remaining terms involve the auxiliary variables $\mathscr{A}$. Summing over $(j,j')\in\mathcal{S}$ and using the symmetry of $\mathcal{S}$ to combine the contributions from $(j,j')$ and $(j',j)$ yields the claimed identity.
\end{proof}

A further iteration of the above argument reveals a double-divergence structure for the real part. This refinement is essential for controlling the curvature tensor contributions that appear in the nonlinearities of the parabolic evolution of $h$.
\begin{lemma}\label{hidden_2}
  Let $\mathcal{S}$ be as in Lemma~\ref{hidden_1}. Then
  \begin{equation}
    \begin{aligned}
     &~ \sum_{(j,j')\in\mathcal{S}} \operatorname{Re}(\lambda_{j} \wedge \bar{\lambda}_{j'})\\
      =&~ \sum_{(j,j')\in\mathcal{S}} \Bigl[
            \pa_x^2 L^{(j)}  (|D|^{-2}\lambda_{j}\cdot \bar{\lambda}_{j'})
           + \pa_x  L^{(j)}\big(|D|^{-2}\lambda_{j}, P_{j'}(\bar{\lambda}\cdot\mathscr{A}) \big)\\
      &\qquad\qquad + \pa_x  L^{(j)}\big(|D|^{-2}\bar{\lambda}_{j}, P_{j'}(\lambda\cdot\mathscr{A})\big)
           +  L^{(j)}\big(|D|^{-1}\lambda_{j},  P_{j'}(\bar{\lambda} \cdot\mathscr{A})\big) \\
      &\qquad\qquad +  L^{(j)}\big(|D|^{-1}\bar{\lambda}_{j}, P_{j'}( \lambda\cdot\mathscr{A})\big)
         \Bigr].
    \end{aligned}
  \end{equation}
\end{lemma}
\begin{proof}
   In view of the expression obtained in the last line of the proof of Lemma \ref{hidden_1}, it is enough to examine the term
\begin{align*}
    &\mathcal{T}^{(\mu)}_j \lambda_{\mu \alpha}\ P_{j'}\bar{\lambda}_{\gamma \delta} = \mathcal{T}^{(\mu)}_j \lambda_{\mu \alpha}\ \mathcal{T}^{(\nu)}_{j'}\pa_\nu \bar{\lambda}_{\gamma\delta}  \\
   = &~ \mathcal{T}^{(\mu)}_j \lambda_{\mu \alpha}\ \mathcal{T}^{(\nu)}_{j'}\pa_\gamma\bar{\lambda}_{\nu \delta} + \mathcal{T}_j \lambda\cdot \mathcal{T}_{j'}(\mathscr{A}\cdot \bar{\lambda}) \\
    =&  - \pa_\gamma \mathcal{T}^{(\mu)}_j \lambda_{\mu \alpha}\ \mathcal{T}^{(\nu)}_{j'} \bar{\lambda}_{\nu \delta}  + \pa_x (\mathcal{T}_j \lambda\cdot \mathcal{T}_{j'} \bar{\lambda})   +  \mathcal{T}_j \lambda\cdot \mathcal{T}_{j'} (\mathscr{A}\cdot \bar{\lambda}) \\
    =&  - \pa_\alpha \mathcal{T}^{(\mu)}_j \lambda_{\mu \gamma}\ \mathcal{T}^{(\nu)}_{j'} \bar{\lambda}_{\nu \delta}   + \pa_x (\mathcal{T}_j \lambda\cdot \mathcal{T}_{j'} \bar{\lambda})  +  \mathcal{T}_j \lambda\cdot \mathcal{T}_{j'}(\mathscr{A}\cdot \bar{\lambda}) + \mathcal{T}_{j'}\bar{\lambda} \cdot \mathcal{T}_{j}(\mathscr{A}\cdot \lambda)\\
    =&   ~\mathcal{T}^{(\mu)}_j \lambda_{\mu \gamma}\  \pa_\alpha\mathcal{T}^{(\nu)}_{j'} \bar{\lambda}_{\nu \delta}   + \pa_x (\mathcal{T}_j \lambda\cdot \mathcal{T}_{j'} \bar{\lambda})   +  \mathcal{T}_j \lambda\cdot \mathcal{T}_{j'} (\mathscr{A}\cdot \bar{\lambda})  + \mathcal{T}_{j'}\bar{\lambda} \cdot \mathcal{T}_{j} (\mathscr{A}\cdot \lambda) \\
    =&  -\pa_\delta\mathcal{T}^{(\mu)}_j \lambda_{\mu \gamma}\  \mathcal{T}^{(\nu)}_{j'} \bar{\lambda}_{\nu \alpha}   + \pa_x (\mathcal{T}_j \lambda\cdot \mathcal{T}_{j'} \bar{\lambda})   +  \mathcal{T}_j \lambda\cdot \mathcal{T}_{j'} (\mathscr{A}\cdot \bar{\lambda})  + \mathcal{T}_{j'}\bar{\lambda} \cdot \mathcal{T}_{j} (\mathscr{A}\cdot \lambda) \\
     =&   -P_j \lambda_{ \gamma\delta}\  \mathcal{T}^{(\nu)}_{j'} \bar{\lambda}_{\nu \alpha}  + \pa_x (\mathcal{T}_j \lambda\cdot \mathcal{T}_{j'} \bar{\lambda})  +  \mathcal{T}_j \lambda\cdot \mathcal{T}_{j'} (\mathscr{A}\cdot \bar{\lambda})  + \mathcal{T}_{j'}\bar{\lambda} \cdot \mathcal{T}_{j} (\mathscr{A}\cdot \lambda). 
\end{align*}
Taking the real part of the above formula and summing over $\mathcal{S}$ gives the claimed identity.
\end{proof}

\subsection{Cancellation via a modified gauge condition}

In this subsection, we determine the function $W$ appearing in the modified heat coordinate condition. The goal is to eliminate the unfavorable high-high interactions in $\operatorname{Im}(\bar{\lambda}_{\alpha \beta} \psi)$ that cannot be controlled by the almost low-regularity norms. As will be seen below, the derivative structure uncovered in the previous subsection plays a central role in this construction.

We begin by recalling the quasilinear Schr\"odinger equation satisfied by $\lambda_{\alpha\beta}$:
    \begin{equation}
    \begin{aligned}
        \sqrt{-1}\pa_t^B \lambda_{\alpha \beta} + \nabla_\sigma^A \nabla^{A,\sigma}\lambda_{\alpha \beta} 
        &= \sqrt{-1}\bigl(V^\gamma \nabla_\gamma^A \lambda_{\alpha \beta} + \lambda_\alpha^\gamma \nabla_\beta V_\gamma + \lambda_\beta^\gamma \nabla_\alpha V_\gamma \bigr) \\
        &\quad + \psi\,\operatorname{Re}(\lambda_{\alpha \delta}\bar{\lambda}^\delta_\beta) - \lambda_{\alpha \mu}\bar{\lambda}_\sigma^\mu \lambda_\beta^\sigma \\
        &\quad - \operatorname{Re}\bigl(\lambda_{\sigma \delta}\bar{\lambda}_{\alpha \beta} - \lambda_{\sigma \beta}\bar{\lambda}_{\alpha \delta}\bigr)\lambda^{\sigma \delta}.
    \end{aligned}
    \end{equation}

To isolate the leading-order elliptic part, we expand the covariant Laplacian as
\begin{equation}
\begin{aligned}
    \nabla^A_\sigma \nabla^{A,\sigma} \lambda_{\alpha \beta} 
    &= \nabla^A_\sigma \nabla_\alpha^A \lambda_\beta^\sigma  
    = [\nabla_\sigma^A, \nabla_\alpha^A]\lambda^{\sigma}_\beta + \nabla_\alpha^A \nabla_\beta^A \psi \\
    &= (\lambda \wedge \bar{\lambda})\cdot \lambda + (\pa_\alpha + (\pa_x h, A))(\pa_\beta + (\pa_x h, A))\psi.
\end{aligned}
\end{equation}
Inserting this expansion into the equation and keeping only the schematic form of lower-order corrections, we obtain the compact expression
\begin{equation}\label{lambdadt}
\begin{aligned}
    &\sqrt{-1}\pa_t\lambda_{\alpha\beta} + \pa^2_{\alpha \beta}\psi\\
    &= \pa_x(\mathscr{A}\cdot \lambda) 
       + ( \pa_x \mathscr{A},\, \mathscr{A}^2,\, \lambda\cdot \bar{\lambda} )\cdot \lambda.
\end{aligned}  
\end{equation}
 
For later use, we also record the relation
\begin{equation}\label{lambdadelta}
    \Delta \lambda_{\alpha \beta} = \delta^{\mu \mu'}\pa^2_{\alpha \beta}\lambda_{\mu \mu'} + \pa_x\bigl[(\pa_x h, A)\cdot \lambda\bigr].
\end{equation}

We now state the main lemma of this subsection, which provides the precise choice of $W$.

\begin{lemma}\label{hidden_3}
  Let $\mathcal{S}$ be as in Lemma~\ref{hidden_1},
there exists a function $W[j,j']$ of the form $W = \Pi_{\ge 4}(|D|^{-1} \lambda, \bar{\lambda})$ such that
\begin{equation}\label{hidden_3_formula}
\begin{aligned}
    &~2\sum_{j,j' \in \mathcal{S}}\operatorname{Im}(P_{j}\bar{\lambda}_{\alpha \beta}P_{j'}\psi) + \pa_\alpha W_\beta[j,j'] + \pa_\beta W_\alpha[j,j'] \\
     =&~ \sum_{j,j'\in \mathcal{S}}\Big[ L\big(|D|^{-1}\lambda_{j}, P_{j'}(\mathscr{A}\cdot \bar{\lambda})\big) + L\big(|D|^{-1}\bar{\lambda}_{j}, P_{j'}(\mathscr{A}\cdot \lambda)\big) \\
      &\qquad\qquad +  L \big( |D|^{-2}\lambda_{j}, P_{j'}[(\mathscr{A}^2,\pa_x\mathscr{A},\lambda\cdot \bar{\lambda})\cdot \bar{\lambda}] \big)   \\
      &\qquad\qquad+  L \big(  |D|^{-2}\bar{\lambda}_{j}, P_{j'}[(\mathscr{A}^2,\pa_x\mathscr{A},\lambda\cdot \bar{\lambda})\cdot \lambda] \big)  \\
    &\qquad\qquad+ \pa_t L(|D|^{-2}\lambda_{j}, \bar{\lambda}_{j'})\Big],
\end{aligned}
\end{equation}
where $\mathscr{A}$ is the auxiliary variable collection introduced in the Notations of Section~3. And the choice of $W$ is given by 
\begin{equation}
  W = \sum_{\substack{j,j'\ge 4\\ |j-j'|\le 4 }} W[j,j'].
\end{equation}
\end{lemma}

The significance of Lemma~\ref{hidden_3} is that the dangerous high-high interaction term $\operatorname{Im}(\bar{\lambda}_{\alpha\beta}\psi)$ can be rewritten, up to an admissible time derivative and lower-order corrections, as the symmetric gradient of a carefully chosen $W$. This is precisely the cancellation mechanism alluded to earlier.

\begin{proof}
Let RHS denote the collection of lower-order terms appearing on the right-hand side of \eqref{hidden_3_formula}. We begin by isolating the portion of $\operatorname{Im}(\bar{\lambda}_{\alpha\beta}\psi)$ that requires cancellation. For dyadic pieces with frequencies $j, j' \ge 1$, we use \eqref{lambdadelta} to replace $\bar{\lambda}_{\alpha\beta}$ with its Euclidean Laplacian, yielding
\begin{align}
    &~\operatorname{Im}(P_j \bar{\lambda}_{\alpha \beta}P_{j'}\psi) \\
   = &~ \operatorname{Im}\bigl(\Delta^{-1}P_j \Delta \bar{\lambda}_{\alpha \beta} \, P_{j'} \psi\bigr) \notag\\
    =&~ \operatorname{Im}\bigl(\Delta^{-1}\pa^2_{\alpha \beta}P_j (\delta^{\mu \mu'}\bar{\lambda}_{\mu \mu'}) \, P_{j'} \psi\bigr) + \operatorname{RHS}\notag\\
    =& ~\frac{1}{2}\pa_\alpha \operatorname{Im}\bigl(\mathcal{T}^{(\beta)}_j (\delta^{\mu \mu'}\bar{\lambda}_{\mu \mu'}) \, P_{j'} \psi\bigr) 
       - \frac{1}{2}\pa_\beta \operatorname{Im}\bigl(\Delta^{-1} P_j (\delta^{\mu \mu'}\bar{\lambda}_{\mu \mu'}) \, \pa_\alpha P_{j'}\psi\bigr) \notag\\
    &  + \frac{1}{2}\pa_\beta \operatorname{Im}\bigl(\mathcal{T}^{(\alpha)}_j (\delta^{\mu \mu'}\bar{\lambda}_{\mu \mu'}) \, P_{j'} \psi\bigr) 
       - \frac{1}{2}\pa_\alpha \operatorname{Im}\bigl(\Delta^{-1} P_j (\delta^{\mu \mu'}\bar{\lambda}_{\mu \mu'}) \, \pa_\beta P_{j'} \psi\bigr) \notag\\
    &  + \operatorname{Im}\bigl(\Delta^{-1}P_j (\delta^{\mu \mu'}\bar{\lambda}_{\mu \mu'}) \, P_{j'}\pa^2_{\alpha \beta}\psi\bigr) + \operatorname{RHS}.
\end{align}
In the third equality, we have distributed the two derivatives $\pa^2_{\alpha\beta}$ symmetrically between the two factors. The first four terms are already in divergence form, which suggests the natural choice of $W$. Motivated by this structure, we define
\begin{equation}
\begin{aligned}
    W_\alpha[j,j'] &:= -\frac{1}{2}\Pi_{\ge 4}\operatorname{Im}\Bigl[\mathcal{T}^{(\alpha)}_j (\delta^{\mu \mu'}\bar{\lambda}_{\mu \mu'})\, P_{j'}\psi 
               - \Delta^{-1}P_{j}(\delta^{\mu \mu'}\bar{\lambda}_{\mu \mu'}) \, \pa_\alpha P_{j'}\psi\Bigr] ,
\end{aligned}
\end{equation}
where $\mathcal{T}^{(\alpha)}$ denotes the operator corresponding to $\pa_\alpha \Delta^{-1}$. With this definition, the terms that carry an explicit outer derivative are absorbed into $\pa_\alpha W_\beta[j,j'] + \pa_\beta W_\alpha[j,j']$.

It remains to handle the last term in the expansion, which involves $\pa^2_{\alpha\beta}\psi$. For this, we invoke the dynamical equation~\eqref{lambdadt} to trade the spatial derivatives for a time derivative, together with the relation~\eqref{lambdadelta} to pass between $\lambda$ and $\psi$. More precisely, we use the leading-order balance $\pa^2_{\alpha\beta}\psi \approx -\sqrt{-1}\pa_t \lambda_{\alpha\beta}$ from \eqref{lambdadt}, substitute the result into the expression, and integrate by parts in time to obtain
\begin{align}
    &~\operatorname{Im}\bigl(\Delta^{-1}P_j (\delta^{\mu \mu'}\bar{\lambda}_{\mu \mu'}) \, P_{j'}\pa^2_{\alpha \beta}\psi\bigr)\notag\\
    =&~ -\operatorname{Im}\bigl(\Delta^{-1}P_j (\delta^{\mu \mu'}\bar{\lambda}_{\mu \mu'}) \, P_{j'}\sqrt{-1}\pa_t\lambda_{\alpha \beta}\bigr) + \operatorname{RHS}\notag\\
    =&~ -\operatorname{Im}\bigl(\Delta^{-1}P_j (\delta^{\mu \mu'}\overline{\sqrt{-1}\pa_t\lambda_{\mu \mu'}}) \, P_{j'}\lambda_{\alpha \beta}\bigr) + \operatorname{RHS}\notag\\
    =&~  \operatorname{Im}\bigl(\Delta^{-1}P_j (\delta^{\mu \mu'} \pa^2_{\mu \mu'}\bar{\psi}) \, P_{j'}\lambda_{\alpha \beta}\bigr) + \operatorname{RHS}\notag\\
    =& ~\operatorname{Im}\bigl(P_j \bar{\psi} \, P_{j'}\lambda_{\alpha \beta}\bigr) +  \operatorname{RHS}\notag\\
    =& -\operatorname{Im}\bigl(P_j \psi \, P_{j'}\bar{\lambda}_{\alpha \beta}\bigr) + \operatorname{RHS}.
\end{align}
Summing over $(j,j')\in\mathcal S$ and relabelling $(j,j')\mapsto(j',j)$ (allowed since $\mathcal S$ is symmetric), the last term yields the negative of the original sum. Moving it to the left-hand side doubles $\sum_{\in \mathcal{S}}\operatorname{Im}(P_{j}\bar\lambda_{\alpha\beta}P_{j'}\psi)$, and collecting the remaining terms gives \eqref{hidden_3_formula} exactly.
\end{proof}
\section{Nonlinear estimates}
In this section we establish the nonlinear estimates needed to close the bootstrap argument. The bilinear estimates play a central role: they capture the principal interaction structure of the system and, in turn, provide control over all nonlinear terms.

For notational convenience, we recall the shorthand $\mathscr{A} := (\partial_x h, A, W)$ introduced in Section~3.

We next introduce a compact notation for those bilinear expressions involving $\lambda$ that enjoy an additional derivative gain relative to the generic product $\lambda\cdot\bar{\lambda}$. These ``good'' bilinear combinations arise either from low-high paraproduct interactions or from the divergence-form high-high interactions uncovered in Lemmas~\ref{hidden_1}--\ref{hidden_3}. Explicitly, we write $(\lambda\cdot\bar{\lambda})^{(g)}$ as a placeholder for any expression belonging to the following collection:
\begin{equation}\label{def_lambda_g}
  \begin{aligned}
  &~(\lambda\cdot\bar{\lambda})^{(g)}\\
   \in &~ \Bigl\{  
    L(\lambda_{\le 4}, \lambda_{\le 4}),\;
    \sum_{k_1\le k_2-2} L^{(k_1)}(\lambda_{k_1},\bar{\lambda}_{k_2}),\;
    \sum_{k_1\le k_2-2} L^{(k_2)}(\lambda_{k_1},\bar{\lambda}_{k_2}), \\
    &\quad  \pa_x\Pi_{\ge 4}(|D|^{-1}\lambda,\bar{\lambda}),\;
    \Pi_{\ge 4}(|D|^{-1}\lambda, \mathscr{A}\cdot \bar{\lambda}),\;
    \Pi_{\ge 4}(|D|^{-1}\bar{\lambda}, \mathscr{A}\cdot \lambda)
  \Bigr\}.
  \end{aligned}
\end{equation}
The first three terms represent the low-frequency and low-high paraproduct contributions, which can be estimated directly from the bootstrap assumptions. The last three terms are the high-high interactions recast in divergence form via the curvature identities of Section~6; the explicit negative derivative $|D|^{-1}$ acting on the high frequencies in these expressions supplies the extra regularity required to close the estimates. 

For the usual product $\lambda\cdot \bar{\lambda}$, by definition we have 
\begin{equation}
  P_k (\lambda\cdot \bar{\lambda}) = P_k(\lambda\cdot\bar{\lambda})^{(g)} + \sum_{\substack{k_{1,2}\ge k-2\\
   |k_1-k_2|\le 2}} P_k(\lambda_{k_1}\cdot\bar{\lambda}_{k_2}).
\end{equation}

\begin{remark}\label{W_cur_good}
  We note that $\pa_x W$ and $\lambda \wedge \bar{\lambda}$ can be expressed as a linear combination of the good bilinear forms $(\lambda\cdot\bar{\lambda})^{(g)}$ defined above. Indeed, the explicit expressions for $\pa_x W$ are included in the definition of $(\lambda\cdot\bar{\lambda})^{(g)}$, while taking $\mathcal{S} = \{(j,j')\mid |j-j'|\le 10\}$ in Lemmas~\ref{hidden_1} and \ref{hidden_2} shows that the second sum in the decomposition
  \begin{equation}
     \lambda \wedge \bar{\lambda}  = \sum_{|k_1-k_2|\ge 10} \lambda_{k_1} \wedge \bar{\lambda}_{k_2}  + \sum_{|k_1-k_2|\le 10}  \lambda_{k_1} \wedge \bar{\lambda}_{k_2} 
  \end{equation}
can be expressed as a linear combination of $(\lambda\cdot\bar{\lambda})^{(g)}$. This observation is crucial for controlling the curvature contributions in the nonlinearities.
\end{remark}

We begin by establishing the $L^2_{t,x}$ estimate for $W$ and the associated bilinear estimates for the pair $(W,\lambda)$.
\begin{lemma}
  Under the bootstrap assumptions \eqref{BA1}--\eqref{BA6}, for $\sigma \ge 0$ we have 
  \begin{align}
    &\|W_k\|_{L^2_{t,x}} \lesssim C^2 \varepsilon 2^{-(1+\delta + \sigma )k} c_k(\sigma), \label{W_L2}\\
  \sup_y  &~ \big\|\boldsymbol{1}_{\{s\le t\le 1\}}\|W_{j }(t-s)\|_{L^2_{\hat{x}_\gamma}}\|\lambda^y_{k,\gamma}(t)\|_{L^2_{\hat{x}_\gamma}}\big\|_{L^2_{t,x_\gamma }} \notag\\
    &\quad \quad+ \big\|\boldsymbol{1}_{\{s\le t\le 1\}}\|W_{j}(t)\|_{L^2_{\hat{x}_\gamma}}\|\lambda^y_{k,\gamma}(t-s)\|_{L^2_{\hat{x}_\gamma}}\big\|_{L^2_{t,x_\gamma }} \notag\\
    &\quad \lesssim C^3 \varepsilon  2^{-\delta j} 2^{-(\delta + \sigma + \frac{1}{2})k} c_{j} c_{k}(\sigma),\ \text{for}\ k\ge j. \label{W_lambda_bilinear}
  \end{align}
\end{lemma}
\begin{proof}
  The estimate \eqref{W_L2} follows directly from the definition of $W$ and the bilinear estimate \eqref{BA6} for $(\lambda,\bar\lambda)$. Indeed, the case for $k = 0$ is obvious and for $k\ge 1$ we have
  \begin{align}
    \|W_k\|_{L^2_{t,x}} &\lesssim \sum_{ j\ge  k} 2^{-\frac{k}{2}-j} \||D|^{\frac{1}{2}}P_kL^{(j)}(\lambda_{j},\bar{\lambda}_{j})\|_{L^2_{t,x}}\notag\\
    &\lesssim C^2\varepsilon 2^{-(1+\delta + \sigma )k} c_k(\sigma).
  \end{align}

  For \eqref{W_lambda_bilinear}, it suffices to handle the first term on the left-hand side; the second term is estimated in the same manner by reversing the time variable. In view of \eqref{W_L2}, we may restrict attention to the regime $k\ge j+50$. In this regime, we decompose $W_k$ according to the relative separation of the dyadic indices:
  \begin{align}
    W_{j } = \sum_{\substack{j\le j'\\ |k-j'|\ge 50}} 2^{-j'}P_j L^{(j' )}( \lambda_{j' },\bar{\lambda}_{j'}) + \sum_{|j'-k|\le 50} 2^{-j'} P_j L^{(j')}( \lambda_{j'},\bar{\lambda}_{j'}).
  \end{align}

  The contribution from $|j'-k|\ge 50$ is controlled by combining the $L^\infty_{t,x}$ bound of $\lambda_{j'}$ with the bilinear estimate \eqref{BA5} for the high-frequency pair.   This yields
  \begin{align}
    &\sum_{\substack{j\le j'\\ |k-j'|\ge 50}} 2^{-j'}\big\|\boldsymbol{1}_{\{s\le t\le 1\}}\|P_j L^{(j' )}( \lambda_{j' },\bar{\lambda}_{j'})(t-s)\|_{L^2_{\hat{x}_\gamma}}\|\lambda^y_{k,\gamma}(t)\|_{L^2_{\hat{x}_\gamma}}\big\|_{L^2_{t,x_\gamma }} \notag\\
    \lesssim&~\sum_{j\le j'\le k-50}^{\gamma = 1,2} 2^{-j'}\|\lambda_{j'}\|_{L^\infty_{t,x}}\big\|\boldsymbol{1}_{\{s\le t\le 1\}}\| \lambda_{j'}(t-s)\|_{L^2_{\hat{x}_\gamma}}\|\lambda^y_{k,\gamma}(t)\|_{L^2_{\hat{x}_\gamma}}\big\|_{L^2_{t,x_\gamma }} \notag\\
   & + \sum_{ j'\ge k+50}^{\gamma = 1,2} 2^{-j'}\|\lambda_{j'}\|_{L^\infty_{t,x}}\big\|\boldsymbol{1}_{\{s\le t\le 1\}}\| \lambda_{j',\gamma}(t-s)\|_{L^2_{\hat{x}_\gamma}}\|\lambda^y_{k}(t)\|_{L^2_{\hat{x}_\gamma}}\big\|_{L^2_{t,x_\gamma }} \notag\\
     \lesssim& ~ C^3 2^{-( \frac{1}{2}+\delta +\sigma )k} c_{k}(\sigma)\sum_{j \le j' \le k-50 } 2^{-2\delta j'}c_{j'}^2
    + C^3 2^{-\delta k}c_k \sum_{j' \ge k+50} 2^{-(\frac{1}{2}+2\delta + \sigma)j'}c_{j'}c_{j'}(\sigma)\notag\\
    \lesssim&~  C^3 \varepsilon   2^{-\delta j-(\frac12+\delta+\sigma)k} c_j c_k(\sigma).
  \end{align}

  The contribution from $|j'-k|\le 50$ is absorbed by the localized $L^2$ estimate \eqref{BA6}, together with the $L^\infty_t L^2_x$ control of the remaining factor $\lambda_{k,\gamma}$. This yields
  \begin{align}
    &~\sum_{|j'- k|\le 50} 2^{-j'}\big\|\boldsymbol{1}_{\{s\le t\le 1\}}\|P_j L^{(j' )}( \lambda_{j' },\bar{\lambda}_{j'})(t-s)\|_{L^2_{\hat{x}_\gamma}}\|\lambda^y_{k,\gamma}(t)\|_{L^2_{\hat{x}_\gamma}}\big\|_{L^2_{t,x_\gamma }} \notag\\
     \lesssim &~ \sum_{|j'- j|\le 50 }2^{-j'} \|P_j L^{(j' )}( \lambda_{j' },\bar{\lambda}_{j'}) \|_{L^2_{t,\hat{x}_\gamma}L^\infty_{x_\gamma}} \|\lambda_{k,\gamma}\|_{L^\infty_t L^2_x} \notag\\
     \lesssim &~ \sum_{|j'- j|\le 50 }2^{-j'} \|\langle D\rangle^{\frac{1}{2}+\delta'}P_j L^{(j' )}( \lambda_{j' },\bar{\lambda}_{j'}) \|_{L^2_{t,x}} \|\lambda_{k,\gamma}\|_{L^\infty_t L^2_x} \notag\\    
   \lesssim  & ~C^3 2^{-(\frac12 +2\delta +\sigma)k} c_k^2 c_k(\sigma)
    \lesssim C^3 \varepsilon 2^{-\delta j} 2^{-(\frac12+\delta+\sigma)k} c_j c_k(\sigma).
  \end{align}

  Summing the two contributions yields \eqref{W_lambda_bilinear}.
\end{proof} 
 
As an immediate consequence of the preceding estimates, we obtain the following bilinear estimates for the auxiliary variables.
\begin{lemma}
  Let $(k_{\max}, k_{\min}) = (\max_i \{k_i\},\; \min_i \{k_i\})$. 
  Under the bootstrap assumptions \eqref{BA1}--\eqref{BA6}, for $\sigma \ge 0$ we have 
  \begin{align}
    &\|\mathscr{A}_k\|_{L^\infty_t L^2_{ x}} +  2^k\|\mathscr{A}_k\|_{L^2_{t,x}}\lesssim \langle C\varepsilon \rangle C 2^{-( \delta + \sigma)k} c_k(\sigma), \label{A_L2}\\
    &\|P_k(\mathscr{A}\cdot\pa_x\mathscr{A})\|_{L^2_{t,x}} \lesssim \langle C\varepsilon \rangle^2 C^2 \varepsilon 2^{(1-\delta-\sigma)k} c_k(\sigma), \label{A_dA_bilinear}\\
    &\|P_k(\mathscr{A}\cdot \lambda\cdot\bar{\lambda})\|_{L^2_{t,x}} \lesssim \langle C\varepsilon \rangle  C^3 \varepsilon^2 2^{(1-\delta-\sigma)k} c_k(\sigma)\label{A_lambda2_bilinear},\\
  \sup_y ~  & \label{A_lambda_bilinear}\big\|\boldsymbol{1}_{\{s\le t\le 1\}} [\mathscr{A}_{k_1}(t-s)\cdot  (\mathscr{A}, \lambda)^y_{k_2}(t),\  \mathscr{A}_{k_1}(t) \cdot (\mathscr{A}, \lambda)^y_{k_2}(t-s)] \big\|_{L^2_{t,x  }}  \\
     &\qquad   \lesssim \langle C\varepsilon \rangle^2   
       C^2 2^{-(\delta+\sigma)k_{\max}-\delta k_{\min}} \, 2^{-|k_{\max} - k_{\min}|/2} \,
        c_{k_{\min}} c_{k_{\max}}(\sigma). \notag
  \end{align}
\end{lemma}
\begin{proof}
 
  The estimate \eqref{A_L2} follows from the definition of $\mathscr{A}$ together with the bootstrap assumptions \eqref{BA1}--\eqref{BA3} for $(\pa_x h, A, \lambda)$.
  
  For \eqref{A_dA_bilinear}, we estimate
  \begin{align}
   &\|P_k(\mathscr{A}\cdot\pa_x\mathscr{A})\|_{L^2_{t,x}} \notag\\
   \lesssim &~2^k \|L(\mathscr{A}_{\le k},\mathscr{A}_{k} )\|_{L^2_{t,x}} + \|\Pi_k(\mathscr{A},\pa_x \mathscr{A})\|_{L^2_{t,x}}\notag\\
   \lesssim &~  2^k\big( \|\mathscr{A}_{\le k}\|_{L^\infty_{t,x}}\| \mathscr{A}_{k}  \|_{L^2_{t,x}} + \sum_{k'\ge k}\|\mathscr{A}_{k'}\|_{L^\infty_t L^2_x}\| \pa_x \mathscr{A}_{k'} \|_{L^2_{t,x}}\big)\notag\\
  \lesssim &~ \langle C \varepsilon \rangle^2 C^2 \varepsilon  2^{(1-\delta-\sigma)k} c_k(\sigma). 
  \end{align}

For \eqref{A_lambda2_bilinear}, we first apply \eqref{BA2} to obtain
\begin{equation}
  \|P_k (\lambda\cdot \bar{\lambda}) \|_{L^\infty_t L^1_x}\lesssim C^2 \varepsilon 2^{-( \delta +  \sigma)k} c_k(\sigma), 
\end{equation}
and consequently
  \begin{align}
   &~\|P_k(\mathscr{A}\cdot\lambda\cdot \bar{\lambda})\|_{L^2_{t,x}} \notag\\
   \lesssim &~ 2^k \|P_k(\mathscr{A}\cdot\lambda\cdot \bar{\lambda})\|_{L^2_{t }L^1_x}\notag\\
   \lesssim &~  2^k\big( \|\mathscr{A}_{\le k}\|_{L^2_t L^\infty_{ x}}\| P_k (\lambda\cdot \bar{\lambda})  \|_{L^\infty_t L^1_{x}}+ \|\mathscr{A}_{ k}\|_{L^2_{t,x}}\| P_{\le k}(\lambda\cdot \bar{\lambda})  \|_{L^\infty_{t}L^2_x  }\notag\\
   &\qquad + \sum_{k'\ge k}\|\mathscr{A}_{k'}\|_{L^2_t L^\infty_x}\| P_{k'}(\lambda\cdot \bar{\lambda})  \|_{L^\infty_{t}L^1_x}\big)\notag\\
  \lesssim &~ \langle C \varepsilon \rangle  C^3 \varepsilon^2  2^{(1-\delta-\sigma)k} c_k(\sigma). 
  \end{align}

 The estimate \eqref{A_lambda_bilinear} is a direct consequence of the bilinear estimates \eqref{BA4}--\eqref{BA5} for the pair $(\mathscr{A}, \lambda)$, together with the estimates \eqref{A_L2} and \eqref{W_lambda_bilinear} for $W$. 
  
\end{proof}

We next turn to the bilinear estimates for the pair $(\lambda, \bar{\lambda})$.
\begin{lemma}
  Under the bootstrap assumptions \eqref{BA1}--\eqref{BA6}, for $\sigma \ge 0$   we have 
\begin{align}
     \sup_y~ & \| \boldsymbol{1}_{\{s\le t\le 1\}}  \lambda^y_{k_1}(t-s)\, \bar{\lambda}_{k_2}(t) \|_{L^2_{t,x}}  
\label{lambda_hl_bilinear}+ \| \boldsymbol{1}_{\{s\le t\le 1\}}  \lambda^y_{k_1}(t)\,  \bar{\lambda}_{k_2}(t-s) \|_{L^2_{t,x}}\\
&\qquad \lesssim C^2  
        2^{-(\delta+\sigma)k_2-\delta k_1}  2^{-\frac{|k_2 - k_1|}{2}}
        c_{k_1} c_{k_2}(\sigma),\ \text{for}\ k_2\ge k_1+50. \notag\\
    &\| L^{(k_2)}(\lambda_{k_1}, \bar{\lambda}_{k_2}) \|_{L^2_{t,x}}  
\label{lambda_lambda_bilinear}\\ 
&\qquad \lesssim C^2  
        2^{-(\delta+\sigma)k_2-\delta k_1}  2^{-\frac{|k_2 - k_1|}{2}}
        c_{k_1} c_{k_2}(\sigma),\ \text{for}\ k_2\ge k_1+2. \notag\\
    &\| P_k(\lambda\cdot\bar{\lambda})^{(g)} \|_{L^2_{t,x}}  \lesssim  \langle C\varepsilon \rangle^2  C^2 \varepsilon \, 2^{-(\delta+\sigma)k} c_k(\sigma).
\label{lambda_lambda_g_bilinear} 
\end{align}
\end{lemma}
\begin{proof}
   The estimate \eqref{lambda_hl_bilinear} follows directly from the bilinear estimates \eqref{BA4}--\eqref{BA6} for $(\lambda,\bar{\lambda})$, similarly for \eqref{lambda_lambda_bilinear} since for $k_2 \ge k_1 + 2$ we may write
   \begin{equation}
    L^{(k_2)}(\lambda_{k_1}, \bar{\lambda}_{k_2}) =   2^{-\frac{k_2}{2}}|D|^{\frac{1}{2}} L^{(k_2)}(\lambda_{k_1}, \bar{\lambda}_{k_2}).
  \end{equation} 
  
  For the estimate \eqref{lambda_lambda_g_bilinear}, in view of 
\eqref{lambda_lambda_bilinear} and the definition of $(\lambda\cdot \bar{\lambda})^{(g)}$, it suffices to control the contributions from the following high-high interactions:
\begin{equation}\label{lambda_lambda_g_highhigh}
  \|\pa_x  P_k\Pi_{\ge 4}(|D|^{-1}\lambda,\bar{\lambda}),\;
    P_k\Pi_{\ge 4}(|D|^{-1}\lambda, \mathscr{A}\cdot \bar{\lambda})\|_{L^2_{t,x}}.
\end{equation}

We estimate
\begin{align}
  & ~\eqref{lambda_lambda_g_highhigh}\notag\\
 \lesssim & ~\sum_{\substack{ |k_1-k_2|\le 2 \\ k_1,k_2\ge k}}\big( 2^{\frac{k}{2}-k_1}\||D|^{\frac{1}{2}}L^{(k_1)}(\lambda_{k_1},\bar{\lambda}_{k_2})\|_{L^2_{t,x}} + 2^{-k_1}\|P_{k}L(\lambda_{k_1}, P_{k_2}(\bar{\lambda}\cdot \mathscr{A}))\|_{L^2_{t,x}}\big)\notag\\
 \lesssim & ~ \sum_{\substack{ |k_1-k_2|\le 2 \\ k_1,k_2\ge k}}\big(2^{\frac{k}{2}-k_1} \||D|^{\frac{1}{2}}L^{(k_1)}(\lambda_{k_1},\bar{\lambda}_{k_2})\|_{L^2_{t,x}} +  2^{k-k_1}\| \lambda_{k_1}\|_{L^\infty_t L^2_x}\| P_{k_2}(\lambda\cdot \mathscr{A})\|_{L^2_{t,x}}\big) \notag\\
\lesssim  &~ \sum_{k'\ge k } 2^{\frac{k-k'}{2}}\bigl( C^2 \varepsilon 2^{-(2\delta+\sigma)k'} c_{k'}(\sigma) + C^3 \varepsilon^2 \langle C \varepsilon \rangle    2^{-( \delta + \sigma)k'}   c_{k'}(\sigma)\bigr)\notag\\
  \lesssim&~C^2 \varepsilon  \langle C\varepsilon \rangle^2 2^{-(\delta+\sigma)k} c_k(\sigma).
\end{align}
\end{proof}

For later use we also record the following $L^1_t L^\infty_x$ and $L^1_t L^2_x$ estimates.
\begin{lemma}
  Under the bootstrap assumptions \eqref{BA1}--\eqref{BA6}, for $\sigma \ge 0$ we have
  \begin{align}
    &\|P_k \Pi_{\ge 4}(|D|^{-1}\lambda, \bar{\lambda}\cdot\mathscr{A}),  P_k \Pi_{\ge 4}(|D|^{-1}\bar{\lambda},\lambda \cdot\mathscr{A})\|_{L^1_{t}L^\infty_x}\label{lambda_A_lambda_L1Linf}\\
     &\qquad\qquad\lesssim \langle C \varepsilon \rangle  C^3 \varepsilon^2 2^{-(\delta+\sigma)k} c_k(\sigma),\notag\\
    &\|P_k \big(\mathscr{A}\cdot (\pa_x \mathscr{A}, (\lambda\cdot\bar{\lambda})^{(g)})\big)\|_{L^1_{t}L^2_{x}}\lesssim \langle C\varepsilon \rangle^4 C^2 \varepsilon 2^{-(\delta+\sigma)k} c_k(\sigma),\label{A_dA_lambda_trilinear}\\
    &\|L^{(k)}\big(\lambda_k, P_k((\mathscr{A}^2, \pa_x\mathscr{A})\cdot \bar{\lambda})\big)\|_{L^1_{t}L^2_{x}} \lesssim \langle C \varepsilon\rangle^3 C^3 \varepsilon^2  2^{(1-\delta-\sigma)k} c_k(\sigma),\label{lambda_A_lambda_trilinear}\\
    &\|L^{(k)}\big(\lambda_k, P_k( \bar{\lambda} \cdot \lambda \cdot \bar{\lambda})\big)\|_{L^1_{t}L^2_{x}}\lesssim C^4 \varepsilon^3  2^{(1-\delta-\sigma)k} c_k(\sigma),\label{lambda_lambda_trilinear}\\
    &  \|L^{(k)}(\mathscr{R}^2 (\lambda\cdot \bar{\lambda})_{\le k},\lambda_k,\bar{\lambda}^{y_0}_k) \|_{L^1_t L^2_x}\lesssim  C^4 \varepsilon^2  2^{(1-2\delta-2\sigma)k} c_k(\sigma)^2\langle 2^k |y_0| \rangle\label{B_lambda_trilinear}.
  \end{align}
\end{lemma}  
\begin{proof}
    For \eqref{lambda_A_lambda_L1Linf}, we perform a dyadic decomposition of the three factors $\lambda$, $\bar{\lambda}$ and $\mathscr{A}$ and use the Sobolev embedding $\dot{H}^{1/2}_x \hookrightarrow L^4_x$. This yields
    \begin{align}
      &~\|P_k \Pi_{\ge 4}(|D|^{-1}\lambda, \bar{\lambda}\cdot\mathscr{A})\|_{L^1_{t}L^\infty_x}  \notag\\
      \lesssim &~  \sum_{\substack{|k_1-k_2|\le 2 \\ \max(k_2,k_3)\ge k_1\ge k}}2^{\frac{k}{2}-k_1} \|L^{(k_1)}(\lambda_{k_1},\bar{\lambda}_{k_2})\|_{L^2_t L^4_x}\|\mathscr{A}_{k_3}\|_{L^2_t L^\infty_x}\notag\\
       & + \sum_{\substack{|k_1-k_2|\ge 2 \\ \max(k_2,k_3)\ge k_1\ge k}}  2^{k-k_1} \| L  (\lambda_{k_1},\bar{\lambda}_{k_2})\|_{L^2_{t,x}}\|\mathscr{A}_{k_3}\|_{L^2_t L^\infty_x} \notag\\
      \lesssim &~  \sum_{\substack{|k_1-k_2|\le 2 \\ \max(k_2,k_3)\ge k_1\ge k}}\Big(2^{\frac{k}{2}-k_1 } \||D|^{\frac{1}{2}}L^{(k_1)}(\lambda_{k_1},\bar{\lambda}_{k_2})\|_{L^2_{t,x}  }\|\mathscr{A}_{k_3}\|_{L^2_t L^\infty_x}\notag\\
       &+ \sum_{\substack{|k_1-k_2|\ge 2 \\ \max(k_2,k_3)\ge k_1\ge k}} 2^{k-k_1} \| L  (\lambda_{k_1},\bar{\lambda}_{k_2})\|_{L^2_{t,x}}\|\mathscr{A}_{k_3}\|_{L^2_t L^\infty_x}\Big)\notag\\
      \lesssim &~ \langle C \varepsilon \rangle  C^3 \varepsilon^2 2^{-(\delta+\sigma)k} c_k(\sigma),
    \end{align}
    where the first summand uses the bilinear estimate \eqref{BA6} for the $|D|^{1/2}$-weighted pair $(\lambda,\bar{\lambda})$ and the second summand is controlled by \eqref{lambda_lambda_bilinear}, while the factor $\mathscr{A}$ is estimated in $L^2_t L^\infty_x$ via \eqref{A_L2}. The estimate for the symmetric term $P_k \Pi_{\ge 4}(|D|^{-1}\bar{\lambda}, \lambda \cdot \mathscr{A})$ is identical.

    The estimate \eqref{A_dA_lambda_trilinear} is obtained by placing the low-frequency factor in $L^2_t L^\infty_x$ and the high-frequency factor in $L^2_{t,x}$, together with the $L^2_{t,x}$ estimates for $\mathscr{A}$ and $(\lambda\cdot\bar{\lambda})^{(g)}$ established above.

    The estimate \eqref{lambda_A_lambda_trilinear} follows from
    \begin{align}
       &\|L^{(k)}\big(\lambda_k, P_k((\mathscr{A}^2, \pa_x\mathscr{A})\cdot \bar{\lambda})\big)\|_{L^1_{t}L^2_{x}} \notag\\
       \lesssim&~ 2^{\frac k2}\|L^{(k)}\big(\lambda_k, P_k((\mathscr{A}^2, \pa_x\mathscr{A})\cdot \bar{\lambda})\big)\|_{L^1_{t}L^{\frac{4}{3}}_{x}} \notag\\
       \lesssim &~ \sum_{\min_i k_i \ge k}2^{\frac k2}\|L^{(k)} (\lambda_k, \bar{\lambda}_{k_1})\|_{L^2_t L^4_x}\|P_{k_2}(\mathscr{A}^2, \pa_x\mathscr{A}) \|_{L^2_{t,x}}\notag\\
       \lesssim &~\sum_{\substack{\min_i k_i \ge k\\|k_1-k|\le 50}}2^{\frac k2}\||D|^{\frac{1}{2}}L^{(k)} (\lambda_k, \bar{\lambda}_{k_1})\|_{L^2_{t,x}  }\|P_{k_2}(\mathscr{A}^2, \pa_x\mathscr{A}) \|_{L^2_{t,x}}\notag\\
       & + \sum_{\substack{\min_i k_i \ge k\\|k_1-k|\ge 50}}2^{k}\|L^{(k)} (\lambda_k, \bar{\lambda}_{k_1})\|_{L^2_{t,x}  }\|P_{k_2}(\mathscr{A}^2, \pa_x\mathscr{A}) \|_{L^2_{t,x}}\notag\\
       \lesssim&~ \langle C \varepsilon\rangle^3 C^3 \varepsilon^2  2^{(1-\delta-\sigma)k} c_k(\sigma).
    \end{align}

    For the estimate \eqref{lambda_lambda_trilinear}, let $(k_{\max}, k_{\text{med}}, k_{\min})$ be the increasing rearrangement of $(k_1,k_2,k_3)$. Decomposing into dyadic frequencies, we distinguish two cases.

    \paragraph{(a) Summation over $|k_{\max}-k_{\text{med}}|\le 2$, $k_{\max}\ge k+ 4$.} Without loss of generality we assume $k_1 \ge k_{\text{med}}$. We estimate
    \begin{align}
       &\sum_{\substack{|k_{\max}-k_{\text{med}}|\le 2\\
        k_{\max}\ge k+ 4}}\|L^{(k)}\big(\lambda_k, P_k( \bar{\lambda}_{k_1} \cdot \lambda_{k_2} \cdot \bar{\lambda}_{k_3})\big)\|_{L^1_{t}L^2_{x}}\notag\\
        \lesssim &~ 2^{\frac k2}\sum_{\substack{|k_{\max}-k_{\text{med}}|\le 2\\
        k_{\max}\ge k+ 4}}\|L^{(k)}\big(\lambda_k, P_k( \bar{\lambda}_{k_1} \cdot \lambda_{k_2} \cdot \bar{\lambda}_{k_3})\big)\|_{L^1_{t}L^{\frac 43}_{x}}\notag\\
        \lesssim &~ 2^{\frac k2}\sum_{\substack{|k_{\max}-k_{\text{med}}|\le 2\\
        k_{\max}\ge k+ 4}}\|L(\lambda_k, \bar{\lambda}_{k_1} )\|_{L^2_{t,x}}\|\lambda_{k_2}\cdot \bar{\lambda}_{k_3}\|_{L^2_{t}L^4_{x}}\notag\\
        \lesssim &~ 2^{k}\sum_{\substack{|k_{\max}-k_{\text{med}}|\le 2\\
        k_{\max}\ge k+ 4}}  2^{\frac{k_1- k}{2}}\|L(\lambda_k, \bar{\lambda}_{k_1} )\|_{L^2_{t,x}} 2^{-\frac{k_{\max}}{2}}\||D|^{\frac 12}(\lambda_{k_2}\cdot \bar{\lambda}_{k_3})\|_{L^2_{t,x}}\notag\\
        \lesssim &~ C^4 \varepsilon^3 2^{(1-\delta - \sigma)k}c_{k}(\sigma).
    \end{align}

\paragraph{(b) Summation over $k_{\max}\le k+ 4$.}
    \begin{align}
       &\sum_{ 
        k_{\max}\le k+ 4}\|L^{(k)}\big(\lambda_k, P_k( \bar{\lambda}_{k_1} \cdot \lambda_{k_2} \cdot \bar{\lambda}_{k_3})\big)\|_{L^1_{t}L^2_{x}}\notag\\
        \lesssim &~ \sum_{ 
        k_{\max}\le k+ 4}\|L^{(k)}(\lambda_k,  \bar{\lambda}_{k_1})  \|_{L^2_{t}L^4_{x}} \|  \lambda_{k_2} \cdot \bar{\lambda}_{k_3}\|_{L^2_{t}L^4_{x}}\notag\\
        \lesssim &~ \sum_{ 
        k_{\max}\le k+ 4}\||D|^{\frac{1}{2}}L^{(k)}(\lambda_k,  \bar{\lambda}_{k_1})  \|_{L^2_{t,x} } \| |D|^{\frac{1}{2}} (\lambda_{k_2} \cdot \bar{\lambda}_{k_3})\|_{L^2_{t,x} }\notag\\
        \lesssim &~ C^4 \varepsilon^3 2^{-(\delta + \sigma)k}c_{k}(\sigma).
    \end{align}
  
For the estimate \eqref{B_lambda_trilinear}, the proof is identical to that of \eqref{lambda_lambda_trilinear}, with the only difference being that   applying the bilinear estimate \eqref{BA6} to the pair $(\lambda_k,\bar{\lambda}^{y_0}_k)$ gives   one more factor $\langle 2^k |y_0| \rangle$ .  The rest of the argument carries over verbatim.
\end{proof}

Finally, we state an estimate that is essential for controlling the quintic nonlinearity in the $\lambda$-equation.
\begin{lemma}\label{lambda_quintic}
  Under the bootstrap assumptions \eqref{BA1}--\eqref{BA6}, for $\sigma \ge 0$ and $s \in [0,1]$ we have the dyadic bound 
\begin{equation}\label{lambda_quintic_dyadic}
  \begin{aligned}
  &|\boldsymbol{1}_{\{s\le t\le 1\}} [(\lambda\cdot\bar{\lambda})_{k_1}^{(g)}]^{y_1}(t-s) \cdot \lambda_{k_2}^{y_2} \cdot \bar{\lambda}_{k_3}^{y_3} |_{\mathscr{N}} \\
  \lesssim&~ \langle C \varepsilon \rangle C^4 \varepsilon  \, 2^{-\frac{1}{2}\delta k_{1}-(\delta + \sigma)(k_{2}+k_{3})} c_{k_1}c_{k_{2}}(\sigma)c_{k_{3}}(\sigma)  \langle 2^{k_2} |y_2-y_3| \rangle.
  \end{aligned}
\end{equation}

As a consequence we have 
  \begin{align}
    \sup_y&\label{lambda_quintic_0} \bigl|\boldsymbol{1}_{\{s\le t\le 1\}}[(\lambda\cdot\bar{\lambda})^{(g)}_{\le k}]^y(t-s) \cdot  L^{(k)}(\lambda_k, \bar{\lambda}_{k}^{y_0}  )(t) \bigr|_{\mathscr{N}}\\
    &\qquad \lesssim \langle C \varepsilon \rangle C^4 \varepsilon^2 \, 2^{-2(\delta + \sigma)k} c_k(\sigma)^2 \langle 2^k |y_0| \rangle,\notag\\
    &\bigl|L^{(k)}\big( \bar{\lambda}_{k}, P_{k}[(\lambda\cdot\bar{\lambda})^{(g)}\cdot\lambda]^{y_0}\big) \bigr|_{\mathscr{N}} \label{lambda_quintic_1}\\
    &\qquad \lesssim \langle C \varepsilon \rangle C^4 \varepsilon^2 \, 2^{-2(\delta + \sigma)k} c_k(\sigma)^2 \langle 2^k |y_0| \rangle.\notag
  \end{align}
  
Similarly we have 
\begin{align}
   \sup_y ~&\bigl| 2^{-k}\pa_x(\lambda\cdot\bar{\lambda})^y_{\le k}\, L^{(k)}(\lambda_k, \bar{\lambda}^{y_0}_k)  \bigr|_{\mathscr{N}} \lesssim C^4 \varepsilon^2 \, 2^{-2(\delta + \sigma)k} c_k(\sigma)^2\langle 2^k |y_0| \rangle,\label{lambda_quintic_2}\\
     &\bigl|L^{(k)}\big(\bar{\lambda}_k,  \Pi_k(\lambda\cdot \bar{\lambda}, \lambda)^{y_0}\big) \bigr|_{\mathscr{N}} \lesssim C^4 \varepsilon^2 \, 2^{-2(\delta + \sigma)k} c_k(\sigma)^2\langle 2^k |y_0| \rangle.\label{lambda_quintic_3}  
\end{align}
\end{lemma} 
\begin{proof}
We begin with the dyadic bound \eqref{lambda_quintic_dyadic}.  Recall from \eqref{def_lambda_g} that $(\lambda\cdot\bar{\lambda})^{(g)}$ consists of several types of bilinear forms.  Among them, the terms $\Pi_{\ge 4}(|D|^{-1}\lambda, \mathscr{A}\cdot \bar{\lambda})$ and $\Pi_{\ge 4}(|D|^{-1}\bar{\lambda}, \mathscr{A}\cdot \lambda)$ involve an extra factor $\mathscr{A}$ and are therefore cubic in nature; they are directly controlled by the $L^1_t L^\infty_x$ estimate \eqref{lambda_A_lambda_L1Linf}.  Consequently, it suffices to consider the purely bilinear contributions, namely the low-low, low-high, and divergence-form high-high types.

For these remaining bilinear terms, we may restrict to the case $|k_2- k_3|\le 2$; the complementary case follows directly from  the $L^2_{t,x}$ bounds \eqref{lambda_lambda_g_bilinear} and \eqref{BA6}.  We further decompose
\begin{equation}
   (\lambda\cdot\bar{\lambda})_{k_1}^{(g)} = \sum_{  \min\{k_4,k_4'\} \ge k_2 +50 }   + \sum_{ \min\{k_4,k_4'\} \le k_2 +50 } (\lambda_{k_4}\cdot\bar{\lambda}_{k'_4})_{k_1}^{(g)},
\end{equation}
where the first summand is estimated directly via the low-high bilinear bound \eqref{lambda_hl_bilinear}.  For the second summand, it suffices to consider the following three types of contributions:
  \begin{equation}
    \begin{aligned}
     &L(\lambda_{\le k_2 -50}, \bar{\lambda}_{\le k_2-50}),\ 
     \sum_{k_4 \ge k_2-50} L^{(k_4)}(\lambda_{\le k_4-2}, \bar{\lambda}_{k_4} ),\ \pa_x \Pi_{\ge k_2-50}(|D|^{-1}\lambda, \bar{\lambda}) .
    \end{aligned}
  \end{equation}
  The low-low interaction term \(L(\lambda_{\le k_2-50}, \bar{\lambda}_{\le k_2-50})\) is controlled by the bilinear estimate \eqref{lambda_hl_bilinear}.  For the low-high interaction term \(L^{(k_4)}(\lambda_{\le k_4-2}, \bar{\lambda}_{k_4})\), since its output is frequency-localized at scale $2^{k_4}$, we may freely insert a factor $2^{-k_4}\langle D\rangle$, which yields
  \begin{align}
    &|\boldsymbol{1}_{\{s\le t\le 1\}} [L^{(k_4)}(\lambda_{\le k_4-2}, \bar{\lambda}_{k_4}) ]^{y_1}(t-s) \cdot \lambda_{k_2}^{y_2} \cdot \bar{\lambda}_{|\cdot -k_2|\le 2}^{y_3} |_{\mathscr{N}} \notag\\
    \lesssim &~ 2^{-k_4}\bigl|L\bigl(\lambda_{k_2}^{y_2} \cdot \bar{\lambda}_{|\cdot -k_2|\le 2}^{y_3},\, \langle D \rangle [L^{(k_4)}(\lambda_{\le k_4-2}, \bar{\lambda}_{k_4})(t-s)]^{y_1} \bigr)\bigr|_{\mathscr{N}}\notag\\
    \lesssim&~ 2^{-\frac{k_4}{2}}\|\langle D \rangle^{\frac{1}{2}+\delta'}L^{(k_4)}(\lambda_{\le k_4-2}, \bar{\lambda}_{k_4})\|_{L^2_{t,x}} \;
              2^{-\frac{k_2}{2}} \| \langle D \rangle^{\frac{1}{2}+\delta'}  ( \lambda_{k_2}^{y_2} \cdot \bar{\lambda}_{|\cdot -k_2|\le 2}^{y_3}) \|_{L^2_{t,x}}\notag\\
    \lesssim&~ C^4 \varepsilon  2^{-\frac{1}{2}\delta k_1-2(\delta + \sigma)k_2}c_{k_1} c_{k_2}(\sigma)^2\langle 2^{k_2}|y_2-y_3| \rangle .
  \end{align}
  For the quadratic high-high interaction term \(\pa_x \Pi_{\ge k_2-50}(|D|^{-1}\lambda, \bar{\lambda})\), we have
  \begin{align}
     &|\boldsymbol{1}_{\{s\le t\le 1\}}  \pa_x\Pi_{\ge k_2-50}(|D|^{-1}\lambda,\bar{\lambda})^{y_1}(t-s) \cdot \lambda_{k_2}^{y_2} \cdot \bar{\lambda}_{|\cdot -k_2|\le 2}^{y_3} |_{\mathscr{N}}  \notag\\
     \lesssim & ~\sum_{k'\ge k_2-50} 2^{-k'}\|\langle D\rangle^{\frac{1}{2}+\delta'} (\lambda^{y_2}_{k_2},\bar{\lambda}^{y_3}_{|\cdot-k_2|\le 2})\|_{L^2_{t,x}}\|\langle D\rangle^{\frac{1}{2}+\delta'}L^{(k')}(\lambda_{k'},\bar{\lambda}_{k'})\|_{L^2_{t,x}} \notag\\
  \lesssim& ~C^4 \varepsilon^2 2^{- \delta k_1 -2(\delta + \sigma)k_2}c_{k_1} c_{k_2}(\sigma)^2\langle 2^{k_2}|y_2-y_3| \rangle.
  \end{align}
  This completes the proof of \eqref{lambda_quintic_dyadic}.  The estimate \eqref{lambda_quintic_0} then follows by summing over the frequency indices in \eqref{lambda_quintic_dyadic}.

  We now turn to \eqref{lambda_quintic_2}.  Decomposing the product $\pa_x(\lambda\cdot\bar{\lambda})_{\le k}$ dyadically, we obtain
  \begin{align}
    &\sup_y \bigl| 2^{-k}\pa_x(\lambda\cdot\bar{\lambda})^y_{\le k}\cdot  L^{(k)} (\lambda_k, \bar{\lambda}^{y_0}_k) \bigr|_{\mathscr{N}}\notag\\
    \lesssim&~ 2^{-k} \|\langle D\rangle^{\frac{1}{2}+\delta'}(\lambda_{\le k+50}\cdot\bar{\lambda}_{\le k+50})\|_{L^2_{t,x}}\|\langle D\rangle^{\frac{1}{2}+\delta'}L^{(k)}(\lambda_k,\bar{\lambda}^{y_0}_k)\|_{L^2_{t,x}}\notag\\
    & + \sup_y \|  \lambda^y_{> k+50}\cdot \bar{\lambda}^{y_0}_k \|_{L^2_{t,x}} \| \lambda^y_{> k+50}\cdot \lambda_k\|_{L^2_{t,x}} \notag\\
    \lesssim &~ C^4 \varepsilon^2 2^{-2(\delta+\sigma)k}c_k(\sigma)^2\langle 2^k |y_0| \rangle.
  \end{align}

  Finally, we prove \eqref{lambda_quintic_3}.  In view of \eqref{lambda_quintic_1} and the translation invariance of $|\cdot|_{\mathscr{N}}$, it is enough to estimate
  \begin{align}
    &|L^{(k)}\big(\bar{\lambda}^{y_0}_k,\Pi_k(\lambda, (\lambda\cdot\bar{\lambda}) - (\lambda\cdot\bar{\lambda})^{(g)} )\big)|_{\mathscr{N}}\notag \\
    \lesssim &~ \sum_{\substack{j_{2,3}\ge j_1-2 \\ j_1\ge k-2}} |L^{(k)}\big(\bar{\lambda}^{y_0}_k, \lambda_{j_1}, P_{j_1}(\lambda_{j_2}\cdot\bar{\lambda}_{j_3}) \big)|_{\mathscr{N}} \notag\\
    \lesssim &~ \sum_{\substack{j_1-2\le j_{2,3}\le j_1+50 \\ j_1\ge k-2}} \;+\; \sum_{\substack{ j_{2,3}\ge j_1+50 \\ j_1\ge k-2}} \;\cdots \notag
  \end{align}
  For the first sum, where the three frequencies are comparable, the frequency localization of $P_{j_1}$ allows us to insert $2^{-j_1}\langle D\rangle$ at no cost, gaining an extra factor $2^{-j_1}$.  For the second sum, where $j_2,j_3$ are much larger than $j_1$, we use the $L^2_{t,x}$ bilinear bounds directly.  Altogether,
  \begin{align}
    \lesssim &~  \sum_{\substack{j_1-2\le j_{2,3}\le j_1+50 \\ j_1\ge k+2}}2^{-j_1} \|\langle D  \rangle^{\frac{1}{2}+\delta'} P_{j_1}(\lambda_{j_2},\lambda_{j_3})\|_{L^2_{t,x}} \|\langle D  \rangle^{\frac{1}{2}+\delta'} L^{(k)}(\bar{\lambda}^{y_0}_k,\lambda_{j_1})\|_{L^2_{t,x}}\notag\\
  &  + \sum_{\substack{ j_{2,3}\ge j_1+50 \\ j_1\ge k-2}} \|L(\lambda_{j_2},\bar{\lambda}^{y_0}_k)\|_{L^2_{t,x}} \|L(\bar{\lambda}_{j_3},\lambda_{j_1})\|_{L^2_{t,x}}\notag\\
  \lesssim &~ C^4 \varepsilon^2 2^{-2(\delta+\sigma)k}c_k(\sigma)^2,
  \end{align}
which completes the proof.
\end{proof}
\section{Parabolic estimates}\label{sec:parabolic}
\subsection{Schematic form of the parabolic equations for $(h,A)$}
We rewrite the parabolic equations for $(h,A)$ in a schematic form suitable for the subsequent estimates. For $h$, we rewrite \eqref{eq_parabolic_g} as 
\begin{equation}\label{para_h}
  \begin{aligned}
    \pa_t h_k - \Delta h_k =&~ P_k\bigl(  \pa_x W + \mathscr{A}\cdot \pa_x h + h\cdot \pa_x^2 h + \lambda \wedge \bar{\lambda}\bigr)\\
    =&~ 2^{ k}L(h_{\le k},\pa_x h_k) + \pa_x W_k + P_kL( \mathscr{A}, \pa_x h)  + P_k(\lambda \wedge \bar{\lambda}) .
  \end{aligned}
\end{equation}
and 
\begin{equation}
  \pa_t \dot{P}_j h  - \Delta \dot{P}_j h  =  2^{2j}L(\dot{P}_{\le j},\dot{P}_j h) + \dot{P}_j\big(\pa_x W  +  L( \mathscr{A}, \pa_x h) \big) + \dot{P}_j(\lambda \wedge \bar{\lambda}) .
\end{equation}

For $A$, we decompose it into its divergence-free and curl-free components:
\begin{equation}
  A = A_{\text{df}} + A_{\text{cf}}.
\end{equation}
A direct computation shows that the nonlinear terms in \eqref{eq_A} admit the following decomposition:
\begin{align}
  &\partial_\alpha \mathcal{F} + \partial_{\sigma}\operatorname{Im}(\lambda_\alpha^\gamma \bar{\lambda}^{\sigma}_\gamma) + \pa_\gamma \operatorname{Re}(\lambda_\alpha^\gamma \bar{\psi}) - \frac{1}{2}\partial_\alpha |\psi|^2\notag\\
=&~ \partial_\alpha( \mathcal{F}-\frac{1}{2}|\psi|^2)   + \mathbb{P}_{\text{cf}}\big(\partial_{\sigma}\operatorname{Im}(\lambda_\alpha^\gamma \bar{\lambda}^{\sigma}_\gamma) + \pa_\gamma \operatorname{Re}(\lambda_\alpha^\gamma \bar{\psi})\big)\notag\\
&+ \mathbb{P}_{\text{df}}\big(\partial_{\sigma}\operatorname{Im}(\lambda_\alpha^\gamma \bar{\lambda}^{\sigma}_\gamma) + \pa_\gamma \operatorname{Re}(\lambda_\alpha^\gamma \bar{\psi})\big)\notag\\
=&~ \partial_\alpha\big( \mathcal{F}-\frac{1}{2}|\psi|^2 - \delta^{\alpha \alpha'}\mathscr{R}_{\alpha'}\bigl(\mathscr{R}_{\gamma}\operatorname{Re}(\lambda^\gamma_\alpha \bar{\psi}) + \mathscr{R}_{\sigma}\operatorname{Im}(\lambda_\alpha^\gamma \bar{\lambda}^\sigma_\gamma) \bigr)\big)\notag\\
&+ \mathbb{P}_{\text{df}}\big(\partial_{\sigma}\operatorname{Im}(\lambda_\alpha^\gamma \bar{\lambda}^{\sigma}_\gamma) + \pa_\gamma \operatorname{Re}(\lambda_\alpha^\gamma \bar{\psi})\big)\notag\\
=& ~\mathbb{P}_{\text{df}}\big(\partial_{\sigma}\operatorname{Im}(\lambda_\alpha^\gamma \bar{\lambda}^{\sigma}_\gamma) + \pa_\gamma \operatorname{Re}(\lambda_\alpha^\gamma \bar{\psi})\big),
\end{align}
where the last equality follows from the identity $\partial_\alpha(\cdots) = \mathbb{P}_{\text{cf}}(\cdots)$ for the pure gradient term inside the parentheses. Consequently, applying the Leray projections $\mathbb{P}_{\text{df}}$ and $\mathbb{P}_{\text{cf}}$ to the parabolic equation \eqref{dt_A} yields the following schematic form for $A_{\text{cf}}$ and $A_{\text{df}}$:
\begin{align}
  \pa_t A_{k,\text{cf}} - \Delta A_{k,\text{cf}} &= 2^{ k}L(h_{\le k},\pa_x A_k) + P_k\bigl(\mathscr{A}\cdot(\pa_x\mathscr{A},\lambda\cdot \bar{\lambda})\bigr),\label{para_A_cf}\\ 
  \pa_t A_{k,\text{df}} - \Delta A_{k,\text{df}} &= 2^{ k}L(h_{\le k},\pa_x A_k) + 2^{k}P_k L^{(k)}(\lambda,\bar{\lambda})  \label{para_A_df}\\
  &\quad + P_k\bigl(\mathscr{A}\cdot(\pa_x\mathscr{A},\lambda\cdot \bar{\lambda})\notag\bigr)
\end{align}
Furthermore, the Ricci equation \eqref{Ricci_eq} implies the algebraic relation
\begin{equation}\label{Adf_lambda}
  \pa_x A_{k,\text{df}} = P_k(\lambda \wedge \bar{\lambda}). 
\end{equation}
 
\subsection{Bootstrap estimates for $(h,A)$}

We first recall the following estimates for parabolic equations.
\begin{lemma}\label{lem:parabolic_est}
  Let $u$ be a solution to the inhomogeneous heat equation
  \begin{equation}
    \partial_t u - \Delta u = F,\qquad u|_{t=0} = u_0,
  \end{equation}
  on the time interval $[0,1]$. Then the following estimates hold:
  \begin{align}
    \|P_k u\|_{L^\infty_t L^2_x} + 2^k \|P_k u\|_{L^2_{t,x}} &\lesssim \|P_k u_0\|_{L^2_x} + 2^{-k}\|P_k F\|_{L^2_{t,x}},\\[2pt]
    \|\dot{P}_j u\|_{L^\infty_t L^2_x} + 2^{j_+} \|\dot{P}_j u\|_{L^2_{t,x}} &\lesssim \|\dot{P}_j u_0\|_{L^2_x} + 2^{-j_+}\|\dot{P}_j F\|_{L^2_{t,x}},
  \end{align}
  where $k \in \mathbb{Z}_+$, $j \in \mathbb{Z}$, and $j_+ = \max(0,j)$.
\end{lemma}
\begin{proof}
  By Duhamel's principle,
  \[
  u(t) = e^{t\Delta}u_0 + \int_0^t e^{(t-s)\Delta} F(s)\,\mathrm{d}s.
  \]
  Applying $P_k$ (resp.\ $\dot{P}_j$) and using the fact that all $L^p_t$-norms are taken over $[0,1]$, the claimed bounds follow by the Mikhlin multiplier theorem and the boundedness of the Littlewood--Paley operators on $L_x^2$.
\end{proof}
Applying Lemma~\ref{lem:parabolic_est}, we obtain the following estimates for $(h,A)$.
\begin{lemma}\label{A_h_BA12}
  Under the bootstrap assumptions \eqref{BA1}--\eqref{BA6}, the following estimates hold for all $\sigma \ge 0$:
  \begin{align}
     &\|h_{\le 1}\|_{L^\infty_t \dot{H}^{1-\delta}_x}  \lesssim \langle C^2 \varepsilon\rangle^2 \varepsilon, \label{low_freq_h}\\
     &\|\pa_x h_k\|_{L^\infty_t L^2_x} + 2^k \|\pa_x h_k\|_{L^2_{t,x}} \lesssim  \langle C^2 \varepsilon\rangle^3     2^{-(\delta+\sigma)k}c_k(\sigma),  \label{high_freq_h}\\
     &\|A_k\|_{L^\infty_t L^2_x} + 2^k \|A_k\|_{L^2_{t,x}} \lesssim \langle C^2 \varepsilon\rangle^3 2^{-(\delta + \sigma) k}c_k(\sigma).\label{para_bound_A}
  \end{align}
\end{lemma}
\begin{proof}
  We first establish the estimates for $h$. For the low-frequency part $h_{\le 1}$, we apply Lemma~\ref{lem:parabolic_est} to the equation satisfied by $\dot{P}_j h$.  Using the Sobolev embedding $\dot{H}^{1-\delta}_x\cap \dot{H}^{1+\delta}_x \hookrightarrow L^\infty_x$ together with the bootstrap assumptions \eqref{BA1}--\eqref{BA2}, we obtain 
  \begin{align}
    &~\sum_{j\le 1}2^{2(1-\delta)j}\|\dot{P}_j h\|^2_{L^\infty_t L^2_x}\notag\\
    \lesssim&~ \sum_{j\le 1}2^{2(1-\delta)j}\|\dot{P}_j h_0\|^2_{ L^2_x} + \sum_{j\le 1}2^{4j}\|\dot{P}_{\le j}h\|^2_{L^\infty_{t,x}} \|\dot{P}_j h\|_{L^2_x}^2 \notag\\
    &+ \sum_{j\le 1}2^{2(1-\delta)j}\|\dot{P}_j\big(\pa_x W  +  L( \mathscr{A}, \pa_x h) \big) + \dot{P}_j(\lambda \wedge \bar{\lambda})\|^2_{L^2_{t,x}}\notag\\
    \lesssim&~  \|P_{\le 1} h_0\|_{ \dot{H}^{1-\delta}_x}^2 + \| h\|^2_{L^\infty_{t }(\dot{H}^{1-\delta}_x\cap \dot{H}^{1+\delta}_x)} \|  h_{\le 1}\|_{L^\infty_{t }\dot{H}^{1-\delta}_x}^2 \notag\\
    &+ \sum_{j\le 1}2^{2(1-\delta)j}\| \dot{P}_j\big(\pa_x W  +  L( \mathscr{A}, \pa_x h) \big) + \dot{P}_j(\lambda \wedge \bar{\lambda})\|_{L^2_tL^1_x}^2\notag\\
    \lesssim &~(\langle C^2 \varepsilon\rangle \varepsilon)^2  + \|P_{\le 1} L(\lambda,\bar{\lambda}) + P_{\le 1}L(\mathscr{A}, \pa_x h)\|_{L^\infty_t L^1_x}^2\notag\\
    \lesssim &~(\langle C^2 \varepsilon\rangle \varepsilon + \langle C \varepsilon\rangle (C \varepsilon)^2 )^2 \lesssim (\langle C^2 \varepsilon\rangle^2 \varepsilon)^2.
  \end{align}
  
For the estimates for $\pa_x h_k$, we apply Lemma~\ref{lem:parabolic_est} once more and invoke \eqref{A_L2}, \eqref{A_lambda_bilinear}, and \eqref{lambda_lambda_g_bilinear} to control the nonlinear terms. This yields
  \begin{align}
    &~\|\pa_x h_k\|_{L^\infty_t L^2_x} + 2^k \|\pa_x h_k\|_{L^2_{t,x}}\notag\\
    \lesssim&~ \|P_k \pa_xh_{0}\|_{L^2_x} +\|2^{k}L(h_{\le k},\pa_x h_k)\|_{L^2_{t,x}}\notag\\
    &+ 2^{-k}\|\pa_x P_k\big(\pa_x W  +  L( \mathscr{A}, \pa_x h)+(\lambda \wedge \bar{\lambda})\big)\|_{L^2_{t,x}}\notag\\
    \lesssim&~ 2^{-(\delta+\sigma)k}c_k(\sigma) +\|h\|_{L^\infty_{t,x}}\cdot 2^k\|\pa_x h_k\|_{L^2_{t,x}} +\|P_k(\lambda\cdot\bar{\lambda})^{(g)} + P_k(\mathscr{A}\cdot \mathscr{A})\|_{L^2_{t,x}}\notag\\
    \lesssim&~ \langle C^2 \varepsilon\rangle^3  2^{-(\delta+\sigma)k}c_k(\sigma).
  \end{align}

For the estimates for $A_{\text{cf}}$, we apply Lemma~\ref{lem:parabolic_est} to equation \eqref{para_A_cf} and use \eqref{A_dA_bilinear} together with \eqref{A_lambda2_bilinear} to control the nonlinear terms. This yields
\begin{align}
  &~\| A_{\text{cf},k}\|_{L^\infty_t L^2_x} + 2^k \|  A_{\text{cf},k}\|_{L^2_{t,x}}\notag\\
  \lesssim&~ \|P_k A_0\|_{L^2_x} +2^{-k} \|2^{ k}L(h_{\le k},\pa_x A_k) + P_k\bigl(\mathscr{A}\cdot(\pa_x\mathscr{A},\lambda\cdot \bar{\lambda})\bigr)\|_{L^2_{t,x}}\notag\\
  \lesssim&~ 2^{-\sigma k}c_k(\sigma) +\|h\|_{L^\infty_t \dot{H}^{1-\delta}_x\cap \dot{H}^{1+\delta}_x} \|\pa_x A_k\|_{L^2_{t,x}}\notag\\
  &+ 2^{-k}\|P_k\bigl(\mathscr{A}\cdot(\pa_x\mathscr{A},\lambda\cdot \bar{\lambda})\bigr)\|_{L^2_{t,x}}\notag\\
  \lesssim&~ \langle C^2 \varepsilon\rangle 2^{-(\delta + \sigma) k}c_k(\sigma) +  \langle C\varepsilon \rangle^2 C^2 \varepsilon 2^{-(\delta + \sigma) k}c_k(\sigma)\notag\\
  \lesssim&~ \langle C^2 \varepsilon\rangle^3 2^{-(\delta + \sigma) k}c_k(\sigma) .
\end{align}

To estimate $A_{\text{df}}$, it suffices to consider $ A_{\text{df},\ge 1}$, since the low-frequency part is controlled directly via the compatibility condition \eqref{Adf_lambda}.  Performing the standard energy estimate for the parabolic equation \eqref{para_A_df} satisfied by $A_{\text{df},k}$ with $k\ge 1$, we obtain 
\begin{align}
  &~\|A_{\text{df}, k}\|^2_{L^\infty_t L^2_x} +  \|\pa_x A_{\text{df}, k}\|_{L^2_{t,x}}^2\notag\\
\lesssim&~ \|P_k A_0  \|^2_{L^2_{x}} + |A_{\text{df}, k}\cdot 2^{k}P_k L^{(k)}(\lambda,\bar{\lambda}) |_{\mathscr{N}}\label{df_nonlin_1}\\
  &  + \|A_{\text{df}, k}\|_{L^2_{t,x}}\|2^{ k}L(h_{\le k},\pa_x A_k)    + P_k\bigl(\mathscr{A}\cdot(\pa_x\mathscr{A},\lambda\cdot \bar{\lambda})\bigr)\|_{L^2_{t,x}}\label{df_nonlin_2}.
\end{align}
The estimate for \eqref{df_nonlin_2} follows from the same arguments used above; it therefore remains to treat \eqref{df_nonlin_1}.
Applying \eqref{Adf_lambda} together with Lemma~\ref{lambda_quintic}, we obtain
\begin{align}
   &~|A_{\text{df}, k}\cdot 2^{k}P_k L^{(k)}(\lambda,\bar{\lambda}) |_{\mathscr{N}}\notag\\
   \lesssim&~ |L\big(P_k (\lambda\cdot\bar{\lambda})^{(g)}, P_k L^{(k)}(\lambda,\bar{\lambda})\big)|_{\mathscr{N}}\notag\\
   \lesssim&~ \|P_k (\lambda\cdot\bar{\lambda})^{(g)}\|_{L^2_{t,x}}^2 + \sum_{k_{1,2}\ge k-2}|L^{(k)}\big(P_k (\lambda\cdot\bar{\lambda})^{(g)}, P_k(\lambda_{k_1},\bar{\lambda}_{k_2})\big)|_{\mathscr{N}}\notag\\
   \lesssim &~ \langle C^2 \varepsilon\rangle^3 \, 2^{-2(\delta + \sigma)k} c_k(\sigma)^2,
\end{align}
which is of the required order.  Combining the above estimates completes the proof.
\end{proof}
Consequently, we have    
\begin{proposition}\label{pro:closeBA1}
  Under the bootstrap assumptions \eqref{BA1}--\eqref{BA6}, we have 
    \begin{align}
     &\| h\|_{L^\infty_t (\dot{H}^{1-\delta}_x\cap \dot{H}^{1+\delta}_x)}  \lesssim \langle C^2 \varepsilon\rangle^3 \varepsilon,  \\
     &\|(\pa_x h_k,A_k)\|_{L^\infty_t L^2_x} + 2^k \|(\pa_x h_k,A_k)\|_{L^2_{t,x}} \lesssim  \langle C^2 \varepsilon\rangle^3 2^{-(\delta+\sigma)k}c_k(\sigma).
  \end{align}
\end{proposition}
This proposition closes the bootstrap estimates \eqref{BA1}--\eqref{BA3} for $(h,A)$.
\section{Schr\"odinger estimates and the bootstrap argument}
In this section we complete the proof of Theorem~\ref{main} by establishing the required estimates for the Schr\"odinger variable $g\cdot
\lambda$ and closing the bootstrap argument.  With a slight abuse of notation, we continue to denote the product $g\cdot \lambda$ simply by $\lambda$.

The section is organized as follows.  In Section~\ref{sec:balance} we derive the mass and momentum balance laws for the frequency-localized Schr\"odinger variables.  In Section~\ref{sec:divcurl} we introduce the div-curl lemma and apply it to obtain the bilinear estimates~\eqref{BA4}--\eqref{BA5}.  In Section~\ref{sec:nonlinear_lambda} we prove the nonlinear estimates that control the right-hand side of the balance laws, thereby improving the bootstrap assumption~\eqref{BA2} for $\lambda$.  Finally, in Section~\ref{sec:closing} we collect all the improved bounds and conclude the bootstrap argument.

\subsection{Balance laws}\label{sec:balance}

We begin by writing the Schr\"odinger equation for $\lambda$ in a compact schematic form.  Recalling the gauge-invariant equation~\eqref{eq_lam} and the identities
\begin{equation}
  \begin{aligned}
   &~\psi\operatorname{Re}(\lambda_{\alpha \delta}\bar{\lambda}_\beta^\delta) - \lambda_{\alpha \mu}\bar{\lambda}^\mu_\sigma \lambda^\sigma_\beta \\
  = & ~\frac{1}{2} (\psi\, \bar{\lambda}_\beta^\delta - \lambda_\mu^\delta\, \bar{\lambda}_\beta^\mu )\lambda_{\alpha \delta} + \frac{1}{2}(\psi\,\bar{\lambda}_{\alpha \sigma}-\lambda_{\alpha \mu}\,\bar{\lambda}^\mu_\sigma )\lambda^\sigma_\beta,
  \end{aligned}
\end{equation}
and setting $U^\alpha = (2A-V)^{\alpha}$, we obtain the compact schematic form
\begin{equation}\label{eq_lambda_schematic}
  \begin{aligned}
    &~\sqrt{-1} (\partial_t + U^\alpha\pa_\alpha) \lambda+ \pa_\alpha(g^{\alpha \beta}\pa_\beta \lambda)-B\,\lambda\\
    =& ~  \lambda\cdot (\lambda \wedge \bar{\lambda}) + \pa_x \mathscr{A} \cdot \lambda+  \mathscr{A}^2\cdot \lambda,
  \end{aligned}
\end{equation}
together with the gauge relations
\begin{equation}
  B = \mathscr{R}^2 (\lambda\cdot \bar{\lambda}), \qquad V = \pa_x h + W.
\end{equation}

Let $Q_k \in \{b_1 P_k + b_2 P^{y}_{k' },P_{k,\gamma}\}$ for $ |b_1|,|b_2|\le 1$ and $|k-k'|\le 50$ and set $\phi_k = Q_k \lambda$.  Expanding the transport and potential terms using the commutator structure, we obtain
\begin{align}
  &~Q_k(\sqrt{-1}  U^\alpha\pa_\alpha \lambda -B\, \lambda)\notag\\
  =& ~ Q_k(\sqrt{-1}  U_{\ge k}^\alpha\pa_\alpha \lambda -B_{\ge k}\, \lambda) + Q_k(\sqrt{-1}  U_{\le k}^\alpha\pa_\alpha \lambda  -B_{\le k}\, \lambda ) \notag\\
  =& ~ Q_k \big[\Pi(\pa_x U , \lambda)  + \Pi_k(\lambda\cdot\bar{\lambda},\lambda)\big] + \sqrt{-1}[Q_k,U_{\le k}  \pa_x]\lambda_k - [Q_k,B_{\le k}]\lambda_k\notag\\
  &  +  \sqrt{-1}  U_{\le k}^\alpha\pa_\alpha \phi_k -B_{\le k}\, \phi_k.
\end{align}
Performing an analogous expansion for the elliptic part yields
\begin{align}
  &~Q_k\pa_\alpha(g^{\alpha \beta}\pa_\beta \lambda)\notag\\
  =&~Q_k\pa_\alpha(g_{> k}^{\alpha \beta}\pa_\beta \lambda) + Q_k\pa_\alpha(g_{\le k}^{\alpha \beta}\pa_\beta \lambda)\notag\\
  =& ~Q_k\big[\Pi (\pa_x h , \pa_x \lambda)  + L^{(k)}(\pa_x h_{\le k},\pa_x \lambda_k)\big]   + [Q_k, h_{\le k}\pa_x^2]\lambda_k \notag\\
  &  + \pa_\alpha (g^{\alpha\beta}\pa_\beta \phi_k) + \pa_x h\cdot \pa_x \phi_k .
\end{align}
We arrive at the Schr\"odinger equation for the frequency-localized variable $\phi_k$:
\begin{equation}\label{eq_phi_k}
  \begin{aligned}
    &\sqrt{-1} (\partial_t + U_{\le k}^\alpha\pa_\alpha) \phi_k+ \pa_\alpha(g^{\alpha \beta}\pa_\beta \phi_k)-B_{\le k} \phi_k\\
     = & -\sqrt{-1}[Q_k,U_{\le k}  \pa_x]\lambda_k + [Q_k,B_{\le k}]\lambda_k -[Q_k, h_{\le k}\pa_x^2]\lambda_k  \\
     & +   Q_k\bigl(\lambda\cdot (\lambda \wedge \bar{\lambda}) + \pa_x \mathscr{A} \cdot \lambda+  \mathscr{A}^2\cdot \lambda\bigr) + \pa_x h \cdot \pa_x\phi_k\\
     &-Q_k \big[\Pi(\pa_x \mathscr{A} , \lambda)  + \Pi_k(\lambda\cdot\bar{\lambda},\lambda) + L^{(k)}(2^k \pa_x h_{\le k}, \lambda_k)\big]  \\
     =: &~\mathcal{N}(\phi_k).
  \end{aligned}
\end{equation}

\subsubsection{Energy balance law}

Multiplying~\eqref{eq_phi_k} by $\overline{\phi}_k$ and taking the imaginary part, we compute
\begin{align}
 &~\operatorname{Im}\bigl(	\sqrt{-1}( \partial_t+ U_{\leq k}^\alpha \partial_{\alpha})  \phi_k \cdot\overline{\phi}_k \bigr)\notag\\
= & ~ \operatorname{Re}\bigl(	( \partial_t+ U_{\leq k}^\alpha \partial_{\alpha})  \phi_k \cdot\overline{\phi}_k \bigr)\notag\\
 =&   ~\frac 12 \partial_t |\phi_k|^2+\frac 12\partial_{\alpha} (U_{\leq k}^\alpha   |\phi_k|^2)-\frac 12\partial_{\alpha}U_{\leq k}^\alpha   |\phi_k|^2,
 \end{align}
and
 \begin{equation}
   \operatorname{Im}\bigl( \partial_{\alpha}( g^{\alpha \beta} \partial_{\beta}  \phi_k)\cdot\overline{\phi}_k \bigr)-\operatorname{Im}(B_{\le k} \phi_k \cdot \bar{\phi}_k)= \operatorname{Im}  \partial_{\alpha}( \overline{\phi}_k    \partial^{\alpha}  \phi_k).
 \end{equation}
Combining these identities yields the mass balance law
\begin{equation}\label{energy}
     \begin{aligned}
 	&~\frac 12 \partial_t |\phi_k|^2+\partial_{\alpha} \bigl(\frac 12 U_{\leq k}^\alpha   |\phi_k|^2+\operatorname{Im}    (\overline{\phi}_k   \partial^{\alpha}  \phi_k)\bigr)\\
    =&~\operatorname{Im} ( \mathcal{N}(\phi_k)\overline{\phi}_k )+\frac 12\partial_{\alpha}U_{\leq k}^\alpha   |\phi_k|^2=:\mathcal{E} (\phi_k ),
 \end{aligned}
\end{equation}
where $\mathcal{E}(\phi_k)$ denotes the nonlinear source terms of the mass balance law.

 \subsubsection{Momentum balance law}

Multiplying the equation by $\partial_\gamma \overline{\phi}_k$ and taking the real part, we obtain
 \begin{align}
 &~	\operatorname{Re}(\partial_\gamma \overline{\phi}_k\cdot 	\sqrt{-1}( \partial_t+ U_{\leq k}^\alpha \partial_{\alpha})  \phi_k )\nonumber\\
  =&\, \frac{1}{2} 	\operatorname{Re}(\partial_\gamma \overline{\phi}_k\cdot 	\sqrt{-1}( \partial_t+ U_{\leq k}^\alpha \partial_{\alpha})  \phi_k ) -\frac 12 	\operatorname{Re}(\partial_\gamma \phi_k\cdot 	\sqrt{-1}( \partial_t+ U_{\leq k}^\alpha \partial_{\alpha})  \overline{\phi}_k ) \nonumber\\
 	=&\,   \frac{1}{2} \partial_\gamma	\operatorname{Re}( \overline{\phi}_k\cdot 	\sqrt{-1}( \partial_t+ U_{\leq k}^\alpha \partial_{\alpha})  \phi_k ) -\frac 12\partial_t \operatorname{Re}( \sqrt{-1}\, \overline{\phi}_k\cdot 	 \partial_\gamma   \phi_k )\nonumber \\
 	&\,-\frac 12\partial_\alpha	\operatorname{Re}( \sqrt{-1}  U_{\leq k}^\alpha  \overline{\phi}_k  \partial_{\gamma} \phi_k )-\frac 12 \operatorname{Re}( \overline{\phi}_k  \sqrt{-1}   \partial_{\gamma}  U_{\leq k}^\alpha  \partial_{\alpha} \phi_k )\label{Mom_com_1}\\
 	&\,+\frac 12\operatorname{Re}( \sqrt{-1} \partial_\alpha	  U_{\leq k}^\alpha  \overline{\phi}_k  \partial_{\gamma} \phi_k ) \nonumber\\
 	=&\, \frac12 \partial_\gamma \operatorname{Re} (\overline{\phi}_k\mathcal{N}(\phi_k)-\overline{\phi}_k \partial_{\alpha}( g^{\alpha \beta} \partial_{\beta}  \phi_k))+\frac 12\partial_t \operatorname{Im} (\overline{\phi}_k \partial_\gamma \phi_k )+\frac 12 \partial_ \alpha \operatorname{Im} (    U_{\leq k}^\alpha  \overline{\phi}_k   \partial_{\gamma} \phi_k )\nonumber\\
 	&\,+\frac 12 \operatorname{Im} (   \overline{\phi}_k    \partial_\gamma U_{\leq k}^\alpha  \partial_{\alpha} \phi_k -   \overline{\phi}_k    \partial_ \alpha U_{\leq k}^\alpha  \partial_{\gamma} \phi_k ). \nonumber
 \end{align}
 and 
\begin{align}
  & \operatorname{Re}(\partial_\gamma \overline{\phi}_k \partial_\alpha (g^{\alpha \beta} \partial_\beta \phi_k))-\operatorname{Re}(\partial_\gamma \overline{\phi}_k \cdot B_{\le k} \phi_k)\notag\\
  =&~\partial_\alpha \operatorname{Re}(\partial_\gamma \overline{\phi}_k g^{\alpha \beta} \partial_\beta \phi_k) - \frac{1}{2} \partial_\gamma (g^{\alpha \beta} \partial_\alpha \overline{\phi}_k \partial_\beta \phi_k +B_{\le k} |\phi_k|^2 )  \\
  & + \frac{1}{2} \partial_\gamma g^{\alpha\beta}\partial_\alpha \phi_k \partial_\beta \phi_k + \frac{1}{2}\pa_\gamma B_{\le k} |\phi_k|^2, \notag
   \end{align}

For the term appearing in \eqref{Mom_com_1}, we note that 
 \begin{equation}
   \begin{aligned}
 -\frac{1}{2} \partial_\gamma \operatorname{Re}(\overline{\phi}_k \partial_\alpha (g^{\alpha \beta} \partial_\beta \phi_k)) =&\, -\frac{1}{2} \partial_\gamma \partial_\alpha \operatorname{Re}(\overline{\phi}_k g^{\alpha \beta} \partial_\beta \phi_k) + \frac{1}{2} \partial_\gamma (g^{\alpha \beta} \partial_\alpha \overline{\phi}_k \partial_\beta \phi_k)\nonumber\\
 = &\,-\frac{1}{4} \partial_\gamma \partial^2_{\alpha \beta} (g^{\alpha \beta}  |\phi_k|^2) + \frac{1}{4} \partial_\gamma \partial_\alpha (|\phi_k|^2 \partial_\beta g^{\alpha \beta})\nonumber\\
 &+ \frac{1}{2} \partial_\gamma (g^{\alpha \beta} \partial_\alpha \overline{\phi}_k \partial_\beta \phi_k).
 \end{aligned}
 \end{equation}
 
Collecting the above identities, we obtain the momentum balance law for $\phi_k$:
\begin{equation}\label{momentum}
  \begin{aligned}
&\frac{1}{2} \partial_t \operatorname{Im}(\overline{\phi}_k \partial_\gamma \phi_k) + \partial_\alpha [\operatorname{Re}(\partial_\gamma \overline{\phi}_k g^{\alpha \beta} \partial_\beta \phi_k) + \frac{1}{2} \operatorname{Im}(U^\alpha_{\leq k} \overline{\phi}_k \partial_\gamma \phi_k)]\\
&+ \frac{1}{4} \partial_\gamma \partial_\alpha (|\phi_k|^2 \partial_\beta g^{\alpha\beta}) - \frac{1}{4} \partial_\gamma \partial^2_{\alpha \beta} (|\phi_k|^2 g^{\alpha\beta}) -\frac{1}{2}\pa_\gamma (B_{\le k}|\phi_k|^2 ) \\
=&\,\operatorname{Re}(\partial_\gamma \overline{\phi}_k \mathcal{N}(\phi_k)) + \frac{1}{2} \operatorname{Im}(\overline{\phi}_k \partial_\alpha U^\alpha_{\leq k} \partial_\gamma \phi_k) - \frac{1}{2} \operatorname{Im}(\overline{\phi}_k \partial_\gamma U^\alpha_{\leq k} \partial_\alpha \phi_k) \\
 & - \frac{1}{2} \partial_\gamma g^{\alpha\beta}\partial_\alpha \phi_k \partial_\beta \phi_k  - \frac{1}{2}\pa_\gamma B_{\le k}|\phi_k|^2 -  \frac{1}{2} \partial_\gamma (\operatorname{Re}(\overline{\phi}_k \mathcal{N}(\phi_k)))\\
 =:&~ \mathcal{M}_\gamma(\phi_k). 
\end{aligned}
\end{equation}
Or equivalently,
\begin{equation}\label{momentum2}
  \begin{aligned}
&  \partial_t \operatorname{Im}(\overline{\phi}_k \partial_\gamma \phi_k) + \partial_\alpha [ 2\operatorname{Re}(\partial_\gamma \overline{\phi}_k   \partial^\alpha \phi_k) -\frac{1}{2} \pa_\gamma \partial^\alpha |\phi_k|^2] \\
& - \frac{1}{2}\pa_\gamma(B_{\le k} |\phi_k|^2) +  \pa_\alpha\operatorname{Im}(U^\alpha_{\leq k} \overline{\phi}_k \partial_\gamma \phi_k)   \\
=&~2 \mathcal{M}_\gamma(\phi_k) ,
\end{aligned}
\end{equation}
where we use the shorthand $\pa^\alpha = g^{\alpha \beta}\pa_\beta$.  Raising the index in \eqref{momentum2} with the help of \eqref{eq_parabolic_g}, we obtain 
\begin{equation}\label{momentum3}
  \begin{aligned}
&  \partial_t \operatorname{Im}(\overline{\phi}_k \partial^\gamma \phi_k) + \partial_\alpha [  \operatorname{Re}(\partial^\gamma \overline{\phi}_k   \partial^\alpha \phi_k) -\operatorname{Re}( \overline{\phi}_k   \partial^\gamma\partial^\alpha \phi_k)]\\
& +  \pa_\alpha[\operatorname{Im}(U^\alpha_{\leq k} \overline{\phi}_k \partial^\gamma \phi_k)]-\frac{1}{2}\pa^\gamma(B_{\le k}|\phi_k|^2)   \\
=&~2 \mathcal{M}^\gamma(\phi_k) + L^{(k)} (2^{2k}\pa_x h + 2^k \pa_x^2 h, \phi_k, \bar{\phi}_k ) +  2^k  L^{(k)} \big((\pa_x \mathscr{A},\mathscr{A}^2,\lambda \wedge \bar{\lambda}), \phi_k, \bar{\phi}_k \big) \\
=& ~2\widetilde{\mathcal{M}}^\gamma(\phi_k).
\end{aligned}
\end{equation}

 \subsection{Div-curl lemma and bilinear estimates}\label{sec:divcurl}
The following div-curl lemma, originally due to the second author in \cite{Zhou23}, is the central analytic tool that converts the integrated balance laws~\eqref{energy}, \eqref{momentum2} into bilinear space-time estimates.

\begin{lemma}[Div-curl lemma]\label{lemdiv-curl}
	Suppose that the functions $f^{ij}$ ($i,j=1,2$) satisfy 	
	$$
	\begin{gathered}
		\left\{\begin{array}{l}
			\partial_t f^{11}+\partial_x f^{12}=G^1, \\
			\partial_t f^{21}-\partial_x f^{22}=G^2,\\
		\end{array}\right. \\
		f^{11}, f^{12}, f^{21}, f^{22} \rightarrow 0, \text{ as  }x \rightarrow \infty,
	\end{gathered}
	$$
	then for $s \in [0,1]$ there holds that	
	\begin{equation}\label{divcurl}
	\begin{aligned}
		&\int_s^1 \int_{-\infty}^{+\infty} f^{11}(t-s) f^{22}(t)+f^{12}(t-s) f^{21}(t)  \mathrm{ d} x \mathrm{ d} t \\
        \leq&~ 2\max _{0 \leqslant t \leqslant 1} \|f^{11}(t) \|_{L^1_x}\cdot\max _{0 \leqslant t \leqslant 1} \|f^{21}(t) \|_{L^1_x}\\
		&+\left|\int_s^1 \int_{-\infty}^{+\infty}   G^2(t,x)\int_{-\infty}^x f^{11} (t-s,y) \mathrm{ d} y  \mathrm{ d} x \mathrm{ d} t\right| \\
		&+\left|\int_s^1 \int_{-\infty}^{+\infty}  G^1(t-s,x) \int^{+\infty}_x f^{21} (t,y) \mathrm{ d} y  \mathrm{ d} x \mathrm{ d} t\right|,
	\end{aligned}
	\end{equation}
	provided the right-hand side is finite. 
\end{lemma}
\begin{proof}
	 The same computation as in \cite{WaZ24} yields
	\begin{align*}
	&	\frac{\partial}{\partial t} \int_{x<y} f^{11} (t-s,x) f^{21} (t,y) \mathrm{ d} x\mathrm{ d} y+\int_{-\infty}^{+\infty}\left(f^{11}(t-s) f^{22}(t)+f^{12}(t-s) f^{21}(t)\right) \mathrm{ d} x \\
	=&~ \int_{-\infty}^{+\infty} \left( \int_{-\infty}^x f^{11} (t-s,y) \mathrm{ d} y\right)G^2(t,x) \mathrm{ d} x  +\int_{-\infty}^{+\infty} \left( \int^{+\infty}_x f^{21} (t,y) \mathrm{ d} y\right)G^1(t-s,x) \mathrm{ d} x ,
	\end{align*}
    then \eqref{divcurl} follows by integrating the above inequality with respect to $t$ over $[s, 1]$.
	\end{proof} 
 
To obtain the bilinear bounds~\eqref{BA4}--\eqref{BA5}, we pair the \emph{integrated} momentum law for $\lambda_{k,\gamma}$ --- namely~\eqref{momentum4}, obtained by integrating the pointwise momentum balance law~\eqref{momentum2} over the transverse directions $\widehat{x}_\gamma$ --- with various integrated balance laws for the low-frequency variables.  The three lemmas below treat the three types of low-frequency counterparts:
\begin{enumerate}
  \item[\textbf{(i)}] a free heat flow $e^{t\Delta}v_j$ (Lemma~\ref{lem:heat_divcurl});
  \item[\textbf{(ii)}] the parabolic variables $(\partial_x h_j, A_j)$ (Lemma~\ref{lem:Ah_divcurl});
  \item[\textbf{(iii)}] the Schr\"odinger variable $\lambda_j$ itself (Lemma~\ref{lem:lambda_divcurl}).
\end{enumerate}
The first lemma is presented with complete details; the remaining two follow the same template and we only indicate the necessary modifications.

For the reader's convenience, we record here the integrated momentum law for $\lambda_{k,\gamma}$, obtained by integrating~\eqref{momentum2} over $\widehat{x}_\gamma$ and translating by $y$:
\begin{equation}\label{momentum4}
  \begin{aligned}
&~ \partial_t \int \operatorname{Im}(\overline{\lambda}_{k,\gamma} \partial_\gamma \lambda_{k,\gamma})^{y }\, \mathrm{d} \hat{x}_\gamma\\
& + \partial_\gamma \int \delta_{\alpha \gamma} [ 2\operatorname{Re}(\partial_\gamma \overline{\lambda}_{k,\gamma}   \partial^\alpha \lambda_{k,\gamma}) -\frac{1}{2} \pa_\gamma \partial^\alpha |\lambda_{k,\gamma}|^2]^{y }\, \mathrm{d} \hat{x}_\gamma \\
& - \pa_\gamma \int [\frac{1}{2}B_{\le k} |\lambda_{k,\gamma}|^2 +  \delta_{\alpha \gamma}\operatorname{Im}(U^\alpha_{\leq k} \overline{\lambda}_{k,\gamma} \partial_\gamma \lambda_{k,\gamma})]^{y }\, \mathrm{d}\hat{x}_\gamma    \\
=&~\int  2 \mathcal{M}_\gamma(\lambda_{k,\gamma})^{y } \, \mathrm{d}\hat{x}_\gamma,
\end{aligned}
\end{equation}
which serves as the common high-frequency counterpart in all three applications of the div-curl lemma below.

\begin{lemma}\label{lem:heat_divcurl}
  Let $v \in L^1_{x}$ and set $v_j := P_j v$.  For $j+50 \le k$ we have
  \begin{equation}
    \begin{aligned}
    &2^k \sup_{y}\sup_{s\in [0,1]}\Big\|\boldsymbol{1}_{\{s\le t \le 1\}}\|e^{(t-s)\Delta}v_j\|_{L^1_{\hat{x}_\gamma}}\|\lambda^y_{k,\gamma}\|^2_{L^2_{\hat{x}_\gamma}}\Big\|_{L^1_{t,x_\gamma}}\\
  \lesssim  &~ \big(\|\lambda_{k}\|_{L^\infty_t L^2_x}^2 + 2^{-k}|\mathcal{M}_\gamma(\lambda_{k,\gamma})|_{\mathscr{N}}\big)\|v_j\|_{L^1_{x}}.
    \end{aligned}
  \end{equation}  
\end{lemma}
\begin{proof}
  We set $s = 0$; the general case follows by time translation.  Apply Lemma~\ref{lemdiv-curl} to the following pair of integrated laws:
  \begin{itemize}
    \item the integrated momentum law~\eqref{momentum4} for $\lambda_{k,\gamma}$ (high-frequency);
    \item the integrated heat semigroup identity
    \begin{equation}
      \partial_t \int |e^{t\Delta}v_j| \, \mathrm{d}\hat{x}_\gamma = \int \operatorname{sgn}(e^{t\Delta}v_j) \, \Delta e^{t\Delta}v_j \, \mathrm{d}\hat{x}_\gamma,
    \end{equation}
    which serves as the (trivial) integrated balance law for the low-frequency heat flow.
  \end{itemize}
  To relate the target quantity to the div-curl output, we use the elementary   estimate
  \begin{equation}\label{elem_est}
	\begin{aligned}
	& \sup_{y} \left\| \|e^{t\Delta}v_j \|_{L^1_{\widehat{x}_\gamma}}  \|   \lambda_{k,\gamma}^y\|_{L^2_{\widehat{x}_\gamma}}^2  \right\|_{L^2_{t,x_\gamma}}  \\
	\lesssim &~\sup_y  2^{-2k} \left\| \|e^{t\Delta}v_j \|_{L^1_{\widehat{x}_\gamma}}  \|  \pa_\gamma   \lambda^y_{k,\gamma}\|^2_{L^2_{\widehat{x}_\gamma}}  \right\|_{L^2_{t,x_\gamma}}.
	\end{aligned}
\end{equation}
Indeed, on the cone $\{|\xi|\sim 2^k,\ |\xi|\lesssim|\xi_\gamma|\}$ we have $\lambda_{k,\gamma}=2^{-k}K\ast\pa_\gamma\lambda_{k,\gamma}$ with $\|K\|_{L^1_x}\lesssim1$ (cf. Section~3). This mechanism is used throughout all three lemmas below.

  Applying Lemma~\ref{lemdiv-curl} to the above pair of integrated laws and transferring the $\partial_\gamma$ derivatives from $\pa_\gamma\pa_\alpha|\lambda_{k,\gamma}|^2$ onto the low-frequency heat flow via integration by parts where necessary, we obtain
  \begin{align}
    & \sup_{y }\iint  \|e^{t\Delta}v_j\|_{L^1_{\hat{x}_\gamma}}\cdot\|\pa_\gamma \lambda^{y }_{k,\gamma}\|^2_{L^2_{\hat{x}_\gamma}}\ \mathrm{d}t \mathrm{d}x_\gamma \notag\\
    \lesssim&~  \sup_{y } \Big|\iint \|e^{t\Delta}v_j\|_{L^1_{\hat{x}_\gamma}} \Big(\int \operatorname{Re}(h \cdot \pa_x \lambda_{k,\gamma}\cdot \pa_x\bar{\lambda}_{k,\gamma})^{y } \notag\\
    &\qquad \qquad \qquad\qquad \quad+ \operatorname{Im}(U_{\le k}\cdot \bar{\lambda}_{k,\gamma}\cdot \pa_x \lambda_{k,\gamma})^{y } + (B_{\le k} |\lambda_{k,\gamma}|^2)^{y } \mathrm{d} \hat{x}_{\gamma}\Big)\ \mathrm{d}t \mathrm{d}x_\gamma\Big|\notag\\
    &\quad + \Big|\iint \pa_\gamma\|e^{t\Delta}v_j\|_{L^1_{\hat{x}_\gamma}} \cdot \int  \operatorname{Re}(g \cdot\pa_x\lambda_{k,\gamma} \cdot \bar{\lambda}_{k,\gamma})^{y }   \mathrm{d} \hat{x}_{\gamma}\ \mathrm{d}t \mathrm{d}x_\gamma\Big|\notag\\
    &\quad + \bigl(2^k\|\lambda_{k,\gamma}\|_{L^\infty_t L^2_x}^2 + |\mathcal{M}_\gamma(\lambda_{k,\gamma})|_{\mathscr{N}}\bigr)\cdot \bigl(\|e^{t\Delta}v_j\|_{L^\infty_t L^1_x} + \|e^{t\Delta }\Delta v_j\|_{L^1_{t,x}}\bigr)\notag\\
    =: &\operatorname{Err}_1 +\operatorname{Err}_2 +\operatorname{Err}_3 .
  \end{align}
  This decomposition reflects the common architecture of all three proofs: $\operatorname{Err}_1$ and $\operatorname{Err}_2$ are lower-order geometric corrections involving $h$, $U_{\le k}$, and $B_{\le k}$, which are absorbed using the frequency separation $|j-k|\ge 50$ together with the smallness of the metric and gauge coefficients; $\operatorname{Err}_3$ collects the contributions from the nonlinear source terms  via the $\mathscr{N}$-norm.

  For $\operatorname{Err}_{1,2}$, we exploit the frequency gap $j +50\le k$ to obtain
  \begin{align}
    \operatorname{Err}_{1,2} &\lesssim \bigl(2^{j-k} + \|h,\ 2^{-k} U_{\le k},\ 2^{-2k}B_{\le k}\|_{L^\infty_{t,x}} \bigr) \cdot \text{LHS} \notag\\
    &\lesssim \bigl(2^{j-k} + \|h\|_{L^\infty_{t,x}} + \|\mathscr{A}_{\le k}\|_{L^\infty_t L^2_x} + \|P_{\le k}\mathscr{R}^2(\lambda\cdot \bar{\lambda})\|_{L^\infty_{t}L^1_x} \bigr)\cdot \text{LHS} \notag\\
    &\lesssim (2^{-50} + C\varepsilon \langle  C \varepsilon  \rangle)\cdot \text{LHS},
  \end{align}
  which is absorbed into the left-hand side by the smallness of $\varepsilon$.

  For $\operatorname{Err}_3$, the standard regularity estimate for the heat semigroup gives
  \begin{align}
    \operatorname{Err}_3 \lesssim \bigl(2^k\|\lambda_{k}\|_{L^\infty_t L^2_x}^2 + |\mathcal{M}_\gamma(\lambda_{k,\gamma})|_{\mathscr{N}}\bigr)\cdot \|v_j\|_{L^1_x}.
  \end{align}
  Combining the above estimates yields the desired bound.
\end{proof}

\begin{lemma}\label{lem:Ah_divcurl}
	Under the bootstrap assumptions~\eqref{BA1}--\eqref{BA5}, for $k \ge j$ and $s \in [0,1]$ we have 
		\begin{align}
	  \sup_{y} &~2^{\frac{k}{2}} \left\|\boldsymbol{1}_{\{s\le t \le 1\}} \| \mathscr{A}_j (t-s) \|_{L^2_{\widehat{x}_\gamma}}  \|   \lambda_{k,\gamma}^y\|_{L^2_{\widehat{x}_\gamma}}\right\|_{L^2_{t,x_\gamma}} \nonumber\\
    &   +2^{\frac{k}{2}}\left\|\boldsymbol{1}_{\{s\le t \le 1\}}\|\mathscr{A}_j(t) \|_{L^2_{\widehat{x}_\gamma}}  \|   \lambda_{k ,\gamma}^y(t-s)\|_{L^2_{\widehat{x}_\gamma}}   \right\|_{L^2_{t,x_\gamma}} \nonumber\\
       \lesssim&~    \big(\|\lambda_{k }\|_{L^2_{t,x}}^2+2^{-k}| \mathcal{M}_\gamma (\lambda_{k,\gamma})  |_{\mathscr{N}}\big)^{\frac{1}{2}}\cdot \langle C \varepsilon  \rangle 2^{-2\delta j }c_j . 
	\end{align}
\end{lemma}
 
\begin{proof}
  We set $s = 0$ without loss of generality.  By the estimate~\eqref{W_lambda_bilinear}, the case $\mathscr{A}=W$ is already covered for all $k\ge j$.  For $\mathscr{A}\in\{\partial_x h, A\}$ with $k-50\le j\le k$, the claim follows directly from  the $L^2_{t,x}$ bound \eqref{BA3} for $\mathscr{A}_j$ .  Hence it remains to consider $\mathscr{A}\in\{\partial_x h, A\}$ with $k\ge j+50$.

  We first construct the integrated balance laws for the low-frequency parabolic variables.  Differentiating the parabolic equation~\eqref{para_h} in $x$, testing against $\partial_x h_j$, and integrating over $\widehat{x}_\gamma$, we obtain the integrated balance law for $\partial_x h_j$:
\begin{equation}\label{h_div}
  \begin{aligned}
   &\pa_t \int |\pa_x h_j|^2\, \mathrm{d} \hat{x}_\gamma\\
    =&~ \int  2^{2j} L\big((I + h_{\le j} ), \pa_x h_j, \pa_x h_j\big)\, \mathrm{d} \hat{x}_\gamma\\
   &   +\int 2^j L\big(\pa_x h_j, \pa_x W_j + P_j L(\mathscr{A},\pa_x h) + P_j (\lambda \wedge \bar{\lambda})\big) \, \mathrm{d} \hat{x}_\gamma\\
  =: & ~ \mathcal{K}_1(\pa_x h_j).
  \end{aligned}
\end{equation}
  Similarly, multiplying~\eqref{para_A_cf} and~\eqref{para_A_df} by $A_{\mathrm{cf},j}$ and $A_{\mathrm{df},j}$ respectively and integrating over $\widehat{x}_\gamma$ yields the integrated balance law for $A_j$:
  \begin{equation}\label{A_div}
    \begin{aligned}
     &\pa_t \int |A_{\text{df},j} |^2 + |A_{\text{cf},j}|^2\, \mathrm{d} \hat{x}_\gamma\\
      = & ~  \int 2^{ 2 j}L\big((I + h_{\le j}),A_j, A_j\big) \, \mathrm{d} \hat{x}_\gamma + \int A_j \cdot P_j\bigl(\mathscr{A}\cdot(\pa_x\mathscr{A},\lambda\cdot \bar{\lambda}) \bigr) \, \mathrm{d} \hat{x}_\gamma \\
      &+ \int L^{(j)}\big(P_j (\lambda \wedge \bar{\lambda}), P_j(\lambda,\bar{\lambda})\big)   +\boldsymbol{1}_{\{j\le 4\}} L\big(A_{\le 4},  P_{\le 4}(\lambda\cdot \bar{\lambda})\big) \, \mathrm{d} \hat{x}_\gamma\\
      =: &~ \mathcal{K}_2(A_j),  
    \end{aligned}
  \end{equation}
  where we have used the compatibility condition~\eqref{Adf_lambda} to rewrite the term $A_{\mathrm{df},j}\cdot 2^{j}P_j L^{(j)}(\lambda,\bar{\lambda})$ into the last two lines of~\eqref{A_div}.

  We now apply the same div-curl procedure as in Lemma~\ref{lem:heat_divcurl}, pairing the integrated momentum law~\eqref{momentum4} for $\lambda_{k,\gamma}$ with the sum of~\eqref{h_div} and~\eqref{A_div}. 
  \begin{align}
  &\iint \|(\pa_x h_j, A_j )\|_{L^2_{\hat{x}_\gamma}}^2 \|\pa_\gamma \lambda^y_{k,\gamma}\|_{L^2_{\hat{x}_\gamma}}^2 \mathrm{d} t \mathrm{d} x_\gamma \notag\\
  \lesssim&~  \sup_{y } \Big|\iint\|(\pa_x h_j, A_j )\|_{L^2_{\hat{x}_\gamma}}^2\Big(\int \operatorname{Re}(h \cdot \pa_x \lambda_{k,\gamma}\cdot \pa_x\bar{\lambda}_{k,\gamma})^{y }\notag\\
  &\qquad \qquad \qquad\qquad \qquad+ \operatorname{Im}(U_{\le k}\cdot \bar{\lambda}_{k,\gamma}\cdot \pa_x \lambda_{k,\gamma})^{y } + (B_{\le k} |\lambda_{k,\gamma}|^2)^{y } \mathrm{d} \hat{x}_{\gamma}\Big)\ \mathrm{d}t \mathrm{d}x_\gamma\Big|\notag\\
  &\quad + \Big|\iint \pa_\gamma\|(\pa_x h_j, A_j )\|_{L^2_{\hat{x}_\gamma}}^2 \cdot \int  \operatorname{Re}(g \cdot\pa_x\lambda_{k,\gamma} \cdot \bar{\lambda}_{k,\gamma})^{y }   \mathrm{d} \hat{x}_{\gamma}\ \mathrm{d}t \mathrm{d}x_\gamma\Big|\notag\\
  &\quad + (2^k\|\lambda_{k,\gamma}\|_{L^\infty_t L^2_x}^2 + |\mathcal{M}(\lambda_{k,\gamma})|_{\mathscr{N}})\notag\\
  &\qquad \cdot (\|P_j(\pa_x h_0,  A_0) \|_{L^2_x}^2  +  |\mathcal{K}_1(\pa_x h_j )|_{ \mathscr{N}} +  |\mathcal{K}_2(A_j )|_{ \mathscr{N}}    )\notag\\
     = &\operatorname{Err}_1 +\operatorname{Err}_2 +\operatorname{Err}_3 , 
 \end{align}
  
  The error terms $\operatorname{Err}_1$ and $\operatorname{Err}_2$ are estimated exactly as in Lemma~\ref{lem:heat_divcurl} and are therefore omitted.  The only new feature is $\operatorname{Err}_3$, which now involves the nonlinear sources $\mathcal{K}_1$ and $\mathcal{K}_2$; these are controlled by the estimates of Lemma~\ref{A_h_BA12}, which completes the proof.
\end{proof}

\begin{lemma}\label{lem:lambda_divcurl}
	Under the bootstrap assumptions~\eqref{BA1}--\eqref{BA5}, for $k \ge j+50$ we have 
		\begin{align}
	  \sup_{y}  &~2^{\frac{k}{2}} \left\|\boldsymbol{1}_{\{t \ge s\}} \|  \lambda_j(t-s) \|_{L^2_{\widehat{x}_\gamma}}  \|   \lambda_{k,\gamma}^y(t)\|_{L^2_{\widehat{x}_\gamma}}\right\|_{L^2_{t,x_\gamma}} \nonumber\\
    &   +2^{\frac{k}{2}}\left\|\boldsymbol{1}_{\{t \ge s\}}\|  \lambda_j (t) \|_{L^2_{\widehat{x}_\gamma}}  \|   \lambda_{k,\gamma}^y(t-s)\|_{L^2_{\widehat{x}_\gamma}}   \right\|_{L^2_{t,x_\gamma}} \nonumber\\
       \lesssim&~    \big(\| \lambda_j \|_{L_t^\infty L_x^2}^2  +  | \mathcal{E} (\lambda_j)  |_{\mathscr{N}}\big)^{\frac{1}{2}} \big(\|\lambda_{k,\gamma }\|_{L^2_{t,x}}^2+2^{-k}| \mathcal{M}_\gamma (\lambda_{k,\gamma})  |_{\mathscr{N}}\big)^{\frac{1}{2}} . 
	\end{align}
\end{lemma}
\begin{proof}
  We set $s = 0$.  Apply Lemma~\ref{lemdiv-curl} to the following pair of integrated laws:
  \begin{itemize}
    \item the integrated mass law for $\lambda_j$,
    \begin{equation}\label{int_energy}
      \partial_t \int \frac12 |\lambda_j|^2 \, \mathrm{d}\widehat{x}_\gamma + \partial_\gamma \int \bigl(\operatorname{Im}(\overline{\lambda}_j \partial^{\gamma} \lambda_j) + \tfrac12 U^\gamma_{\le j} |\lambda_j|^2\bigr) \, \mathrm{d}\widehat{x}_\gamma = \int \mathcal{E}(\lambda_j) \, \mathrm{d}\widehat{x}_\gamma,
    \end{equation}
    obtained by integrating the pointwise mass balance law~\eqref{energy} over $\widehat{x}_\gamma$;
    \item the integrated momentum law~\eqref{momentum4} for $\lambda_{k,\gamma}$.
  \end{itemize}

  Using the  estimate~\eqref{elem_est} to convert $\|\lambda^y_{k,\gamma}\|_{L^2_{\hat{x}_\gamma}}$ into $2^{-k}\|\partial_\gamma\lambda^y_{k,\gamma}\|_{L^2_{\hat{x}_\gamma}}$, and applying Lemma~\ref{lemdiv-curl} to the above pair of integrated laws, we obtain the following decomposition (cf.~the proof of Lemma~\ref{lem:heat_divcurl}):
\begin{align}
	&\sup_y \iint \| \lambda_j \|_{L_{\widehat{x}_\gamma}^2}^2 \| \partial_\gamma \lambda_{k,\gamma}^y \|_{L_{\widehat{x}_\gamma}^2}^2 \ \mathrm{d} x_\gamma \mathrm{d}  t  \\
  \lesssim&~  \sup_{y } \Big|\iint \| \lambda_j \|_{L_{\widehat{x}_\gamma}^2}^2 \Big(\int \operatorname{Re}(h \cdot \pa_x \lambda_{k,\gamma}\cdot \pa_x\bar{\lambda}_{k,\gamma})^{y }\notag\\
  &\qquad \qquad \qquad\qquad \quad+ \operatorname{Im}(U_{\le k}\cdot \bar{\lambda}_{k,\gamma}\cdot \pa_x \lambda_{k,\gamma})^{y } + (B_{\le k} |\lambda_{k,\gamma}|^2)^{y } \mathrm{d} \hat{x}_{\gamma}\Big)\ \mathrm{d}t \mathrm{d}x_\gamma\Big|\notag\\
  &\quad + \Big|\iint \pa_\gamma\| \lambda_j \|_{L_{\widehat{x}_\gamma}^2}^2 \cdot \int  \operatorname{Re}(g \cdot\pa_x\lambda_{k,\gamma} \cdot \bar{\lambda}_{k,\gamma})^{y }   \mathrm{d} \hat{x}_{\gamma}\ \mathrm{d}t \mathrm{d}x_\gamma\Big|\notag\\
	&\quad + \left| \iint \int  \partial_x  \lambda_j \cdot  \lambda_j \, \mathrm{d} \widehat{x}_\gamma \int( \lambda_{k ,\gamma}  \cdot \partial_x \lambda_{k,\gamma})^y \mathrm{d} \widehat{x}_\gamma  \ \mathrm{d} x_\gamma \mathrm{d}  t  \right| \nonumber \\
	&\quad + ( 2^k \|   \lambda_{k,\gamma}  \|^2_{L_t^\infty L_x^2} +  | \mathcal{M}_\gamma(\lambda_{k,\gamma} )  |_{\mathscr{N}} )  ( \| \lambda_j \|_{L_t^\infty L_x^2}^2 +  | \mathcal{E} (\lambda_j)  |_{\mathscr{N}} ) \nonumber \\
	&= \mathrm{ Err}_1 + \mathrm{ Err}_2 + \mathrm{ Err}_3 + \mathrm{ Err}_4 . \nonumber
\end{align}
  Among these, the leading term is the left-hand side, which arises from the pairing of $\|\partial_\gamma\lambda_{k,\gamma}\|^2_{L^2_{\hat{x}_\gamma}}$ (from the integrated momentum law) with $\frac12\|\lambda_j\|^2_{L^2_{\hat{x}_\gamma}}$ (from the integrated mass law).  The error analysis follows the template of Lemma~\ref{lem:heat_divcurl}: $\operatorname{Err}_1$ and $\operatorname{Err}_2$ are the geometric corrections, absorbed as before using the frequency gap $k \ge j+50$; $\operatorname{Err}_3$ comes from the cross-coupling of the momentum fluxes $\operatorname{Im}(\bar{\lambda}_j\partial^\alpha\lambda_j)$ and $\operatorname{Im}(\bar{\lambda}_{k,\gamma}\partial_\gamma\lambda_{k,\gamma})$ and is controlled analogously; $\operatorname{Err}_4$ collects the nonlinear source terms and is of the required form.  This completes the proof.
\end{proof}

\subsection{Interaction Morawetz estimate}

In this subsection we follow the strategy of Ifrim and Tataru \cite{ifrim_Global_2024} to prove the interaction Morawetz estimate \eqref{BA6} for $\phi_k$. 

\begin{proposition}\label{pro:Morawetz}
  Under the bootstrap assumptions \eqref{BA1}--\eqref{BA6}, for $\phi_k = b_1 \lambda_k + b_2 \lambda^{y_0}_{k'}$ with $|b_1|,|b_2|\le 1$ and $|k-k'|\le 50$, we have 
  \begin{equation}
    \begin{aligned}
    &~\||D|^{\frac{1}{2}}|\phi_k|^2\|_{L^2_{t,x}}^2 \\
    \lesssim &~ \langle C^3 \varepsilon \rangle C^4\varepsilon^2\, 2^k (2^{-(\delta+\sigma)k}c_k(\sigma))^4\langle 2^k |y_0| \rangle\\
    &+ 2^k (C2^{-(\delta+\sigma)k}c_k(\sigma))^2 \\
    &\quad  \cdot \big(|2^{-k}\widetilde{\mathcal{M}}^\gamma(\phi_k),  \mathcal{E}(\phi_k) |_{\mathscr{N}}   + \sup_y |L^{(k)}(\phi_k,\phi_k,\pa_x U^y_{\le k} ) |_{\mathscr{N}}\big)
    \end{aligned}
  \end{equation}
\end{proposition}
\begin{proof}

We define the \textit{Morawetz interaction potential}
\begin{align} \label{interapoten}
 I(\phi_k) = -\int_{\mathbb{R}^2\times\mathbb{R}^2 } a_\gamma(x-y) \, |\phi_k(x)|^2 \, \mathrm{Im} (\bar{\phi}_k \pa^\gamma \phi_k) (y) \, \mathrm{d} x \mathrm{d}y
\end{align}
where the weight functions are given by
\begin{equation}
  a(x) = |x|,\quad a_\gamma(x) = \pa_\gamma a,\quad a_{\alpha \gamma}(x) = \pa_\alpha a_\gamma.
\end{equation}
We note that convolution with the kernel $a_{\alpha \gamma}$ can be interpreted as a homogeneous Fourier multiplier of order $-1$ with symbol $\xi_\alpha \xi_\gamma |\xi|^{-3}$.

Taking the time derivative of the interaction Morawetz potential and using the balance laws \eqref{energy} and \eqref{momentum3}, we obtain
\begin{align}
&     \frac{\mathrm{d}}{\mathrm{d} t}I(\phi_k)\nonumber\\
    =& \int a_{\alpha \gamma}(x-y)\, |\phi_k(x)|^2 \, [2\mathrm{Re} (\pa^\gamma \overline{\phi}_k \pa^\alpha \phi_k) - \frac{1}{2}\pa^\gamma \pa^\alpha|\phi_k|^2 ](y) \, \mathrm{d}x\mathrm{d}y\nonumber\\
    &  - \int a_{\alpha \gamma}(x-y)\, 2 \mathrm{Im}(\overline{\phi}_k \pa^\gamma \phi_k)(x) \, \mathrm{Im}(\overline{\phi}_k \pa^\alpha \phi_k)(y) \, \mathrm{d}x\mathrm{d}y\nonumber\\
  = & ~ J(\phi_k) + \operatorname{Err},
\end{align}
where the error term $\operatorname{Err}$ collects the gauge-dependent lower-order contributions as 
\begin{align}
   &\operatorname{Err}\nonumber\\
   = &~ \int (x-y)a_{\alpha \gamma}(x-y)\, |\phi_k(x)|^2 \, \mathrm{Im}(\overline{\phi}_k \pa^\gamma \phi_k) (y)\, \pa_x U^\alpha_{\le k}\bigl(y+s(x-y)\bigr) \, \mathrm{d}x\mathrm{d}y\mathrm{d}s\nonumber\\
   &  + \int a_\gamma(x-y)\, \bigl[\mathcal{E}(\phi_k)(x)\,\mathrm{Im}(\overline{\phi}_k \pa^\gamma \phi_k)(y)- 2|\phi_k(x)|^2 \widetilde{\mathcal{M}}^\gamma(\phi_k)(y)\bigr] \, \mathrm{d}x \mathrm{d}y\nonumber\\
   &  + \int (\pa^2 a)(x-y)\cdot |\phi_k(x)|^2 \,[B_{\le k} |\phi_k|^2](y) \, \mathrm{d}x \mathrm{d}y \nonumber\\
    &  + \int (\pa a)(x-y)\cdot |\phi_k(x)|^2 \,[\pa_x h \cdot B_{\le k} |\phi_k|^2](y) \, \mathrm{d}x \mathrm{d}y \nonumber\\
    =&~ \text{Err}_1 + \text{Err}_2 + \text{Err}_3 + \text{Err}_4. 
\end{align}

We now simplify the main term $J(\phi_k)$. Integrating by parts in the first integral to move one derivative off $|\phi_k|^2$, we find
\begin{align}
    &~\int a_{\alpha \gamma}(x-y)\, |\phi_k(x)|^2 \, [2\mathrm{Re} (\pa^\gamma \overline{\phi}_k \pa^\alpha \phi_k) - \frac{1}{2}\pa^\gamma \pa^\alpha|\phi_k|^2 ](y) \, \mathrm{d}x \mathrm{d}y\nonumber\\
    =& ~ \int a_{\alpha \gamma}(x-y)\, \bigl[|\phi_k(x)|^2 \, \mathrm{Re} (2\pa^\gamma \overline{\phi}_k \pa^\alpha \phi_k)(y) + \frac{1}{2}\pa^\gamma|\phi_k(x)|^2\, \pa^\alpha|\phi_k(y)|^2\bigr] \, \mathrm{d}x \mathrm{d}y\nonumber\\
    &  + \text{Err}_5,
\end{align}
where the boundary term $\text{Err}_5$, arising from the commutator between the covariant and Euclidean derivatives, is
\begin{equation}
  \begin{aligned}
    \text{Err}_5
    =& \int (\pa^2 a)(x-y)\bigl[ (\pa_x h \cdot \pa_x|\phi_k|^2)(x)\, |\phi_k|^2 (y) + (\pa_x h \cdot |\phi_k|^2)(x)\, \pa_x|\phi_k(y)|^2 \bigr] \, \mathrm{d}x \mathrm{d}y.
  \end{aligned}
\end{equation}
Substituting this back, $J(\phi_k)$ becomes
 \begin{align}
    J(\phi_k) 
  =&~ 2\int a_{\alpha \gamma}(x-y)\, |\phi_k(x)|^2 \, \mathrm{Re} (\pa^\gamma \overline{\phi}_k \pa^\alpha \phi_k)(y) \, \mathrm{d}x\mathrm{d}y\nonumber\\
  &- 2\int a_{\alpha \gamma}(x-y)\, \mathrm{Im}(\overline{\phi}_k \pa^\gamma \phi_k)(x) \, \mathrm{Im}(\overline{\phi}_k \pa^\alpha \phi_k)(y) \, \mathrm{d}x\mathrm{d}y\nonumber\\
   &+ \frac{1}{2}\int a_{\alpha \gamma}(x-y)\,\pa^\gamma|\phi_k(x)|^2\,\pa^\alpha|\phi_k(y)|^2 \, \mathrm{d}x \mathrm{d}y + \text{Err}_5. \label{eq:J_expanded}
 \end{align}
 
To reveal the coercive structure of $J(\phi_k)$, we employ the following algebraic identity, valid for any complex-valued function $u$:
 \begin{align}
    &\mathrm{Re}\bigl[( u(x) \pa^\gamma u(y)-\pa^\gamma u(x) u(y))\cdot ( \bar{u}(x) \pa^\alpha \bar{u}(y)-\pa^\alpha \bar{u}(x) \bar{u}(y))\bigr]\nonumber\\
    =& ~|u(x)|^2\mathrm{Re}(\pa^\gamma \bar{u} \pa^\alpha u)(y) +|u(y)|^2\mathrm{Re}(\pa^\gamma \bar{u} \pa^\alpha u)(x)\nonumber\\
    &  -2 \mathrm{Re}\bigl(\pa^\gamma u(x) u(y) \cdot \bar{u}(x) \pa^\alpha \bar{u}(y) \bigr)\nonumber\\
    =&~ |u(x)|^2\mathrm{Re}(\pa^\gamma \bar{u} \pa^\alpha u)(y) +|u(y)|^2\mathrm{Re}(\pa^\gamma \bar{u} \pa^\alpha u)(x) \nonumber\\
    &  -2\,\mathrm{Im}(\bar{u} \pa^\gamma u)(x)\, \mathrm{Im}(\bar{u} \pa^\alpha u)(y) - \frac{1}{2}\pa^\gamma|u(x)|^2 \pa^\alpha|u(y)|^2. \nonumber
 \end{align}
Thanks to the symmetry $a_{\alpha\gamma}=a_{\gamma\alpha}$ and the convexity of $a(x)=|x|$, the Hessian $a_{\alpha\gamma}$ is positive semi-definite.  Applying the above identity with $u=\phi_k$ and exploiting this positivity, we deduce from \eqref{eq:J_expanded} that
\begin{align}
    J(\phi_k)
   =&~ \int a_{\alpha \gamma}(x-y) \, F^\alpha(x,y) \overline{F^\gamma(x,y)} \, \mathrm{d}x \mathrm{d}y \nonumber\\
   &+ \int a_{\alpha \gamma}(x-y) \, \pa^\gamma|\phi_k(x)|^2 \, \pa^\alpha|\phi_k(y)|^2 \, \mathrm{d}x \mathrm{d}y + \text{Err}_5\\
   \ge&~ \int a_{\alpha \gamma}(x-y) \, \pa^\gamma|\phi_k(x)|^2 \, \pa^\alpha|\phi_k(y)|^2 \, \mathrm{d}x \mathrm{d}y + \text{Err}_5,\nonumber
\end{align}
where $F^\alpha(x,y) := \phi_k(x) \pa^\alpha \phi_k(y) - \pa^\alpha \phi_k(x) \phi_k(y)$, and we have discarded the nonnegative term $\int a_{\alpha\gamma}F^\alpha\bar{F}^\gamma$.

The remaining dominant term is treated by a further integration by parts.  Recalling that $a_{\alpha\gamma} = \pa_\alpha\pa_\gamma a$ is the Hessian of $a(x) = |x|$, convolution with the kernel $a_{\alpha\gamma}$ acts as the homogeneous Fourier multiplier of order $-1$ with symbol $2\pi\,\xi_\alpha\xi_\gamma|\xi|^{-3}$.  Applying Plancherel's theorem and replacing the covariant derivatives $\pa^\gamma = g^{\gamma\beta}\pa_\beta$, $\pa^\alpha = g^{\alpha\beta}\pa_\beta$ by the Euclidean derivatives --- equivalently, replacing $g^{\alpha\beta}$ by $\delta^{\alpha\beta}$ --- the principal part yields
\begin{align}
     &\int a_{\alpha \gamma}(x-y) \, \pa^\gamma|\phi_k(x)|^2 \, \pa^\alpha|\phi_k(y)|^2 \, \mathrm{d}x \mathrm{d}y\\
     =& ~2\pi \big\||D|^{\frac{1}{2}}|\phi_k|^2\big\|_{L^2_{x}}^2
        + \int (\pa^2 a)(x-y)\, (\pa_x h \cdot |\phi_k|^2)(x)\, \pa_x|\phi_k(y)|^2 \, \mathrm{d}x \mathrm{d}y \nonumber\\
     &  + \int (\pa^3 a)(x-y)\, (\pa_x h \cdot |\phi_k|^2)(x)\, |\phi_k(y)|^2 \, \mathrm{d}x \mathrm{d}y \nonumber\\
     &   + \int (\pa^4 a)(x-y)\, (h \cdot |\phi_k|^2)(x)\, |\phi_k(y)|^2 \, \mathrm{d}x \mathrm{d}y\nonumber\\
  = &~ 2\pi \big\||D|^{\frac{1}{2}}|\phi_k|^2\big\|_{L^2_{x}}^2 - \text{Err}_6.\nonumber
\end{align}
The first term on the right is precisely the desired coercive quantity; the remaining integrals arise from the difference between the covariant derivatives $\pa^\alpha = g^{\alpha\beta}\pa_\beta$ and the Euclidean derivatives $\pa_\alpha$ (equivalently, from replacing $g^{\alpha\beta}$ by $\delta^{\alpha\beta}$), and are collected in $\mathrm{Err}_6$.

Integrating the above identities in time and rearranging, we arrive at the key estimate
\begin{equation}
    \begin{aligned}
    \big\||D|^{\frac{1}{2}}|\phi_k|^2\big\|_{L^2_{t,x}}^2 \lesssim \int \sum_{i=1}^6 \operatorname{Err}_i \, \mathrm{d}t.
    \end{aligned}
\end{equation}

It remains to bound each error term.  We group them into three pairs.

We first consider $\operatorname{Err}_1$ and $\operatorname{Err}_2$, which involve the nonlinear source terms $\mathcal{E}(\phi_k)$ and $\widetilde{\mathcal{M}}^\gamma(\phi_k)$ of the balance laws, together with the transport correction containing $\pa_x U_{\le k}$.  Directly from the definitions,
\begin{align}
 \int\text{Err}_{1,2}\, \mathrm{d}t
\lesssim &~ \|\phi_k\|_{L^\infty_t L^2_x}^2 \cdot |\widetilde{\mathcal{M}}^\gamma(\phi_k),\, 2^k \mathcal{E}(\phi_k)|_{\mathscr{N}}\nonumber\\
    &  + \|\phi_k\|_{L^\infty_t L^2_x}^2 \, \sup_y |L^{(k)}(\phi_k,\phi_k,2^k \pa_x U^y_{\le k})|_{\mathscr{N}} .
\end{align}

Next, we treat $\operatorname{Err}_3$ and $\operatorname{Err}_4$, which contain the low-frequency gauge potential $B_{\le k}$.  We first record the kernel estimate
\begin{equation}\label{kernelda}
  \|\pa^2 a * |\phi_k|^2\|_{L^2_x} \lesssim \||\nabla|^{-1}\mathscr{R}^2|\phi_k|^2\|_{L^2_x} \lesssim \|\phi_k\|_{L^2_x}^2,
\end{equation}
which follows by interpreting the convolution with kernel $\pa^2 a$ as a Fourier multiplier of order $-1$.  To handle $B = \mathscr{R}^2 (\lambda\cdot \bar{\lambda}) + \pa_x \mathscr{A} + \mathscr{A}^2$, we invoke the bilinear estimates \eqref{A_lambda_bilinear}, \eqref{lambda_lambda_bilinear}, \eqref{A_dA_lambda_trilinear} and \eqref{B_lambda_trilinear}.  This yields
\begin{align}
 \int\text{Err}_{3,4}\, \mathrm{d}t
\lesssim &~ \| \phi_k \|^2_{L^\infty_t L^2_x} \cdot \|B_{\le k} |\phi_k|^2\|_{L^1_{t}L^2_x}\nonumber\\
    &  + \|\phi_k\|_{L^\infty_t L^2_x}^4 \|\pa_x h\|_{L^2_t L^\infty_x} \| P_{\le k}(\pa_x \mathscr{A} + \mathscr{A}^2)\|_{L^2_t L^\infty_x}\nonumber\\
    &  + \|\phi_k\|_{L^\infty_t L^2_x}^4 \|\pa_x h\|_{L^2_t L^\infty_x} \|\mathscr{R}^2(\lambda_{\le k+50}\cdot \bar{\lambda}_{\le k+50})\|_{L^2_t L^\infty_x}\nonumber\\
    &  + \|\phi_k\|_{L^\infty_t L^2_x}^2 \|\pa_x h\|_{L^2_t L^\infty_x} \, 2^k \|L(\lambda_{\ge k+50}\cdot \bar{\lambda}_{\ge k+50},\, |\phi_k|^2)\|_{L^{1}_{t,x}}\nonumber\\
    \lesssim &~ \langle C^3 \varepsilon \rangle C^4\varepsilon^2\, 2^k (2^{-(\delta+\sigma)k}c_k(\sigma))^4 \langle 2^k |y_0| \rangle.
\end{align}

Finally, we estimate $\operatorname{Err}_5$ and $\operatorname{Err}_6$, which involve higher derivatives of the weight $a$ coupled with the metric perturbation $h$.  Arguing similarly to \eqref{kernelda}, we have the pointwise bounds
\begin{equation}
  \begin{aligned}
    \|\pa^2 a *(\pa_x h\cdot |\phi_k|^2)\|_{\dot{H}^{\frac{1}{2}}_x} &\lesssim \|\pa_x h\|_{L^\infty_x\cap \dot{H}^1_x}\big\||\phi_k|^2\big\|_{\dot{H}^{\frac{1}{2}}_x},\\
    \bigl\|\bigl[\pa^3 a * (\pa_x h\cdot |\phi_k|^2)\bigr]\cdot |\phi_k|^2\bigr\|_{L^2_x} &\lesssim \|\pa_x h\|_{L^2_x}\big\||\phi_k|^2\big\|^2_{L^4_x}\\
      &\lesssim \|\pa_x h\|_{L^2_x}\big\| |\phi_k|^2\big\|^2_{\dot{H}^{\frac{1}{2}}_x},\\
    \bigl\|\bigl[\pa^4 a * (h\cdot |\phi_k|^2)\bigr]\cdot |\phi_k|^2\bigr\|_{L^2_x} &\lesssim \big\||D|^{\frac{1}{2}}(h\cdot |\phi_k|^2)\big\|_{L^2_x}\big\| |\phi_k|^2\big\|_{\dot{H}^{\frac{1}{2}}_x}.
  \end{aligned}
\end{equation}
For the first and the last inequality we apply the multiplicative estimate
\begin{equation}
  \|u v\|_{\dot{H}^{\frac{1}{2}}_x} \lesssim \|u\|_{L^\infty_x \cap \dot{H}_x^1}\|v\|_{\dot{H}_x^{\frac{1}{2}}}
\end{equation}
together with the smallness assumption \eqref{BA1} for $h$.  Integrating in time, we obtain
 \begin{align}
 &~\int\text{Err}_{5,6}\, \mathrm{d}t\notag\\
\lesssim &~   \bigl(\|\pa_x h\|_{L^\infty_t L^2_x} + \|\pa_x h\|_{L^2_t L^\infty_x} +  \|h\|_{L^\infty_t(\dot{H}_x^{1-\delta}\cap \dot{H}_x^{1+\delta})}\bigr)\big\||D|^{\frac{1}{2}}|\phi_k|^2\big\|^2_{L^2_{t,x}},
\end{align}
which, in view of the smallness of $h$, is absorbed into the left-hand side of the main estimate.  This completes the proof.
\end{proof}

\subsection{Nonlinear estimates for the Schr\"odinger variable}\label{sec:nonlinear_lambda}

We now prove the nonlinear estimates that control the right-hand sides of the balance laws~\eqref{energy}--\eqref{momentum2}, thereby improving the bootstrap assumptions~\eqref{BA2} and \eqref{BA6} for $\lambda$.

Recall that $\phi_k = Q_k\lambda$ with $Q_k \in \{b_1 P_k + b_2 P^{y_0}_{k'}, P_{k,\gamma}\}$ for $|b_1|,|b_2|\le 1$ and $|k-k'|\le 50$.  Expanding, e.g., $\mathcal{E}(\phi_k)=\operatorname{Im}(\mathcal{N}(\phi_k)\overline{\phi}_k)+\frac12\partial_\alpha U^\alpha_{\le k}|\phi_k|^2$ into multilinear forms, each term factors as a product of translated and untranslated copies of $\lambda$ and $\bar{\lambda}$.  Purely untranslated terms reduce to the case $y_0=0$, while purely translated ones differ only by a factor $\langle 2^k|y_0|\rangle$ coming from commutators.  The only new difficulty lies in the cross terms---such as products of $\mathcal{N}(\lambda^{y_0}_{k'})$ with $\bar{\lambda}_{k}$---which pair a translated factor with an untranslated one; by Lemma~\ref{lem:commutator}, the commutators in such terms contribute an additional factor $\langle 2^k|y_0|\rangle$.  Hence it suffices to control expressions in which exactly one $\lambda$-factor carries the translation $y_0$, tracking the resulting $\langle 2^k|y_0|\rangle$ factor.  The same reduction applies to $\mathcal{M}(\phi_k)$ and $\widetilde{\mathcal{M}}(\phi_k)$.

For the nonlinear source term $\mathcal{E}
(\phi_k)$, we may set $k' = k$ without loss of generality.  It suffices to consider the expressions
  \begin{align}
   &\operatorname{Im}(\bar{\lambda}_k\mathcal{N}(\lambda^{y_0}_{k})) + \frac{1}{2}\pa_x U_{\le k}\cdot \lambda_k \cdot \bar{\lambda}_k^{y_0}\notag\\
  =&~ \langle 2^k |y_0| \rangle L\big(2^k \pa_x h_{\le k} +\pa_x \mathscr{A}_{\le k} + 2^{-k}\pa_x B_{\le k} , \ L^{(k)}(\bar{\lambda}_k, \lambda^{y_0}_k)\big)     \notag\\
  &  + \bar{\lambda}_k\cdot  \Pi_k(\lambda\cdot \bar{\lambda}, \lambda)^{y_0}  + \bar{\lambda}\cdot \Pi_k(\pa_x \mathscr{A}, \lambda)^{y_0} + \bar{\lambda}_k \cdot \pa_x h_{> k}\cdot \pa_x\lambda_k^{y_0}\notag\\
  &  + \bar{\lambda}\cdot P_k(\lambda\cdot (\lambda \wedge \bar{\lambda}) + \pa_x \mathscr{A}\cdot \lambda + \mathscr{A}^2 \cdot \lambda)^{y_0}\notag\\
=  & ~ \langle 2^k |y_0| \rangle L\big(2^k \pa_x h  +\pa_x A_{\text{cf},\le k} + (\lambda\cdot\bar{\lambda})^{(g)}_{\le k} + 2^{-k}\pa_x(\lambda\cdot \bar{\lambda})_{\le k}    , \ L^{(k)}(\bar{\lambda}_k, \lambda^{y_0}_k)\big)       \notag\\
  &  + \bar{\lambda}_k\cdot  \Pi_k(\lambda\cdot \bar{\lambda}, \lambda)^{y_0}  + \bar{\lambda}_k\cdot \Pi_k\big( (\pa_x^2 h, \pa_x A_{\text{cf}}), \lambda\big)^{y_0} \notag\\
  & +    \bar{\lambda}_k\cdot P_k\big(\lambda\cdot (\lambda\cdot\bar{\lambda})^{(g)} + (\pa_x^2 h, \pa_x A_{\text{cf}})\cdot \lambda + \mathscr{A}^2 \cdot \lambda\big)^{y_0},\label{nonlinear_lambda_energy}
\end{align}
where we have used Remark~\ref{W_cur_good} and~\eqref{Adf_lambda} to rewrite $\pa_x W$, $\pa_x A_{\text{df}}$, and $\lambda \wedge \bar{\lambda}$ as $(\lambda\cdot\bar{\lambda})^{(g)}$.  Similarly, for the momentum source terms $2^{-k}\mathcal{M}(\phi_k)$, $2^{-k}\widetilde{\mathcal{M}}(\phi_k)$ it suffices to control
\begin{align}
 &\langle 2^k |y_0| \rangle L\big(2^k \pa_x h + \pa_x^2 h  +\pa_x \mathscr{A}_{\text{cf},\le k} + (\lambda\cdot\bar{\lambda})^{(g)}_{\le k}+ 2^{-k}\pa_x(\lambda\cdot \bar{\lambda})_{\le k}   , \ L^{(k)}(\bar{\lambda}_k, \lambda^{y_0}_k)\big)       \notag\\
&  + L^{(k)}(\bar{\lambda}_k, \Pi_k(\lambda\cdot \bar{\lambda}, \lambda)^{y_0}  + \bar{\lambda}_k\cdot \Pi_k\big( (\pa_x^2 h, \pa_x A_{\text{cf}}), \lambda\big)^{y_0} )\notag\\
  & +    L^{(k)}( \bar{\lambda}_k, P_k\big(\lambda\cdot (\lambda\cdot\bar{\lambda})^{(g)} + (\pa_x^2 h, \pa_x A_{\text{cf}})\cdot \lambda + \mathscr{A}^2 \cdot \lambda\big)^{y_0}).\label{nonlinear_lambda_momentum}
\end{align}
We shall prove 
\begin{proposition}\label{fluxterm}
  Under the bootstrap assumptions \eqref{BA1}--\eqref{BA6}, for $\sigma \ge 0$ we have
  \begin{equation}
    \begin{aligned}
    &|\mathcal{E}(\phi_k),\ 2^{-k}\mathcal{M}(\phi_k),\  2^{-k}\widetilde{\mathcal{M}}(\phi_k)|_{\mathscr{N}} \\
    &\qquad\lesssim \langle C^2 \varepsilon\rangle^6 C^3\varepsilon  2^{-2(\delta + \sigma)k}c_k(\sigma)^2 \langle 2 ^k|y_0| \rangle^2 
    \end{aligned}
  \end{equation}
\end{proposition}

In view of \eqref{nonlinear_lambda_energy} and \eqref{nonlinear_lambda_momentum}, the proposition reduces to the following estimates.
\begin{lemma}
  Under the bootstrap assumptions \eqref{BA1}--\eqref{BA6}, for $\sigma \ge 0$ we have
\begin{align}
  &|L^{(k)}\big(\bar{\lambda}_k, P_k(\lambda\cdot (\lambda\cdot\bar{\lambda})^{(g)})^{y_0}\big)  |_{\mathscr{N}}\label{nonlinear_lambda_4}\\
  &\qquad\qquad\lesssim \langle C \varepsilon \rangle C^4\varepsilon^2 2^{-2(\delta + \sigma)k}c_k(\sigma)^2\langle 2^k |y_0| \rangle, \notag\\
  &|L\big( 2^{-k}\pa_x(\lambda\cdot \bar{\lambda})_{\le k}   ,\, L^{(k)}(\bar{\lambda}_k, \lambda^{y_0}_k)\big)    ,\  L^{(k)}\big(\bar{\lambda}_k,  \Pi_k(\lambda\cdot \bar{\lambda}, \lambda)^{y_0}\big) |_{\mathscr{N}}\label{nonlinear_lambda2_B}\\
  &\qquad\qquad\lesssim   C^4\varepsilon^2 2^{-2(\delta + \sigma)k}c_k(\sigma)^2\langle 2^k |y_0| \rangle,\notag\\ 
  &|L^{(k)}\big(\bar{\lambda}_k,P_{k}(\mathscr{A}^2,\lambda)^{y_0}\big)|_{\mathscr{N}}\lesssim \langle C\varepsilon\rangle^4 C^4\varepsilon^2 2^{-2(\delta + \sigma)k}c_k(\sigma)^2 ,\label{nonlinear_lambda2_A2}\\
  &|L^{(k)}\big(\bar{\lambda}_k, \Pi_{k}((\pa^2_x h, \pa_x A_{\operatorname{cf}}),\lambda )^{y_0}\big)  |_{\mathscr{N}}\label{nonlinear_lambda2_dA}\\
  &\qquad\qquad \lesssim \langle C\varepsilon\rangle C^3\varepsilon 2^{-2(\delta + \sigma)k}c_k(\sigma)^2 \langle 2^k |y_0| \rangle, \notag\\
  &\sup_y |\pa_x A^y_{\mathrm{cf},\le k}\cdot  L^{(k)}( \lambda_k,\bar{\lambda}^{y_0}_{|\cdot-k|\le 2})|_{\mathscr{N}}\label{nonlinear_lambda_dA_low}\\
  &\qquad\qquad\lesssim  \langle C^2\varepsilon\rangle^5   C^3\varepsilon\; 2^{ -2(\delta+\sigma)k} \,c_k(\sigma)^2\langle 2^k |y_0| \rangle ,\notag\\
  &\sup_y |2^k \pa_x h^y \cdot L^{(k)}(  \lambda_k,\bar{\lambda}^{y_0}_{|\cdot-k|\le 2})|_{\mathscr{N}}  \label{nonlinear_lambda_dg_low}\\
  &\qquad\qquad\lesssim  \langle C^2\varepsilon\rangle^5   C^3\varepsilon\; 2^{ -2(\delta+\sigma)k} \,c_k(\sigma)^2 \langle 2^k |y_0| \rangle. \notag
\end{align}

\end{lemma}
\begin{proof}
  The estimates \eqref{nonlinear_lambda_4} and \eqref{nonlinear_lambda2_B} follow from \eqref{lambda_quintic_1}, \eqref{lambda_quintic_2} and \eqref{lambda_quintic_3}.

  The estimate \eqref{nonlinear_lambda2_A2} follows from \eqref{A_lambda_bilinear}.

  To prove \eqref{nonlinear_lambda2_dA}, we decompose
\begin{equation}
  \begin{aligned}
  &~\Pi_{k}((\pa_x^2 h, \pa_x A_{\text{cf}}),\lambda)    \\
  =&~  \Pi_k((\pa_x^2 h, \pa_x A_{\text{cf}})_{\le k-2},\lambda_{|\cdot-k|\le 2})+ \Pi_{k}((\pa_x^2 h, \pa_x A_{\text{cf}})_{\ge k-2},\lambda_{|\cdot-k|\ge 50})\\
  & + \Pi_{k}((\pa_x^2 h, \pa_x A_{\text{cf}})_{\ge k-2},\lambda_{|\cdot-k|\le 50}),
  \end{aligned}
\end{equation}
where the first term reduces to \eqref{nonlinear_lambda_dA_low} and \eqref{nonlinear_lambda_dg_low}, the second is controlled by \eqref{A_L2} and \eqref{lambda_lambda_bilinear}, and the third is estimated via Lemma~\ref{lem:trade} together with the bootstrap assumptions~\eqref{A_L2} and \eqref{BA6}:
\begin{align}\label{dA_high_lambda}
  &~|L\big(\pa_x \mathscr{A}_{\ge k-2},L^{(k)}( \bar{\lambda}_k,\lambda_{|\cdot-k|\le 50}^{y_0})\big)|_{\mathscr{N}}\notag\\
  \lesssim&~\|\langle D \rangle^{\frac{1}{2}+\delta'}\mathscr{A}_{\ge k-2}\|_{L^2_{t,x}}\|\langle D \rangle^{\frac{1}{2}+\delta'}L^{(k)}( \bar{\lambda}_k,\lambda_{|\cdot-k|\le 50}^{y_0})\|_{L^2_{t,x}}\notag\\
  \lesssim &~ \langle C \varepsilon \rangle C^3 \varepsilon 2^{-2(\delta + \sigma)k}c_k(\sigma)^2\langle 2^k |y_0| \rangle.
\end{align}

  To prove \eqref{nonlinear_lambda_dA_low}, we employ a bootstrap argument.  Let $D$ be the smallest number in $[1,\infty)$ with the following property: for all $s\in[0,1]$, all $j\le k$, all $y_1,y_2,y_3\in\mathbb{R}^2$, all $N\ge 0$, and all expressions of the form
  \[
  F_N(h)(t,x)=\begin{cases}  h^{z_1}(t-\tau_1,x)\cdots h^{z_N}(t-\tau_N,x),   & N\ge 1 \\ 1, & N = 0,  \end{cases}
  \]
  where $\tau_i\in[0,s]$ and each factor $h^{z_i}(t-\tau_i,x)=h(t-\tau_i,x-z_i)$ is a time-shifted and spatially translated copy of the matrix-valued function $h$ (the product is taken componentwise with arbitrary contractions of the matrix indices), the estimate
  \begin{equation}\label{bootstrap_F}
    \begin{aligned}
     \sup_{y_i}&\bigl|\boldsymbol{1}_{\{s\le t\le 1\}}\,F_N(h)(t) \cdot  \partial_x A_{j}^{y_1} (t-s)\cdot \lambda_k^{y_2}(t)\,\bar{\lambda}_{|\cdot-k|\le 2}^{y_3}(t)\bigr|_{\mathscr{N}}
    \\
    &\le D\,\langle C^2\varepsilon\rangle^5 (C\varepsilon)^N C^3\varepsilon\; 2^{-\frac12\delta j-2(\delta+\sigma)k}\,c_j\,c_k(\sigma)^2\langle 2^k |y_2-y_3| \rangle
    \end{aligned}
  \end{equation}
  holds.  (The supremum over the hidden parameters $\{\tau_i,z_i\}$ of $F_N$ in the left-hand side is omitted from the notation.)  By the algebraic property of $\dot{H}^{1-\delta}\cap\dot{H}^{1+\delta}$ and \eqref{BA1}, any such $F_N$ satisfies $\|F_N\|_{L^\infty_{t,x}}\lesssim (C\varepsilon)^N$, so $D$ is well defined.

It suffices to consider $j\le k-50$; the complementary case $j\ge k-50$ is handled by Lemma~\ref{lem:trade} as in \eqref{dA_high_lambda}, with the extra factor $F(h)$ controlled by the Sobolev embedding $H^{\frac{1}{2}+\delta'}\cdot(L^\infty\cap\dot{H}^1)\hookrightarrow H^{\frac{1}{2}+\delta'}$.

Using the compatibility condition \eqref{Adf_lambda} and \eqref{lambda_quintic_0}, we further reduce the desired estimate to controlling
  \begin{equation}
   \sup_{y_i} \bigl|\boldsymbol{1}_{\{s\le t\le 1\}}F_{N}(h)(t)\cdot \pa_x A_{\text{cf},j}^{y_1}(t-s)\cdot \lambda_k^{y_2}(t)\,\bar{\lambda}_{|\cdot-k|\le 2}^{y_3}(t)\bigr|_{\mathscr{N}}.
  \end{equation}

To close the above term, we use \eqref{para_A_cf} to expand
    \begin{align}
     &A_{\text{cf},j}\\
      =& ~ e^{t\Delta}P_j A_0 + \int^t_0 e^{(t-s)\Delta} [2^{j}L(h_{\le j},\pa_x A_{|\cdot-j|\le 2}) + P_j\bigl(\mathscr{A}\cdot(\pa_x\mathscr{A},\lambda\cdot \bar{\lambda})\bigr)]\mathrm{d}s \notag\\
      =& ~ e^{t\Delta}P_j A_0 + \int^t_0 e^{s\Delta} [2^{j}L(h_{\le j},\pa_x A_{|\cdot-j|\le 2}) + P_j\bigl(\mathscr{A}\cdot \pa_x\mathscr{A} + \mathscr{A}\cdot\lambda\cdot \bar{\lambda} \bigr)](t-s)\mathrm{d}s,\notag
    \end{align}
 and decompose $A_{\text{cf},j} = A_{\text{cf},j}^{(g)} + A_{\text{cf},j}^{(b)}$, where
 \begin{align}
  A_{\text{cf},j}^{(g)}  =&~e^{t\Delta}P_j A_0 + \int^t_0 e^{s\Delta}  P_j\bigl(\mathscr{A}\cdot(\pa_x\mathscr{A},(\lambda\cdot\bar{\lambda})^{(g)})\bigr)(t-s)\, \mathrm{d}s,\\
   A_{\text{cf},j}^{(b)} =& ~\int^t_0 e^{s\Delta} \,  2^j P_j L(h_{\le j}, \pa_x A_{|\cdot-j|\le 2})(t-s)\,\mathrm{d} s \notag\\
  & + \int^t_0 e^{s\Delta}  \sum_{\substack{j_i\ge j-4\\|j_1-j_2|\le 4}}P_j( \mathscr{A}\cdot  \lambda_{j_1}\cdot\bar{\lambda}_{j_2})(t-s)\, \mathrm{d}s.
 \end{align}

By \eqref{A_dA_lambda_trilinear} we have
 \begin{equation}
   \|\pa_x A_{\text{cf},j}^{(g)}\|_{L^1_{t}L^\infty_x}\lesssim \langle C^2\varepsilon \rangle^5  c_j,
 \end{equation}
so it remains to estimate $A_{\text{cf},j}^{(b)}$.  For the first term in $A_{\text{cf},j}^{(b)}$, we absorb the factor $h_{\le j}$ (which is bounded by $C\varepsilon$ in $L^\infty_{t,x}$) into $F_N$, thereby increasing $N$ by $1$.  Using the bootstrap hypothesis~\eqref{bootstrap_F}, we obtain
 \begin{align}\label{Acf_boo}
  &\sup_{y_i}\Big|\boldsymbol{1}_{\{s\le t\le 1\}}\int_0^{t-s} 2^{ 2j}e^{s'\Delta} P_j L(h_{\le j}, \pa_x A_{|\cdot-j|\le 2})^{y_1}(t-s-s')\mathrm{d}s'\notag\\
  &\qquad \qquad\qquad\cdot F_{N}(h)(t)\cdot (\lambda_k^{y_2}\lambda^{y_3}_{|\cdot-k|\le 2})(t)\Big|_{\mathscr{N}}\notag\\
  \lesssim &~ \int_0^{1-s}\sup_{y_i}\Big|\boldsymbol{1}_{\{s+s'\le t\le 1\}}  P_j L(h_{\le j}, \pa_x A_{|\cdot-j|\le 2})^{y_1}(t-s-s')\notag\\
  &\qquad \qquad\qquad\cdot F_{N}(h)(t)\cdot  (\lambda_k^{y_2}\lambda^{y_3}_{|\cdot-k|\le 2})(t)\Big|_{\mathscr{N}}\mathrm{d}s'\notag\\
  \lesssim &~ \int_0^{1-s}\sup_{y_i}\Big|\boldsymbol{1}_{\{s+s'\le t\le 1\}}   F_{N+1}(h)(t)\cdot  \pa_x A_{|\cdot-j|\le 2}^{y_1}(t-s-s')\cdot (\lambda_k^{y_2}\lambda^{y_3}_{|\cdot-k|\le 2})(t)\Big|_{\mathscr{N}}\mathrm{d}s'\notag\\
  \lesssim &~ C D \varepsilon  \cdot  \,\langle C^2\varepsilon\rangle^5 (C\varepsilon)^N C^3\varepsilon\; 2^{-\frac12\delta j-2(\delta+\sigma)k}\,c_j\,c_k(\sigma)^2\langle 2^k |y_2-y_3| \rangle.
 \end{align}

For the cubic term in $A_{\text{cf},j}^{(b)}$, which involves the product $\mathscr{A}\cdot\lambda_{j_1}\cdot\bar{\lambda}_{j_2}$ under a time integral, we first pass from the $\mathscr{N}$-norm to the stronger $L^1_tL^1_x$ norm, thereby reducing the problem to estimating
\begin{align}
   &\sum_{\substack{|j_1-j_2|\le  2 }}  \sup_{y_i}\Big|\boldsymbol{1}_{\{s\le t\le 1\}}\int^{t-s}_0 e^{s\Delta} P_j \pa_x (\mathscr{A}\cdot\lambda_{j_1}\cdot\bar{\lambda}_{j_2})^{y_1}(t-s-s')\mathrm{d}s'\cdot( \lambda_{k}^{y_2}\bar{\lambda}_{k}^{y_3})(t)\Big|_{\mathscr{N}}\notag \\
   \lesssim &~\sum_{\substack{|j_1-j_2|\le  2 }} \sup_{y_i}\int_0^{1-s} 2^{-j}\|  P_j (\mathscr{A}\cdot\lambda_{j_1}\cdot\bar{\lambda}_{j_2})^{y_1}(t-s-s') \cdot |\lambda_{k}^{y_2}|^2(t)\|_{L^{1}_{t}([s+s',1],L^1_{x})}\mathrm{d}s'\notag \\
    \lesssim&  ~ \sum_{\substack{|j_1-j_2|\le  2\\ j_1\le k+ 60 }}  \cdots +  \sum_{\substack{|j_1-j_2|\le  2\\ j_1\ge k+ 60 }} \cdots,\label{Acubic_1}
\end{align}
where the two summations correspond, respectively, to the regime in which the frequencies of $\lambda_{j_1}$ and $\lambda_k$ are comparable ($j_1\le  k + O(1)$) and the regime in which $\lambda_{j_1}$ lives at much higher frequencies ($j_1\ge  k+ O(1)$). 

We first handle the comparable-frequency regime $j_1\le k+60$. Here all three factors are within a bounded frequency window, so we may decompose $\lambda_k = \sum_{\gamma = 1,2}\lambda_{k,\gamma}$ and apply H\"older's inequality together with the bilinear estimate~\eqref{lambda_hl_bilinear}. This yields
\begin{align}
  &~\sum_{\substack{|j_1-j_2|\le  2\\ j_1\le k+ 60 }}  \cdots \notag\\
   \lesssim &~\sum_{\substack{|j_1-j_2|\le  2\\ j_1\le k+ 60 }}^{\gamma = 1,2}  \sup_{y_i}\int_0^{1-s}  \notag\\
   &\qquad \cdot \Big\|\boldsymbol{1}_{\{s+s'\le t\le 1\}}\|  P_j (\mathscr{A}\cdot\lambda_{j_1}\cdot\bar{\lambda}_{j_2})^{y_1}(t-s-s')\|_{L^1_{\hat{x}_\gamma}}\|\lambda_{k,\gamma}^{y_2}(t)\|^2_{L^2_{\hat{x}_\gamma}}\Big\|_{L^{1}_{t,x_\gamma} }\mathrm{d}s'\notag \\
  \lesssim &~ \sum_{\substack{|j_1-j_2|\le  2\\ j_{1,3}\le k+ 60 }}\sup_{y_i}\int_0^{1-s}  \Big\|\boldsymbol{1}_{\{s+s'\le t\le 1\}}\| \mathscr{A}_{j_3}^{y_1}(t-s-s')\|_{L^2_{\hat{x}_\gamma}}\|\lambda_{k,\gamma}^{y_2}(t)\|_{L^2_{\hat{x}_\gamma}}\Big\|_{L^{2}_{t,x_\gamma} }\mathrm{d}s'\notag\\
  &\qquad\qquad\qquad\qquad\cdot \|\lambda_{k,\gamma}\|_{L^\infty_t L^2_x} \|\lambda_{j_1}\cdot\bar{\lambda}_{j_2}\|_{L^2_{t,\hat{x}_\gamma}L^\infty_{x_\gamma}}\notag\\
  \lesssim&~ \sum_{\substack{|j_1-j_2|\le  2\\ j_{1,3}\le k+ 60 }}\sup_{y_i}\int_0^{1-s}  2^{\frac{k}{2}}\Big\|\boldsymbol{1}_{\{s+s'\le t\le 1\}}\| \mathscr{A}_{j_3}^{y_1}(t-s-s')\|_{L^2_{\hat{x}_\gamma}}\|\lambda_{k,\gamma}^{y_2}(t)\|_{L^2_{\hat{x}_\gamma}}\Big\|_{L^{2}_{t,x_\gamma}}\mathrm{d}s'\notag\\
  &\qquad\qquad\qquad\qquad\cdot 2^{-\frac{k}{2}}\|\lambda_{k,\gamma}\|_{L^\infty_t L^2_x} \|\langle D \rangle^{\frac{1}{2}+\delta'}(\lambda_{j_1}\cdot\bar{\lambda}_{j_2})\|_{L^2_{t,x}}\notag\\
  \lesssim& \langle C \varepsilon \rangle^2C^4 \varepsilon^2 2^{-\frac{1}{2}\delta j-2(\delta+\sigma)k}c_j \, c_k(\sigma)^2,\label{Acubic_2}
\end{align}
where the last inequality follows from the bootstrap estimates~\eqref{BA2}--\eqref{BA3} for $\lambda$ and $\mathscr{A}$, together with the bilinear bound~\eqref{lambda_hl_bilinear} applied to the mixed-norm product $\|\lambda_{j_1}\cdot\bar{\lambda}_{j_2}\|_{L^2_{t,\hat{x}_\gamma}L^\infty_{x_\gamma}}$.

We turn next to the high-frequency regime $j_1\ge k+60$. Since $\lambda_{j_1}$ is now well separated from $\lambda_k$, we may estimate it directly in $L^2_{t,x}$ rather than in the mixed norm required above, at the cost of placing $\mathscr{A}$ in $L^\infty_{t,x}$ and exploiting the frequency separation to extract a gain $2^{(j_1-k)/2}$. Carrying out this argument gives
\begin{align}
  &~\sum_{\substack{|j_1-j_2|\le  2\\ j_1\ge k+ 60 }}  \cdots \notag\\
  \lesssim &~ \sum_{\substack{j_3\le j_1+4\\ j_1\ge k+ 60 }}^{|
  j_1-j_2|\le 2} \sup_{y_i}\int_0^{1-s} \|\mathscr{A}_{j_3}\|_{L^\infty_{t,x}} \notag\\
  &\qquad\qquad\quad\cdot\Big\|\boldsymbol{1}_{\{s+s'\le t\le 1\}}\| \lambda_{j_{1,2},\gamma}^{y_1}(t-s-s')\|_{L^2_{\hat{x}_\gamma}}\|\lambda_{k }^{y_2}(t)\|_{L^2_{\hat{x}_\gamma}}\Big\|^2_{L^{2}_{t, x_\gamma } }\mathrm{d}s'\notag\\
  \lesssim &~ \sum_{\substack{j_3\le j_1+4\\ j_1\ge k+ 60 }}^{|
  j_1-j_2|\le 2} \sup_{y_i}\int_0^{1-s} \|\mathscr{A}_{j_3}\|_{L^\infty_{t}L^2_x} \notag\\
  &\qquad\qquad\qquad\cdot\Big\|\boldsymbol{1}_{\{s+s'\le t\le 1\}} 2^{\frac{j_1}{2}}\| \lambda_{j_{1,2},\gamma}^{y_1}(t-s-s')\|_{L^2_{\hat{x}_\gamma}}\|\lambda_{k }^{y_2}(t)\|_{L^2_{\hat{x}_\gamma}}\Big\|^2_{L^{2}_{t, x_\gamma } }\mathrm{d}s'   \notag\\
  &\lesssim \langle C \varepsilon \rangle^2C^4 \varepsilon^2 2^{-\frac{1}{2}\delta j-2(\delta+\sigma)k}c_j \, c_k(\sigma)^2.\label{Acubic_3}
\end{align}
Both summations therefore yield the same final bound.

The same argument remains valid when $F_N(h)$ is included as an extra factor, because $\|F_N\|_{L^\infty_{t,x}}\lesssim (C\varepsilon)^N$ by the bootstrap assumption~\eqref{BA1}.

Combining the above estimates yields
  \begin{equation}
    \begin{aligned}
     \sup_{y_1}&\bigl|\boldsymbol{1}_{\{s\le t\le 1\}}\,F_N(h)(t) \cdot  \partial_x A_{j}^{y_1} (t-s)\cdot \lambda_k^{y_2}(t)\,\bar{\lambda}_{|\cdot-k|\le 2}^{y_3}(t)\bigr|_{\mathscr{N}}
    \\
    &\le \langle C D \varepsilon \rangle\,\langle C^2\varepsilon\rangle^5 (C\varepsilon)^N C^3\varepsilon\; 2^{-\frac12\delta j-2(\delta+\sigma)k}\,c_j\,c_k(\sigma)^2\,\langle 2^k|y_2-y_3|\rangle,
    \end{aligned}
  \end{equation}
which implies $D \lesssim \langle C D \varepsilon \rangle$.  Since $C\varepsilon\ll 1$, we obtain $D\lesssim 1$, thereby closing the bootstrap argument~\eqref{bootstrap_F}.

 To prove the estimate \eqref{nonlinear_lambda_dg_low}, we again make the following bootstrap assumptions, analogous to \eqref{bootstrap_F}.
  \begin{equation}\label{bootstrap_F_1}
    \begin{aligned}
     \sup_{y_1}&\bigl|\boldsymbol{1}_{\{s\le t\le 1\}}\,F_N(h)(t) \cdot  2^k \pa_x h_{j}^{y_1} (t-s)\cdot \lambda_k^{y_2}(t)\,\bar{\lambda}_{|\cdot-k|\le 2}^{y_3}(t)\bigr|_{\mathscr{N}}
    \\
    &\le D\,\langle C^2\varepsilon\rangle^5 (C\varepsilon)^N C^3\varepsilon\; 2^{-\frac12\delta j-2(\delta+\sigma)k}\,c_j\,c_k(\sigma)^2\,\langle 2^k|y_2-y_3|\rangle
    \end{aligned}
  \end{equation}
with the same notations as above, and it again suffices to consider only the case $j\le k-50$.

We use \eqref{para_h} to expand $\pa_x h_j$ as
\begin{equation} \label{exp_h}
  \begin{aligned}
    &~\pa_x h_j\\
    =&~ e^{t\Delta}\pa_x P_j h_0  +\int_0^{t}e^{(t-s)\Delta}\big[ 2^{2j} P_j L(h_{\le j}, \pa_x h_{|\cdot -j|\le 2}) + \pa_xP_j(\mathscr{A}^2)\big]\, \mathrm{d} s\\
    &  + \int_0^{t} e^{(t-s)\Delta}P_j\big[\pa_x \big( \pa_\mu W_\nu + \pa_\nu W_\mu + 2\operatorname{Im}(\psi \bar{\lambda}_{\mu\nu}) + \text{Re}(\lambda \wedge \bar{\lambda})\big)\big]\mathrm{d} s.
  \end{aligned}
\end{equation}
For the term $\operatorname{Re}(\lambda \wedge \bar{\lambda})$ in the last line, we apply Lemma \ref{hidden_2} only when the frequencies occurring in the product are close to $k$ (i.e., their distance to $k$ is bounded by $50$) to obtain
\begin{align}
  &~P_j \operatorname{Re}(\lambda \wedge \bar{\lambda})\label{exp_hidd_1}\\
  =&~P_j L(\lambda_{\le 4},\bar{\lambda}_{\le 4}) + \sum_{|j_{1,2}-k|\ge 50 }  P_j  L(\lambda_{j_1},\bar{\lambda}_{j_2})\notag\\
  & +\sum_{|j_{1,2}-k|\le 50} P_j  \pa_x^2 L^{(k)}(|D|^{-2}\lambda_{j_1},\bar{\lambda}_{j_2})\notag\\
  & + \sum_{|j_{1,2}-k|\le 50} 2^{-k} P_j \big[L^{(k)}( \lambda_{j_1}, (\mathscr{A}\cdot \bar{\lambda})_{j_2}) +L^{(k)}( \bar{\lambda}_{j_1}, (\mathscr{A}\cdot \lambda)_{j_2})\big]\notag.
\end{align}

Similarly, we apply Lemma \ref{hidden_3} to the term $\bigl( \pa_\mu W_\nu + \pa_\nu W_\mu + 2\operatorname{Im}(\psi \bar{\lambda}_{\mu\nu})\bigr)$ to obtain
\begin{align}
  &~P_j\big( \pa_\mu W_\nu + \pa_\nu W_\mu + 2\operatorname{Im}(\psi \bar{\lambda}_{\mu\nu})\big)\label{exp_hidd_2}\\
   =&~ P_j L(\lambda_{\le 4},\bar{\lambda}_{\le 4}) + \sum_{|j_{1,2}-k|\ge 50 }  P_j L(\lambda_{j_1},\bar{\lambda}_{j_2})\notag\\
   & + \sum_{|j_{1,2}-k|\le 50}\pa_t P_j L^{(k)}(|D|^{-2}\lambda_{j_1},\bar{\lambda}_{j_2})\notag\\
   &+  \sum_{|j_{1,2}-k|\le 50} 2^{-k} P_j \big[L^{(k)}( \lambda_{j_1}, (\mathscr{A}\cdot \bar{\lambda})_{j_2}) +L^{(k)}( \bar{\lambda}_{j_1}, (\mathscr{A}\cdot \lambda)_{j_2})\big] \notag\\
      &+ \sum_{|j_{1,2}-k|\le 50} 2^{-2k} P_j  L^{(k)}\big( \lambda_{j_1}, [(\mathscr{A}^2,\pa_x\mathscr{A},\lambda\cdot \bar{\lambda})\cdot \bar{\lambda}]_{j_2} \big)  \notag\\
      &+ \sum_{|j_{1,2}-k|\le 50}2^{-2k}  P_j  L^{(k)}\big( \bar{\lambda}_{j_1}, [(\mathscr{A}^2,\pa_x\mathscr{A},\lambda\cdot \bar{\lambda})\cdot \lambda]_{j_2} \big).  \notag 
\end{align}
In the following, for the expansions \eqref{exp_hidd_1} and \eqref{exp_hidd_2} we consider only the terms $P_j L^{(k)}( \lambda_{j_1}, (\mathscr{A}\cdot \bar{\lambda})_{j_2})$ and $2^{-2k} P_j L^{(k)}\big( \bar{\lambda}_{j_1}, [(\mathscr{A}^2,\pa_x\mathscr{A},\lambda\cdot \bar{\lambda})\cdot \lambda]_{j_2} \big)$, and omit their conjugates, which can be handled analogously.

Substituting the expansions \eqref{exp_hidd_1} and \eqref{exp_hidd_2} into \eqref{exp_h}, and employing the identity
\begin{equation}
\begin{aligned}
  &~\int_0^{t} e^{s\Delta}\pa_t F(t-s) \mathrm{d}s  =  F(t)-e^{t\Delta}F(0) + \int_0^{t} \Delta e^{s\Delta} F(t-s) \mathrm{d}s,
\end{aligned}
\end{equation}
together with the notation $(\lambda\cdot\bar{\lambda})^{(g)}$, we obtain 
\begin{align}
    &~2^k\pa_x h_j\notag\\
    = & ~ P_j(\lambda\cdot\bar{\lambda})^{(g)} + \int^{t}_0 e^{s\Delta}P_j(\lambda\cdot\bar{\lambda})^{(g)}(t-s)\mathrm{d}s\label{dh_1}\\
&+   2^k e^{t\Delta}\pa_x \Big[ P_j h_0 + \sum_{|j_{1,2}-k|\le 50}  2^{-2k}P_jL^{(k)}(P_{j_1}\lambda_0, P_{j_2}\bar{\lambda}_0)\Big]\label{dh_2}\\
& + \int^t_0 2^{2j+k}e^{s \Delta}\,  P_j L(h_{\le j}, \pa_x h_{|\cdot-j|\le 2})(t-s)\mathrm{d}s \label{dh_3}\\
& +  \int^t_0 2^{2j + k}e^{s \Delta} \langle D \rangle^{-1}\sum_{|j_{1,2}-k|\ge 50 }  P_j L(\lambda_{j_1},\bar{\lambda}_{j_2})(t-s)  \,\mathrm{d}s\label{dh_4}\\
& +  \int^t_0 2^{2j+k}e^{s \Delta} \langle D \rangle^{-1}  P_j \big[L(\lambda_{\le 4},\bar{\lambda}_{\le 4}) + \mathscr{A}^2\big](t-s)\mathrm{d}s\label{dh_5}\\
& + \sum_{|j_{1,2}-k|\le 50}\int^t_0 2^{2j }e^{s\Delta}  \langle D \rangle^{-1}   \Big[ P_j   L^{(k)}( \lambda_{j_1}, (\mathscr{A}\cdot \bar{\lambda})_{j_2}) \label{dh_6}\\
& \qquad\qquad+  2^{-k}P_j  L^{(k)}\big( \lambda_{j_1}, [(\mathscr{A}^2,\pa_x\mathscr{A},\lambda\cdot \bar{\lambda})\cdot \bar{\lambda}]_{j_2} \big)\Big](t-s)\mathrm{d}s .\label{dh_7}
\end{align}

The contribution of \eqref{dh_1} is estimated via \eqref{lambda_quintic_dyadic} and Lemma~\ref{lem:trade}; the extra factor $F(h)$ is absorbed by the Sobolev embedding $H^{\frac{1}{2}+\delta'}\cdot(L^\infty\cap\dot{H}^1)\hookrightarrow H^{\frac{1}{2}+\delta'}$ and the smallness of $h$.

For the contribution of \eqref{dh_2}, denote this term by $2^k e^{t\Delta}\partial_x u_j :=2^k e^{t\Delta}\partial_x P_j u$ where $u$ collects the initial-data factors. Since $\|\partial_x u\|_{L^2_x}<\infty$, we have $\partial_x u_j\to0$ as $|x|\to\infty$, and therefore the following pointwise bound holds:
\[
|e^{t\Delta}\partial_x u_j| \le \|e^{t\Delta}\partial_x^2 u_j\|_{L^1_{\hat{x}_\gamma}}.
\]
Decomposing $\lambda_k = \sum_{\gamma=1,2}\lambda_{k,\gamma}$, it suffices to bound
\[
\sup_y\bigl|2^k e^{t\Delta}\partial_x u_j^y \cdot |\lambda_{k,\gamma}^y|^2\bigr|_{\mathscr{N}}
\lesssim \sup_y\bigl\|2^k\| e^{t\Delta}\partial_x^2 u_j\|_{L^1_{\hat{x}_\gamma}} \cdot \|\lambda_{k,\gamma}^y\|^2_{L^2_{\hat{x}_\gamma}}\bigr\|_{L^1_{t,x_\gamma}}.
\]
Applying Lemma~\ref{lem:heat_divcurl} reduces this to the $L^1_x$ bound of $\partial_x^2 u_j$; the bilinear factor is harmless, so it remains to estimate $\|\partial_x^2 (h_0)_j\|_{L^1_x}$. Applying $P_j$ to the elliptic equation~\eqref{eq_g} for $h_0$ (the harmonic coordinate condition) gives
\[
(1-h_0^{\alpha\beta}\mathscr{R}_\alpha\mathscr{R}_\beta)\Delta (h_0)_j = [P_j, h_0\partial_x^2]h_0 + P_j(\partial_x h_0\cdot\partial_x h_0).
\]
By the smallness of $h$ and the boundedness of the Riesz--Littlewood--Paley composition, the operator $(1-h\cdot\mathscr{R}^2\circ P_{|\cdot-j|\le2})$ is invertible. Consequently,
\begin{align}
\|\partial_x^2 (h_0)_j\|_{L^1_x}
&\lesssim \|\Delta (h_0)_j\|_{L^1_x}
\lesssim \|(1-h_0^{\alpha\beta}\mathscr{R}_\alpha\mathscr{R}_\beta\circ P_{|\cdot-j|\le2})\Delta (h_0)_j\|_{L^1_x} \notag\\
&\lesssim \|[P_j, h_0\partial_x^2]h_0 + P_j(\partial_x h_0\cdot\partial_x h_0)\|_{L^1_x}
\lesssim \varepsilon 2^{-\delta j}c_j.
\end{align}
This yields the estimate for the contribution of \eqref{dh_2}.

The contribution of \eqref{dh_3} is estimated by the bootstrap assumption \eqref{bootstrap_F_1} together with the same argument used for \eqref{Acf_boo}.

For the contributions of \eqref{dh_4} and \eqref{dh_5}, it suffices to treat \eqref{dh_4} as the other is similar. Restricting to $j_{1,2}\le k-50$ and decomposing $\lambda_k = \sum_{\gamma = 1,2}\lambda_{k,\gamma}$, we obtain
\begin{align}
  &~\sum_{j_{1,2}\le k-50}\int^{1-s}_0 2^k\|\boldsymbol{1}_{\{s+s'\le t\le 1\}}\langle D \rangle^{-1}   P_j L(\lambda_{j_1},\bar{\lambda}_{j_2})(t-s-s')\cdot |\lambda^y_{k,\gamma}|^2\|_{L^1_{t,x}}\notag\\
  \lesssim &~\sum_{j_{1,2}\le k-50}\big\|\boldsymbol{1}_{\{s+s'\le t\le 1\}} 2^k\| L(\lambda_{j_1},\bar{\lambda}_{j_2})(t-s-s')\|_{L^1_{\hat{x}_\gamma}} \|\lambda_{k,\gamma}\|_{L^2_{\hat{x}_\gamma}}^2\big\|_{L^1_{t,x_\gamma}}\notag\\
  \lesssim &~ \sum_{j_{1,2}\le k-50}\sup_{y_i}\big\|\boldsymbol{1}_{\{s+s'\le t\le 1\}}2^{\frac{k}{2}}\|\lambda^{y_1}_{k,\gamma}\|_{L^2_{\hat{x}_\gamma}}\|\lambda^{y_2}_{j_{1,2}}(t-s-s')\|_{L^2_{\hat{x}_\gamma}} \big\|^2_{L^2_{t,x_\gamma}}\notag\\
  \lesssim &~ C^4 \varepsilon  2^{-\frac{1}{2}\delta j-2(\delta+\sigma)k}c_j c_k(\sigma)^2.
\end{align}
The case $j_{1,2}\ge k+50$ is handled similarly, except that we decompose $\lambda_{j_{1,2}} = \sum_{\gamma = 1,2}\lambda_{j_{1,2},\gamma}$ instead of $\lambda_k$.

The contribution of \eqref{dh_6} is estimated by repeating the same argument used in \eqref{Acubic_1}--\eqref{Acubic_3}. 

The contribution of \eqref{dh_7} is estimated directly by the $L^1_t L^2_x$ bounds in \eqref{lambda_A_lambda_trilinear} and \eqref{lambda_lambda_trilinear}.
\end{proof}

Proposition \ref{fluxterm} provides the key nonlinear estimates for the mass and momentum source terms. Using it, we immediately improve the bootstrap bounds for the Schr\"odinger variables.
\begin{proposition}\label{pro:closeBA2}
  Under the bootstrap assumptions \eqref{BA1}--\eqref{BA6}, the constant $C$ can be improved to $\langle C^3\varepsilon\rangle^7$ in \eqref{BA2}, \eqref{BA4}, \eqref{BA5} and \eqref{BA6}.
\end{proposition}
\begin{proof}
  For \eqref{BA2}, \eqref{BA4} and \eqref{BA5}, the nonlinear terms on the right-hand side do not involve spatial translations, so no factor $\langle 2^k|y_0|\rangle$ appears and the estimates follow directly from the mass balance law \eqref{energy} together with Lemma~\ref{lem:Ah_divcurl} and Lemma~\ref{lem:lambda_divcurl}. For \eqref{BA6}, the translation parameter must be tracked, and the interaction Morawetz estimate in Proposition~\ref{pro:Morawetz} yields the required bound
  \begin{equation}
    \big\||D|^{\frac{1}{2}}\operatorname{Re}(b_1\bar{b}_2\lambda_k \lambda_{k'}^{y_0})\big\|_{L^2_{t,x}}\lesssim \langle C^3\varepsilon\rangle^7 2^{(\frac{1}{2}-2\delta- \sigma)k} \langle 2^k |y_0|\rangle c_{k'}c_{k}(\sigma),
  \end{equation}
  from which the full bound \eqref{BA6} follows by making appropriate choices for $b_1$ and $b_2$.
\end{proof}

\section{Proof of main theorems}

We first prove Theorem~\ref{thm:boot} by closing the bootstrap arguments. We then use this to prove Theorem~\ref{main}.

\subsection{Proof of Theorem \ref{thm:boot}}\label{sec:closing}

We first recall the following two results of Huang and Tataru \cite{HuT25} for the skew mean curvature flow, both of which are independent of the choice of gauge and therefore apply directly to our setting:

\noindent\textbf{Existence.} For $d\ge 2$ and $k>\frac{d}{2}+5$, any smooth initial immersion $F_0:\mathbb{R}^d\to\mathbb{R}^{d+2}$ with bounded second fundamental form, bounded Ricci curvature, and bounded geometry admits a unique smooth solution $F$ on a short time interval, where the lifespan depends only on the size of the initial data.

\noindent\textbf{Uniqueness.} Any two solutions $F,\tilde F$ of class $C^2$ with the same initial data coincide, provided the initial metric is bounded between two positive constants and the second fundamental form is $L^2$-bounded. This uniqueness holds without any gauge restriction.

Applying the existence result to the smooth initial data supplied by Theorem~\ref{main} yields a short-time smooth solution $F(t,x)$ in the temporal gauge $V=0$, unique on $[0,T_0]$. To place this solution in our modified heat gauge, we perform a change of coordinates $x\mapsto y(t,x)$ and a U(1) rotation on the normal frame. Define $\tilde F(t,y) = F(t,y(t,x))$ and set the orthonormal frame $\tilde m = e^{i\theta}m$ where $m$ is given by \eqref{bundle_frame}. Under these transformations the dynamical variables transform as
\begin{align}
  \tilde g_{\alpha\beta} &= \partial_{y_\alpha}x^{\alpha'}\partial_{y_\beta}x^{\beta'} g_{\alpha'\beta'},\\
  \tilde\lambda_{\alpha\beta} &= \partial_{y_\alpha}x^{\alpha'}\partial_{y_\beta}x^{\beta'} e^{i\theta}\lambda_{\alpha'\beta'},\\
  \tilde A_\alpha &= \partial_{y_\alpha}x^{\alpha'}A_{\alpha'} - \partial_{y_\alpha}\theta,\qquad
  \tilde B = B - \partial_t\theta.
\end{align}

The modified heat coordinate condition $\tilde{V}^\gamma = \tilde{g}^{\alpha\beta}\tilde{\Gamma}_{\alpha\beta}^\gamma + \tilde{W}^\gamma$ is achieved by requiring $y(t,x)$ to satisfy a parabolic equation. A direct computation using $\partial_t F = J(F)\mathbf H(F)$ gives
\[
\partial_t y^\gamma = -\tilde V^\gamma = -\tilde\Gamma^\gamma -\tilde W^\gamma = \Delta_{\tilde g} y^\gamma -\tilde W^\gamma,
\]
which can be rewritten as
\begin{equation}\label{eq_dy}
  \partial_t y^\gamma - \Delta_{\tilde g} y^\gamma =- \tilde W^\gamma,
\end{equation}
with initial data $y(0,x) = x + \phi(x)$ chosen as in Proposition~\ref{init_data} so that $\tilde g_0$ satisfies the harmonic coordinate condition under the $y$ coordinates.

The modified heat gauge $ \tilde{B} =\nabla^\alpha \tilde{A}_\alpha + \tilde{\mathcal F}$ for the normal bundle is imposed similarly via the U(1) rotation angle $\theta$, which satisfies
\begin{equation}\label{eq_dtheta}
  \partial_t\theta - \Delta_{\tilde g}\theta = B - \nabla^\alpha A_\alpha - \tilde{\mathcal F},
\end{equation}
with initial data $\theta|_{t=0} = b$ chosen as in \eqref{Coulomb_b} so that the Coulomb gauge condition holds at $t=0$.

Both \eqref{eq_dy} and \eqref{eq_dtheta} are linear parabolic equations with smooth coefficients on a short time interval; they are therefore solvable and yield a diffeomorphism $y(t,\cdot)$ and a rotation $\theta(t,\cdot)$. The initial data $y(0,\cdot)$ and $\theta(0,\cdot)$ are selected precisely so that the harmonic coordinate condition and the Coulomb gauge are satisfied at $t=0$, which ensures the compatibility with the construction of Section~4. Hence the transformed solution $(\tilde g,\tilde\lambda,\tilde A)$ satisfies the modified gauge conditions \eqref{heat_coordinate} and \eqref{heat_gauge} and therefore evolves according to the differentiated system of Section~2.

We may now apply the bootstrap machinery of Sections~5--9 to this transformed solution. Choosing $C = \varepsilon^{-1/8}$ so that $C\gg 1$ and $C^3\varepsilon\ll 1$, Propositions~\ref{pro:closeBA1} and \ref{pro:closeBA2} show that the bounds~\eqref{BA1}--\eqref{BA6} hold with $C$ replaced by $C/2$. A standard continuity argument then closes the bootstrap and yields the \textit{a priori} estimates stated in Theorem~\ref{thm:boot} on the full interval $[0,1]$. Uniqueness follows from the gauge-independent uniqueness result of \cite{HuT25}.

\subsection{Proof of Theorem \ref{main}}

We now use the results in Theorem~\ref{thm:boot} to prove Theorem~\ref{main}.

We need the following Sobolev embeddings
\begin{lemma}
  \begin{align}
  \|uv\|_{H^{s}}\lesssim \begin{cases}\|u\|_{L^\infty\cap \dot{H}^{1+\delta}} \|v\|_{H^s},&\ \text{for}\ s\le  1+\frac{\delta}{2}.  \\ 
    \|u\|_{L^\infty\cap \dot{H}^{s}} \|v\|_{H^s}\|u\|_{L^\infty\cap \dot{H}^{s+1}} \|v\|_{L^2},&\ \text{for}\ s\ge  1+\frac{\delta}{2},  \end{cases}
\end{align}
\end{lemma}
\begin{proof}
  This embedding is a direct consequence of the Bony decomposition. We decompose
\begin{equation}
  P_k(uv) = P_k(u v_{> k-2}) + P_k(u_{|\cdot - k|\le 2}\  v_{\le k-2}),
\end{equation}
where the first term can be estimated by taking the $L^\infty$ norm of $u$. For the second term, for $s\le 1+\frac{\delta}{2}$ this contribution can be controlled by
\begin{align}
  &~\| 2^{s k } P_k(u_{|\cdot - k|\le 2}\ v_{\le k-2})\|_{\ell^2_k L^2_x}\notag\\
  \lesssim &~\|\boldsymbol{1}_{\{k\ge 4\}} 2^{-(1+\delta-s)k } v_{\le k-2}\|_{\ell^2_k L^\infty_x} \|\boldsymbol{1}_{\{k\ge 4\}} 2^{(1+\delta)k}u_{|\cdot -k|\le 2}\|_{\ell^2_k L^2_x}\notag\\
  & + \|v_{\le 10}\|_{L^2_x} \|u_{\le 10}\|_{L^\infty_x}\notag\\
  \lesssim &~ \|u\|_{L^\infty\cap \dot{H}^{1+\delta}  } \|v\|_{H^s},\label{pf:Sobolev}
\end{align}
where we use the fact that 
\begin{align}
 &~\|\boldsymbol{1}_{\{k\ge 4\}} 2^{-(1+\delta-s)k } v_{\le k-2}\|_{\ell^2_k L^\infty_x}\notag\\
 \lesssim&~ \|\boldsymbol{1}_{\{k+2\ge k'\}} 2^{-\delta k -(1-s)(k-k')} \|_{\ell^2_k \ell^{1}_{k'}} \|v\|_{H^{s}_x}\notag\\
 \lesssim&~ \|\boldsymbol{1}_{\{k+2\ge k'\}} 2^{-\frac{\delta}{3} k -(1+\frac{2\delta}{3}-s)(k-k')} \|_{\ell^2_k \ell^{1}_{k'}} \|v\|_{H^{s}_x}\notag\\
 \lesssim& ~\|v\|_{H^s_x}.
\end{align}

For $s \ge 1+\frac{\delta}{2}$, the conclusion follows from taking the $L^\infty$ norm of $u_{|\cdot - k|\le 2}$ for $k\ge 4$ in \eqref{pf:Sobolev}.
\end{proof}

By definition of $m$ and $g$, we have
\begin{equation}
  \|(m , \pa_x F)\|_{L_x^\infty}\lesssim (1+ \|g\|_{L_x^\infty}^{\frac{1}{2}})\lesssim 1.
\end{equation} 

Using the relationships \eqref{struc} and \eqref{SMCF_dF}, we have
\begin{equation}
  \pa_t F,\ \pa_x^2 F,\ \pa_x m = (\lambda,\mathscr{A})\cdot (m,\pa_x F).
\end{equation}
We notice that
\begin{align}
  &~\|(m,\pa_x F)\|_{\dot{H}^{1+\delta}} \lesssim\|(\pa_x m,\pa^2_x F)\|_{\dot{H}^{\delta}}\notag\\
   \lesssim &~ \|(\lambda,\mathscr{A})\cdot (m,\pa_x F)\|_{\dot{H}^{\delta}}  \lesssim \|(\lambda,\mathscr{A})\|_{H^\delta} \|(m,\pa_x F)\|_{L^\infty_x \cap \dot{H}^{1+\delta}}\notag\\
   \lesssim &~ \varepsilon (1+\|(m,\pa_x F)\|_{\dot{H}^{1+\delta}}),
\end{align}
which gives
\begin{equation}
  \|(m,\pa_x F)\|_{\dot{H}^{1+\delta}}\lesssim 1.
\end{equation}
Therefore, for $s\le 1+\frac{\delta}{2}$ we have
\begin{align}
  &~\|(\pa_x m ,\ \pa_t F,\ \pa^2_x F)\|_{H^s} 
   \lesssim  \|(\lambda,\mathscr{A})\cdot (m,\pa_x F)\|_{H^s}\notag\\
   \lesssim &~\|(m,\pa_x F)\|_{L^\infty\cap \dot{H}^{1+\delta}}\|(\lambda,\ \mathscr{A})\|_{H^s}\notag\\
   \lesssim &~ \|(\lambda,\ \mathscr{A})\|_{H^s}
\end{align}

Moreover, for $s \ge 1+\frac{\delta}{2}$ we have 
\begin{align}
  &~\|(\pa_x m,\ \pa_t F,\  \pa_x^2 F)\|_{H^s}  \lesssim  \|(\lambda,\mathscr{A})\cdot(m,\pa_x F)\|_{H^s} \notag\\
  \lesssim &~ \|(m,\pa_x F)\|_{\dot{H}^{s+1}} \|(\lambda,\mathscr{A})\|_{L^2} + \|(m,\pa_x F)\|_{L^\infty}\|(\lambda,\mathscr{A})\|_{H^s} \notag\\
  \lesssim &~ \varepsilon \|(\pa_x m,\ \pa^2_x F)\|_{H^s}   +  \|(\lambda,\mathscr{A})\|_{H^s},
\end{align}
which yields
\begin{align}
\|(\pa_x m,\ \pa_t F,\  \pa_x^2 F)\|_{H^s}\lesssim \|(\lambda,\mathscr{A})\|_{H^s},
\end{align}
which completes the proof of Theorem~\ref{main}.
\makeatletter
{\renewcommand{\addcontentsline}[3]{}
\section*{Acknowledgements}} 
  Y. Zhou was partially supported by NSFC
(Nos.\,12571231, 12171097) \vspace{0.3cm}\\
 \textbf{Data Availability } Data sharing is not applicable to this article as no datasets were generated or analyzed
during the study.
\vspace{0.1cm}\\
\textbf{Conflict of interest } The authors declare that there is no Conflict of interest in this article.
\vspace{0.6cm}

 \bibliographystyle{plain}
\bibliography{ref} 
\end{document}